\documentclass[11pt]{article}

\usepackage[margin=0.8in,marginparwidth=1.5cm, marginparsep=0.5cm]{geometry}

\usepackage[english]{babel}
\usepackage[utf8]{inputenc}
\usepackage[T1]{fontenc}
\usepackage{graphicx}
\usepackage{geometry}
\usepackage{bbm}
\usepackage{amsthm,amsfonts}
\usepackage{amsmath}
\usepackage{amssymb}
\usepackage{mathabx}
\usepackage{titlesec}
\usepackage{mathtools}
\usepackage{empheq}
\usepackage{tikz}
\mathtoolsset{showonlyrefs=true}
\usepackage{xcolor}
\usepackage{enumitem}

\usepackage{hyperref}

\numberwithin{equation}{section}

\newcommand{\jap}[1]{\langle #1 \rangle}

\newcommand{\noi}{\noindent}
\newcommand{\ft}{\widehat}
\newcommand{\les}{\lesssim}
\newcommand{\dx}{\partial_x}
\newcommand{\dt}{\partial_t}

\newtheorem{theorem}{Theorem}[section]
\newtheorem{lemma}[theorem]{Lemma}
\newtheorem{proposition}[theorem]{Proposition}
\newtheorem{definition}[theorem]{Definition}

\theoremstyle{remark}
\newtheorem{remark}[theorem]{Remark}

\usepackage{mathtools}
\mathtoolsset{showonlyrefs=true}

\newcommand{\N}{\mathbb{N}}
\newcommand{\R}{\mathbb{R}}

\newcommand{\bul}{\bullet}

\newcommand{\TT}{\mathcal{T}}
\newcommand{\Tr}{\mathrm{T}}
\newcommand{\rooot}{\varnothing}

\newcommand{\Ft}{{\mathcal{F}}}
\newcommand{\ges}{\gtrsim}

\newcommand{\G}{\Gamma}

\newcommand{\RR}{\mathrm{R}}
\newcommand{\NN}{\mathrm{N}}
\newcommand{\BB}{\mathrm{B}}
\newcommand{\D}{\mathrm{D}}
\newcommand{\DD}{\mathcal{D}}

\DeclareMathOperator{\mul}{mul}
\DeclareMathOperator{\mulsq}{mul_{\square}}

\newcommand{\ind}{\mathbbm 1}

\tikzset{
	dotA/.style={
		transform shape, fill,circle,inner sep=1.5pt, label distance=-1pt,
		font={\normalsize }
	},
	>=stealth,
}

\makeatletter
\def\DeclareSymbolNew#1#2#3#4#5{\expandafter\gdef\csname MH@symb@#1\endcsname{\tikz[baseline=#2,scale=0.5, every node/.style={dotA},
		level distance=15pt,
		level 1/.style={sibling distance=#3pt},
		level 2/.style={sibling distance=#4pt},
		level 3/.style={sibling distance=15pt}
		]{#5}}}
\def\<#1>{\csname MH@symb@#1\endcsname}
\makeatother

\def\distC{15}

\DeclareSymbolNew{12}{-7}{\distC}{\distC}
{
	\node   (root) {}
	child
	child
	;
	\node  at (root-1) {};
	\node at (root-2) {};
}

\DeclareSymbolNew{13}{-7}{\distC}{\distC}
{
	\node   (root) {}
	child
	child
    child
	;
	\node  at (root-1) {};
	\node at (root-2) {};
    \node at (root-3){};
}

\DeclareSymbolNew{12x12}{-12}{\distC}{\distC}
{
	\node   (root) {}
	child {child child} child;
	\node  at (root-1) {};
	\node at (root-2) {};
	\node  at (root-1-1) {};
	\node at (root-1-2) {};
}

\DeclareSymbolNew{13x12}{-12}{\distC}{\distC}
{
	\node   (root) {}
	child {child child} child child;
	\node  at (root-1) {};
	\node at (root-2) {};
    \node at (root-3) {};
	\node  at (root-1-1) {};
	\node at (root-1-2) {};
}

\DeclareSymbolNew{13x13}{-12}{\distC}{\distC}
{
	\node   (root) {}
	child {child child child} child child;
	\node  at (root-1) {};
	\node at (root-2) {};
    \node at (root-3) {};
	\node  at (root-1-1) {};
	\node at (root-1-2) {};
    \node at (root-1-3) {};
}

\DeclareSymbolNew{13x22}{-12}{\distC}{\distC}
{
	\node   (root) {}
	child child {child child} child;
	\node  at (root-1) {};
	\node at (root-2) {};
    \node at (root-3) {};
	\node  at (root-2-1) {};
	\node at (root-2-2) {};
}

\DeclareSymbolNew{13x23}{-12}{\distC}{\distC}
{
	\node   (root) {}
	child child {child child child} child;
	\node  at (root-1) {};
	\node at (root-2) {};
    \node at (root-3) {};
	\node  at (root-2-1) {};
	\node at (root-2-2) {};
    \node at (root-2-3) {};
}

\DeclareSymbolNew{13x32}{-12}{\distC}{\distC}
{
	\node   (root) {}
	child child child {child child};
	\node  at (root-1) {};
	\node at (root-2) {};
    \node at (root-3) {};
	\node  at (root-3-1) {};
	\node at (root-3-2) {};
}

\DeclareSymbolNew{13x33}{-12}{\distC}{\distC}
{
	\node   (root) {}
	child child child {child child child};
	\node  at (root-1) {};
	\node at (root-2) {};
    \node at (root-3) {};
	\node  at (root-3-1) {};
	\node at (root-3-2) {};
    \node at (root-3-3) {};
}

\DeclareSymbolNew{12x13}{-12}{\distC}{\distC}
{
	\node   (root) {}
	child {child child child} child;
	\node  at (root-1) {};
	\node at (root-2) {};
	\node  at (root-1-1) {};
	\node at (root-1-2) {};
    \node at (root-1-3) {};
}

\DeclareSymbolNew{12x22}{-12}{\distC}{\distC}
{
	\node   (root) {}
	child child {child child};
	\node  at (root-1) {};
	\node at (root-2) {};
	\node  at (root-2-1) {};
	\node at (root-2-2) {};
}

\DeclareSymbolNew{12x23}{-12}{\distC}{\distC}
{
	\node   (root) {}
	child child {child child child};
	\node  at (root-1) {};
	\node at (root-2) {};
	\node  at (root-2-1) {};
	\node at (root-2-2) {};
    \node at (root-2-3) {};
}

\DeclareSymbolNew{12x12x12}{-12}{\distC}{\distC}
{
	\node   (root) {}
	child {child {child child} child} child;
	\node  at (root-1) {}; \node at (root-2) {};
	\node at (root-1-1) {}; \node at (root-1-2) {};
	\node  at (root-1-1-1) {}; \node at (root-1-1-2) {};
}

\DeclareSymbolNew{12x12x13}{-12}{\distC}{\distC}
{
	\node   (root) {}
	child {child {child child child} child} child;
	\node  at (root-1) {}; \node at (root-2) {};
	\node at (root-1-1) {}; \node at (root-1-2) {};
	\node  at (root-1-1-1) {}; \node at (root-1-1-2) {};
    \node at (root-1-1-3) {};
}

\DeclareSymbolNew{12x12x22}{-12}{\distC}{\distC}
{
	\node   (root) {}
	child {child child {child child} } child;
	\node  at (root-1) {}; \node at (root-2) {};
	\node at (root-1-1) {}; \node at (root-1-2) {};
	\node  at (root-1-2-1) {}; \node at (root-1-2-2) {};
}

\DeclareSymbolNew{12x12x23}{-12}{\distC}{\distC}
{
	\node   (root) {}
	child {child child {child child child} } child;
	\node  at (root-1) {}; \node at (root-2) {};
	\node at (root-1-1) {}; \node at (root-1-2) {};
	\node  at (root-1-2-1) {}; \node at (root-1-2-2) {};
    \node at (root-1-2-3) {};
}

\DeclareSymbolNew{33}{-12}{21}{\distC}
{
	\node   (root) {}
	child {child child} child {child child};
	\node  at (root-1) {}; \node at (root-2) {};
	\node at (root-1-1) {}; \node at (root-1-2) {};
	\node  at (root-2-1) {}; \node at (root-2-2) {};
}

\DeclareSymbolNew{34}{-12}{\distC}{\distC}
{
	\node   (root) {}
	child child {child {child child} child  } ;
	\node  at (root-1) {}; \node at (root-2) {};
	\node at (root-2-1) {}; \node at (root-2-2) {};
	\node  at (root-2-1-1) {}; \node at (root-2-1-2) {};
}

\DeclareSymbolNew{35}{-12}{\distC}{\distC}
{
	\node   (root) {}
	child child {child child {child child} } ;
	\node  at (root-1) {}; \node at (root-2) {};
	\node at (root-2-1) {}; \node at (root-2-2) {};
	\node  at (root-2-2-1) {}; \node at (root-2-2-2) {};
}

\DeclareSymbolNew{36}{-12}{\distC}{\distC}
{
	\node   (root) {}
	child child {child child {child child child} } ;
	\node  at (root-1) {}; \node at (root-2) {};
	\node at (root-2-1) {}; \node at (root-2-2) {};
	\node  at (root-2-2-1) {}; \node at (root-2-2-2) {};
    \node at (root-2-2-3) {};
}

\DeclareSymbolNew{37}{-12}{\distC}{\distC}
{
	\node   (root) {}
	child child {child {child child child} child  } ;
	\node  at (root-1) {}; \node at (root-2) {};
	\node at (root-2-1) {}; \node at (root-2-2) {};
	\node  at (root-2-1-1) {}; \node at (root-2-1-2) {};
    \node at (root-2-1-3) {};
}

\DeclareSymbolNew{38}{-12}{21}{\distC}
{
	\node   (root) {}
	child {child child child} child {child child};
	\node  at (root-1) {}; \node at (root-2) {};
	\node at (root-1-1) {}; \node at (root-1-2) {};
    \node at (root-1-3) {};
	\node  at (root-2-1) {}; \node at (root-2-2) {};
}

\DeclareSymbolNew{39}{-12}{21}{\distC}
{
	\node   (root) {}
	child {child child} child {child child child};
	\node  at (root-1) {}; \node at (root-2) {};
	\node at (root-1-1) {}; \node at (root-1-2) {};
	\node  at (root-2-1) {}; \node at (root-2-2) {};
    \node at (root-2-3) {};
}

\title{Local well-posedness for the fifth-order KdV equation in Fourier-Lebesgue spaces}

\date{\today}
\author{Danilo Carneiro}

\begin{document}
\maketitle

\begin{abstract}
	We consider the Cauchy problem for the fifth-order Korteweg-de Vries equation on the real line, posed in the Fourier-Lebesgue spaces $\mathcal{F}L^{s,p}(\mathbb{R})$. Via an infinite normal form reduction and a nonlinear change of variables, we are able to transform the nonlinearities in a way that isolates the good and bad frequency regimes, obtaining a new fifth-order KdV-type equation in which each nonlinearity is better behaved, at the expense of having to deal with an infinite number of nonlinearities and much higher complexity in each term. By doing this, we manage to prove local well-posedness for this equation in low-regularity Fourier-Lebesgue spaces via frequency-restricted estimates. By inverting the transformation, we prove the local well-posedness of the fifth-order KdV equation, improving upon the current best result in this direction.
\end{abstract}

\section{Introduction}

    \subsection{Motivation and main results}

The purpose of this paper is to study the Cauchy problem associated with the fifth-order Korteweg-de Vries equation on the real line $\R$:
\begin{align}\label{5kdv}
\begin{cases}
	\dt u -\dx^5 u = c_1\dx(u\dx^2 u) + c_2\dx( (\dx u)^2)+ c_3\dx(u^3),\qquad (x,t)\in \R\times\R,\\
	u(x,0)=u_0,
\end{cases}
\end{align}
where $u(x,t)$ is a real-valued function. This is a physically interesting model, since it arises as a particular case of a long-wave approximation to higher-order water waves models in the theory of internal waves between two bodies of immiscible fluid (see \cite{CGK}, \cite{Olver}, \cite{PonceWW} and the references therein). For a particular choice of the coefficients $c_1,c_2$ and $c_3$, equation \eqref{5kdv} is completely integrable and is the second equation in the KdV hierarchy
\begin{align}\label{KdvHier}
	\begin{cases}
		\dt u+(-1)^{j+1} \dx^{2j+1} u + P(u,\dots,\dx^{2j}u)=0, \qquad j\geq 1,\\
		u(x,0)=u_0,
	\end{cases}
\end{align}
where $P$ is a real polynomial on $\R^{2j+1}$. It has been known since \cite{GGKM} (see also \cite{MGK} and \cite{ZF}) that the KdV equation 
\begin{align}\label{kdv}
	\dt u + \dx^3u - \dx(u^2)=0, 
\end{align}
is a completely integrable system, in the sense that it possesses a Lax pair and an infinite number of polynomial conservation laws, each adapted to the regularity of a Sobolev space $H^k(\R)$, for $k\geq 0$. The first three are  
\begin{align}
	M(u)&= \int u\, dx,\\
	E_0(u)&= \int u^2\, dx,\\
	E_1(u)&= \int \frac{1}{2}(\dx u)^2 + \frac{1}{3}u^3 \, dx.
\end{align}
If we consider the next conservation law, adapted to $H^2(\R)$ regularity, 
\begin{align}
	E_2(u)= \int \frac{1}{2}(\dx^2u)^2 + 5u(\dx u)^2 + \frac{5}{2}u^4 \, dx,
\end{align}
then equation \eqref{5kdv}, with $c_1=-10$, $c_2= -5$ and  $c_3=10$, is the flow generated by the quantity $E_2$, that is, 
\begin{align}
	\dt u(t) = \dx \nabla_uE_2(u)(t),
\end{align}
and $E_2$ is called the energy of equation \eqref{5kdv}.

Since it is the equation that comes right after the KdV in the hierarchy, equation \eqref{5kdv} has been extensively studied in the last few decades. We list some of the main results in the direction of well-posedness in the classical Sobolev spaces: Ponce \cite{PonceWW} proved local well-posedness of \eqref{5kdv} in $H^s(\R)$ for $s\geq 4$ via a parabolic regularization argument. Later, Kwon \cite{KwonKdv}, using a modified energy method, improved this result to $s> 5/2$. Kenig and Pilod \cite{KP}, and simultaneously Guo, Kwak and Kwon \cite{GKK}, proved global well-posedness in the energy space $H^2(\R)$. The authors in \cite{KP} used a frequency-localized energy estimate on short-time Bourgain spaces, following a technique introduced by Ionescu, Kenig and Tataru \cite{IKT}. This was, essentially, the lowest regularity one could achieve using solely Fourier-analytic methods. In \cite{KV}, Killip and Visan overcame this difficulty by heavily exploring its complete integrability. In that paper, they prove the sharp well-posedness for the KdV equation \eqref{kdv}, namely, well-posedness in $H^s(\R)$ for $s\geq-1$, and also prove that equation \eqref{5kdv} is well-posed in $H^s(\R)$ for $s\geq 0$. Later, Bringmann, Killip, and Visan \cite{BKV} explored a smoothing effect, obtained for the solutions of \eqref{5kdv}, to prove that \eqref{5kdv} is globally well-posed in $H^s(\R)$ for $s\geq -1$.

One common feature of all the works above is that none of the proofs is based on a direct application of a fixed point theorem in Sobolev spaces. The reason is that any proof of well-posedness via a contraction mapping argument on a particular function space would imply that the data-to-solution map is infinitely many times differentiable. However, Pilod \cite{Pilod}, using a method developed by Molinet, Saut and Tzvetkov \cite{MST} for the Benjamin-Ono equation, proved that the data-to-solution map for equation \eqref{KdvHier} in Sobolev spaces $H^s(\R)$ is never $C^2$ at the origin, for any $s\in \R$ and $j\geq 2$. Kwon \cite{KwonKdv} improved this result by proving that it is not uniformly continuous for $s>5/2$ and $s>0$ in the integrable case. Formally, the main obstruction to the fixed point argument is the interaction between high and low frequencies in the nonlinear term $\dx (u\dx^2u)$, which cannot be controlled by the smoothing properties of the linear equation (see Remark \ref{Highlow} for a more detailed explanation).

That motivates us to make a different choice of function spaces. For example, in \cite{KPV1} and \cite{KPV2}, Kenig, Ponce and Vega studied the well-posedness of the KdV hierarchy in weighted Sobolev spaces, and Kato \cite{Kato} investigated the problem posed in $H^{s,a}(\R)$. Our work will focus on Fourier-Lebesgue spaces $\Ft L^{s,p}(\R)$. These spaces are defined by the norm 
\begin{align}
	\|u\|_{\Ft L^{s,p}}:= \|\jap{\xi}^s\Ft_x (u)\|_{L^p_\xi},
\end{align}
where $\Ft_x$ is the Fourier transform in the space variable. In fact, for $p=2$, this norm defines the usual Sobolev spaces $H^s(\R)$. We recommend the works \cite{CVV}, \cite{Chapouto}, \cite{Grunrock1} and \cite{Hormander} for a deeper investigation and generalizations of $\Ft L^{s,p}$ spaces.

The main benefits of working with these spaces are twofold:
\begin{enumerate}
	\item Although it is not possible to close a contraction mapping argument for $p=2$, this is not the case for larger values of $p$. In fact, we can prove (see Section \ref{FREsection}) that, for $p>4$, the problematic frequency interactions can be controlled.
	
	\item Larger values of $p$ usually imply estimates that are closer to the scaling-critical regularity.
\end{enumerate}
To see what we mean by scaling criticality, recall that if $u(x,t)$ is a solution to equation \eqref{5kdv} with initial data $u_0$, then, for $\lambda >0$, the function
\begin{align}
	u_\lambda(x,t):= \lambda^2 u(\lambda x, \lambda^5 t),
\end{align} 
is also a solution to \eqref{5kdv} with initial data $u_{0,\lambda}(x)=\lambda^2 u_0(\lambda x)$. Note that this leaves invariant the $\dot{\Ft L^{s,p}}$ norm for $s=-1-\frac{1}{p}$. In \cite{Grunrock2}, Gr\"unrock explores those two features to prove local well-posedness for the KdV hierarchy \eqref{KdvHier} in $\Ft L^{s,p}(\R)$ for $j\geq 2$, $2j\leq p < \infty $ and  $s> j-\frac{3}{2}-\frac{1}{2j} + \frac{2j-1}{2p}$. In particular, for $j=2$, this gives well-posedness for equation \eqref{5kdv} in $\Ft L^{s,p}(\R)$ for $4\leq p < \infty$ and $s> \frac{1}{4} + \frac{3}{2p}$, which is currently the best known result in the context of Fourier-Lebesgue spaces. The idea is to perform a fixed point argument on a generalization of the Bourgain spaces $X^{s,b}$, best suited for the Fourier-Lebesgue framework, namely the spaces $X^{s,b}_{p,q}(\R)$ defined by the norm
\begin{align}
	\|u\|_{X^{s,b}_{p,q}}:= \|\jap{\tau - \xi^5}^b\jap{\xi}^s\Ft_{x,t}(u)\|_{L^p_\xi L^q_\tau},
\end{align}
where $\Ft_{x,t}$ denotes the Fourier transform in the space and time variables.
In this paper, we improve this range of well-posedness with the following result:
\begin{theorem}\label{LWP}
(i) Let $4< p < \infty$ and 
	\begin{align}
		s>\max \left\{-\frac{1}{2}-\frac{1}{p},-\frac{2}{3}+ \frac{1}{p}, -1 + \frac{4}{p}\right\}.
	\end{align}
\noi 
Then there exists $b>\frac{1}{p'}$ such that, given $u_0\in \Ft L^{s,p}$, there exist $T>0$ and a unique solution $u(x,t)$ to equation \eqref{5kdv} with 
\begin{align}
	u\in X^{s,b}_{p}(0,T)\hookrightarrow C([0,T];\Ft L^{s,p}(\R)).
\end{align}
Moreover, the data-to-solution map is locally Lipschitz continuous.
\smallskip

\noi
(ii) If $p=\infty$ and $s>-\frac{1}{2}$, then there exist $0<b<1$ and $\tilde b >0$ such that, given $u_0\in \Ft L^{s,\infty}(\R)$, there exist $T>0$ and a solution to equation \eqref{5kdv} with 
\begin{align}
	u\in X^{s,b}_{\infty,\infty}(0,T)\cap X^{s,\tilde b}_{\infty,1}(0,T)\hookrightarrow L^\infty([0,T];\Ft L^{s,\infty}(\R)),
\end{align}
where the map $u_0\mapsto u$ is a continuous, not necessarily unique, extension of the data-to-solution map defined for smooth initial data. Moreover,
\begin{align}
	e^{-t\dx^5}u(t)\in C([0,T];\Ft L^{s,\infty}(\R) ),
\end{align}  
and the data-to-solution map is locally Lipschitz continuous. 
\end{theorem}

\begin{remark}
	The fact that we can obtain well-posedness in the same range of $p$ as in \cite{Grunrock2} is no coincidence. In fact, in that paper, Gr\"unrock proves that the data-to-solution map is never $C^2$ at the origin for $2\leq p <4$ with a technique similar to the one used by Pilod in \cite{Pilod}.
\end{remark}

\begin{remark}
In Theorem \ref{LWP}, for $p<\infty$, the data-to-solution map is understood as the unique, continuous extension of the data-to-solution map of equation \eqref{5kdv}
\begin{align}
	\widetilde \Psi: \Ft L^{s',p}(\R)\rightarrow X^{s',b}_{p}(0,T),
\end{align}
for $s'\gg 1$, defined for smooth initial data.
\end{remark}
\begin{remark}\label{paremeters}
	For simplicity, we assume $c_1=c_2=-1$ and $c_3=1$, as there is no loss of generality in the proof of local well-posedness.
\end{remark}
\subsection{Description of the method}

We give a brief overview of the method used in the proof of Theorem \ref{LWP}, but first we comment on one of the restrictions on the regularity, specifically $s> -\frac{1}{2}-\frac{1}{p}$. As was pointed out above, the scaling-critical space for equation \eqref{5kdv} is $\Ft L^{s,p}(\R)$ for $s=-1 -\frac{1}{p}$. Recently, in \cite{CCR}, Chapouto, Correia and Ramos pursued an improvement of the results of \cite{Grunrock2} for the KdV equation. In that paper, the authors refer to the quantity $s_c(p)=-1-\frac{1}{p}$ as the critical scale and also define a new quantity,
\begin{align}
	s_{H^{-1}}(p)=-\frac{1}{2}-\frac{1}{p},
\end{align}
which they call the Fourier-Lebesgue regularity at the $H^{-1}$-scale. The name refers to the fact that, for $p=2$, $s_{H^{-1}}(p)$ is the lowest regularity for which one can achieve well-posedness for the KdV. In \cite{CCR}, the authors prove that, for $2\leq p \leq \infty$ and $s<s_{H^{-1}}(p)$, the equation is ill-posed, and, for large $p$, they prove that the KdV is well-posed in $\Ft L^{s,p}(\R)$ for $s>s_{H^{-1}}(p)$.

In this paper, we obtain Theorem \ref{LWP} by closely following their ideas, adapted to the fifth-order KdV equation. The method consists of two main steps. The first one is to apply a technique developed in \cite{BIT} as an adaptation of an approach of Awad \cite{Awad}, which took advantage of time averaging to show how finite-time blowup can be prevented for two-dimensional rotating inviscid Burgers equations, and which has been widely used in many other works in various contexts (see \cite{CKV}, \cite{CS}, \cite{GKO} and the references therein), known as the Poincaré-Dulac normal form reduction and consists in performing a differentiation by parts in the integral term of the Duhamel formulation of the equation, in order to eliminate the bad frequency regimes. For illustration, consider a general dispersive PDE of the form  
\begin{align}\label{genPDE}
    \dt u-iL(D)u=N[u],
    \end{align}
where $L$ is a pseudo-differential operator with a real symbol, that is, $L(D)u=[L(\xi)\ft u]^\vee$ for a real function $L$. Also, $N$ is a nonlinearity of the form
		\begin{align}\label{nonlinIntro}
			\Ft_x (N[u_1,\dots, u_k])(\xi)=\int_{\xi=\xi_1+\dots+\xi_k} m(\xi_1,\dots,\xi_k)\prod_{j=1}^k\ft{u}_j(\xi_j) d\xi_1\cdots d\xi_{k-1}, 
		\end{align}
where $m$ denotes a Fourier multiplier, and $N[u,\dots,u]:=N[u]$. The Duhamel formulation for \eqref{genPDE} is 
\begin{align}
	u(t)= e^{itL(D)}u_0 + \int_0^t e^{i(t-t')L(D)}(N[u(t')]) dt'.
\end{align}
Assume, for simplicity, that the nonlinearity has order $k=2$. In order to isolate the nonlinear contribution, we consider the change of variables $v(t)= e^{-itL(D)}u(t)$ and apply the Fourier transform to obtain 
\begin{align}\label{v0iter}
	\ft v(t)& = \ft u_0 + \int_0^t \int_{\xi=\xi_1+\xi_2}e^{-it'L(\xi)} m(\xi_1,\xi_2)\ft{u}(\xi_1)\ft{u}(\xi_2) d\xi_1 dt'\\
	& = \ft u_0 + \int_0^t \int_{\xi=\xi_1+\xi_2}e^{-it'(L(\xi)-L(\xi_1)-L(\xi_2))} m(\xi_1,\xi_2)\ft{v}(\xi_1)\ft{v}(\xi_2) d\xi_1 dt'.
\end{align}
We split the frequency region into the sets $A$ and $A^c$, where the set $A$ represents the "good" region. That essentially means the region where we can estimate the integral term at low regularity. We then use the formula 
\begin{align}
	e^{itg}F(t)=\dt\left(\frac{e^{itg}}{ig}F(t)\right) -  \frac{e^{itg}}{ig}\dt F(t),
\end{align}
to get 
\begin{align}\label{diffByPartsIntro}
\ft v(t)&= \ft u_0 +\int_0^t \int_{A}e^{-it'\Phi} m(\xi_1,\xi_2)\ft{v}(\xi_1)\ft{v}(\xi_2) d\xi_1dt' - \left[ \int_{A^c}\frac{e^{-it'\Phi}}{i\Phi} m(\xi_1,\xi_2)\ft{v}(\xi_1)\ft{v}(\xi_2) d\xi_1	\right]_{t'=0}^{t'=t}\\
& \quad + \int_0^t\int_{A^c}\frac{e^{-it'\Phi}}{i\Phi} m(\xi_1,\xi_2)\dt (\ft{v}(\xi_1)\ft{v}(\xi_2) )d\xi_1,
\end{align}
where $\Phi=L(\xi)-L(\xi_1)-L(\xi_2)$. Lastly, we differentiate \eqref{v0iter} in time and replace into \eqref{diffByPartsIntro} to get
\begin{align}
	\ft v(t)&= \ft u_0 +\int_0^t \int_{A}e^{-it'\Phi} m(\xi_1,\xi_2)\ft{v}(\xi_1)\ft{v}(\xi_2) d\xi_1dt' - \left[ \int_{A^c}\frac{e^{-it'\Phi}}{i\Phi} m(\xi_1,\xi_2)\ft{v}(\xi_1)\ft{v}(\xi_2) d\xi_1	\right]_{t'=0}^{t'=t}\\
& \quad + \int_0^t\int_{A^c\cap \xi=\xi_{11}+ \xi_{12}+\xi_2}\frac{e^{-it'\Psi_1}}{i\Phi} m(\xi_1,\xi_2) m(\xi_{11},\xi_{12})\ft{v}(\xi_{11})\ft{v}(\xi_{12})\ft{v}(\xi_2) d\xi_1 d\xi_{11}\\
& \quad + \int_0^t\int_{A^c\cap \xi=\xi_1+ \xi_{21}+ \xi_{22}}\frac{e^{-it'\Psi_2}}{i\Phi} m(\xi_1,\xi_2) m(\xi_{21},\xi_{22})\ft{v}(\xi_{1})\ft{v}(\xi_{21})\ft{v}(\xi_{22}) d\xi_1 d\xi_{21},
\end{align}
where $\Psi_1= \Phi + L(\xi_1) - L(\xi_{11})-L(\xi_{12})$ and $\Psi_2= \Phi + L(\xi_2) - L(\xi_{21})-L(\xi_{22})$. Note that, by applying this method once, we have gained regularity from the appearance of the phase function in the denominator of the last three terms, which, in theory, should increase our chances of estimating the "bad" region $A^c$, as long as the phase does not vanish. However, we just postponed the problem, since we still have to deal with the "good" and "bad" regions of the variables $(\xi_{11},\xi_{12})$ and $(\xi_{21},\xi_{22})$. That induces the idea of repeating this process infinitely many times, which is exactly what the authors do in \cite{CCR} for the KdV equation. For example, in \cite{CLS}, Correia, Linares and Silva perform this technique only a finite number of times in order to obtain sharp well-posedness for a coupled KdV--Schr\"odinger system of equations.

The main novelty of this work, in comparison to \cite{CCR}, is the following. Since the classical KdV has only one quadratic nonlinearity, the process of differentiation by parts always splits a variable $\xi_\star$ into two variables $\xi_{\star1},\xi_{\star2}$. However, in the case of equation \eqref{5kdv}, we must deal with two nonlinearities of order $2$ and a nonlinearity of order $3$. This simple observation has algebraic and analytical consequences throughout the whole process of proving local well-posedness, from the infinite normal form reduction to the multilinear estimates necessary for the fixed point argument, which we explain in detail in Sections \ref{nfr} and \ref{analysis}. 

The second main step of the method has to do with the boundary term of the form
\begin{align}
	\left[ \int_{A^c}\frac{e^{-it'\Phi}}{i\Phi} m(\xi_1,\xi_2)\ft{v}(\xi_1)\ft{v}(\xi_2) d\xi_1	\right]_{t'=0}^{t'=t},
\end{align}
that arises in every step of the process. Because they lack the presence of a time integral, estimates in Bourgain-type spaces become more difficult. The idea to bypass this problem is to introduce a nonlinear change of variables in equation \eqref{5kdv}, in a way that eliminates all the boundary terms that appear in the normal form reduction. We recommend the works \cite{IT}, \cite{KV}, \cite{MP}, \cite{Takaoka} and \cite{Tao}, where the idea of using a gauge transformation to ameliorate the problematic features of a differential equation has been used before. We define the new variable $z(x,t)$ by
\begin{align}\label{gaugeInverse}
	z = \mathcal{G}[u],
\end{align}
where $\mathcal{G}^{-1}$ is defined in Subsection \ref{gaugeSubsec}. Formally, if $u(x,t)$ is a solution to equation \eqref{5kdv}, then $z(x,t)$ satisfies another fifth-order KdV equation of the form
\begin{align}\label{formalGauge}
\dt z 
- \dx^5 z
= \sum_{j=1}^\infty N_j[z],
\end{align}
where the nonlinearities $N_j$ are of order $k\in [j+1, 2j+1]$. In fact, the nonlinearities appearing in \eqref{formalGauge} have an explicit form that makes them much better behaved if one intends to perform a frequency analysis. The price we pay is having to deal with an infinite number of nonlinearities of increasing complexity. In Section \ref{mainResult}, we prove the well-posedness of equation \eqref{formalGauge}, namely
\begin{theorem}\label{LWPgauge}
(i)	Let $4<p<\infty$ and 
	\begin{align}
		s>\max \left\{-\frac{2}{3}+ \frac{1}{p}, -1 + \frac{4}{p}\right\}.
	\end{align}
Then there exists $b>\frac{1}{p'}$ such that, given $T>0$, there exists $\delta=\delta(T)>0$ such that, for every $z_0\in \Ft L^{s,p}(\R)$ with $\|z_0\|_{\Ft L^{s,p}}<\delta$, there exists a unique solution $z(t)$ to equation \eqref{formalGauge} with 
\begin{align}
	z\in X^{s,b}_{p}(0,T)\hookrightarrow C([0,T];\Ft L^{s,p}(\R)).
\end{align}
Moreover, the data-to-solution map is Lipschitz continuous.
\smallskip

\noi
(ii) If $p=\infty$ and $s>-\frac{2}{3}$, then there exist $0<b<1$ and $\tilde b >0$ such that, given $T>0$, there exists $\delta=\delta(T)>0$ such that, for every $z_0\in \Ft L^{s,\infty}(\R)$ with $\|z_0\|_{\Ft L^{s,\infty}}<\delta$, there exists a unique solution to equation \eqref{formalGauge} with 
\begin{align}
	z\in X^{s,b}_{\infty,\infty}(0,T)\cap X^{s,\tilde b}_{\infty,1}(0,T)\hookrightarrow L^\infty([0,T];\Ft L^{s,\infty}(\R)),
\end{align}
and
\begin{align}
	e^{-t\dx^5}z(t)\in C([0,T];\Ft L^{s,\infty}(\R) ).
\end{align}  
Moreover, the data-to-solution map is Lipschitz continuous.

\end{theorem}

After formally deriving equation \eqref{formalGauge} and proving well-posedness for it, the idea is to prove the invertibility of the gauge transformation $\mathcal{G}$ in the function spaces where we find the solutions. We then define the function $u(x,t)$ by \eqref{gaugeInverse} and prove that it is the solution we seek to equation \eqref{5kdv}. The key ingredient in proving the first of these three steps is the adaptation, to the Fourier-Lebesgue framework, of the frequency-restricted estimates developed by Correia, Oliveira and Silva in \cite{COS} (see also \cite{CLS}). Those estimates essentially reduce the work of proving multilinear estimates in Bourgain spaces $X^{s,b}$ to proving integral estimates involving the symbol of the nonlinearity on restricted regions of the convolution space. In \cite{CCR}, the authors prove a frequency-restricted estimate of this nature, adapted to $L^\infty$-based spaces. They also use the existing theory on $L^2$-based spaces to perform an interpolation argument and obtain multilinear estimates for $2\leq p \leq \infty$. In our case, since the frequency interactions in the nonlinearities of equation \eqref{5kdv} do not allow us to prove this type of estimate in $L^2$-based spaces, we must prove frequency-restricted estimates directly in $L^p$-based spaces (see Proposition \ref{propLpEst}).

We stress which parts of the argument are adapted from \cite{CCR}. The tree formalism of Subsection \ref{notTree}, the scheme of the infinite normal form reduction and the construction of the gauge transformation follow that work, with the modifications required by nodes of two different arities. The original contributions of the present work are the ones described above: the classification of the surviving multipliers, which splits into five families instead of four, and the frequency-restricted estimates of Proposition \ref{propLpEst}, which must be proved directly in $L^p$-based spaces, since the interpolation argument of \cite{CCR} is unavailable here.

\begin{remark}
	The first of these contributions actually leads to a more general application of the method. The authors of \cite{CCR} refer to the cancellations of the boundary terms in their gauged equation as "algebraic miracles". By adapting their argument, we see that the same miracle arises in the derivation of equation \eqref{formalGauge}. In fact, one can see from the proofs of the lemmas in Section \ref{nfr} that the same principle should apply to equations with nonlinearities of the form 
	\begin{align}
		N[u]= \sum_{k=2}^m N_k[u],
	\end{align}
	where $N_k$ is a nonlinearity of order $k$ of the form \eqref{nonlinIntro}. In particular, the equations in the KdV and mKdV hierarchies satisfy this condition. The shortcoming of this approach is that the equivalent of Lemma \ref{Nell} would result in nonlinearities that require a much greater effort to bound.
\end{remark}

\begin{remark}
	Although exploring the integrability of the equation might be a promising strategy for getting closer to sharp well-posedness, the method we use is totally independent of the complete integrability structure. 
\end{remark}
\medskip

The paper is organized as follows. In Section \ref{nfr} we introduce the notation of trees, which allows us to keep track of all the relevant objects in the infinite normal form reduction, and properly define the gauge transformation. In Section \ref{analysis} we define the function spaces in which the solutions lie, prove the invertibility of the gauge transformation, and introduce the frequency-restriction method for the nonlinear estimates. Section \ref{mainResult} is devoted to the proof of the well-posedness results, Theorems \ref{LWP} and \ref{LWPgauge}. 

\subsection{Notation}\label{notation1}
For any positive numbers $a$ and $b$, we write $a\les b$ whenever there exists a constant $C>0$ independent of $a$ and $b$ such that $a\leq Cb$. If, in any calculation, the constant $C>0$ is fixed and $\alpha,\beta$ are positive numbers such that $C \alpha <\beta$, we say that $\alpha \ll \beta $. We also denote $a\sim b$ when $a\les b$ and $b\les a$, $a \simeq b$ when $\big|a-b\big|\ll \max\{a,b\}$ and $a\vee b=\max\{a,b\}$. Moreover, for $\alpha \in \R$ we denote $\alpha+= \alpha + \varepsilon$ for some small $\varepsilon>0$ (analogously, we define $\alpha-$). Given a function $u(x,t)$, we denote by $\ft{u}:=\Ft_x(u)$ and $\Ft_t(u)$ the Fourier transforms of $u$ with respect to space and time, respectively. Given a measurable set $K\subseteq \R$, we define the sharp Fourier cutoff $P_K$ by 
\begin{align}
	\Ft_x(P_Ku) = \ind_K(\xi)\Ft_x(u)(\xi).
\end{align}
For a given $N\in \N$, we denote $P_N=P_{[-N,N]}$ and $P_{>N}= 1-P_N$.
\vspace{1cm}

\noi
\textbf{Acknowledgements.} This work was partially supported by Conselho Nacional de Desenvolvimento Científico e Tecnológico (CNPq) grant 140380/2024-8. The author is also grateful to professor Felipe Linares and João Ramos for the discussions related to this work.
\vspace{1cm}

\noi
\textbf{AI disclaimer.} The author reports generative AI was not used for obtaining any of the mathematical results of this manuscript.
\section{Infinite normal form reduction}\label{nfr}

In this section, we closely follow the construction made in Section 2 of \cite{CCR}, where the authors derive their Gauged KdV equation. Essentially, the argument is based on making an infinite number of differentiations by parts in time, and introducing a gauge transformation in the resulting equation, that way obtaining helpful cancellations, and arriving at equation \eqref{formalGauge}. The arguments in that work, only need to consider binary trees, since the classical KdV equation only has a quadratic nonlinearity. For our case, we need to adapt those ideas to the case where the trees can be either binary or ternary in each generation, therefore it is necessary for us to extend the notation they use.

\subsection{Notation: Index by trees}\label{notTree}

This subsection is dedicated to introducing the necessary objects, namely trees, and developing all the notation needed to describe the infinite normal form reduction. As was said before, for equation \eqref{5kdv}, we have to account for trees that split into two and three nodes and consider those two cases separately.

\begin{definition}\label{defTree}
 A tree $\TT$ is a finite partially ordered set (with partial order $\leq$) satisfying the following properties:

\begin{enumerate}
\item[(i)] Let $a,b,c,d\in \TT$. If $a\leq  b\leq  d$ and $a\leq c\leq d$, then we have $b\leq c$ or $c\leq b$.

\smallskip 
\item[(ii)] The set $\TT$ is the disjoint union of sets $\TT^0$ and $\TT^\infty$, which are, respectively, the \textit{non-terminal} and \textit{terminal} nodes of $\TT$. When a node $a\in \TT$ has no children it is called a \textit{terminal node} or a \textit{leaf}. A \textit{non-terminal node} $a\in\TT$ is a node with two or three children. If it has exactly three children, they are called the \textit{left child}, the \textit{middle child} and the \textit{right child}. Otherwise, there are only a \textit{left child} and a \textit{right child}. Also, we write $\TT^0_2$ and $\TT^0_3$ for the sets of \textit{non-terminal} nodes with two and three children, respectively. 

\smallskip 
\item[(iii)] There exists a unique minimal element $\rooot \in \TT$ such that $\rooot\leq a$, for every $a\in \TT$.

\smallskip 
\item[(iv)] Given $a\in \TT\setminus \{ \rooot \}$, we say that an element $b\in \TT^0$ is the parent of $a$ if $b\neq a$, $b\leq a$ and $b \leq c \leq a$ implies $c=a$ or $c=b$. Of course the element $b$, defined this way, is unique and $a$ is a child of $b$.

\end{enumerate}

\end{definition}

\begin{definition}\label{sizeTree} Given $j\in\N$, we denote the collection of trees in the $j$-th generation (i.e., with $j$
parental nodes) by $\Tr_j$. 
\end{definition}
\begin{remark}
It is useful to have in mind that a tree $\TT$ is $\Tr_j$, if that were $j$ times where a node had to split into two or three children.
\end{remark}
From Definition \ref{defTree}, it follows that 
\begin{align}
| \TT^0 |  = j \quad \text{and} \quad j+1\leq|\TT^\infty| \leq 2j+1.
\end{align}
To estimate $|\Tr_j|$, we refer to the theory of Fuss-Catalan numbers (see \cite{LW}, for a short overview). For us, it is not necessary to obtain this number explicitly. The only important feature is that it grows exponentially with $j$.

\begin{remark} 
Note that from Definition \ref{defTree}, given a node $a\in \TT$, that is not the root node, we can associate a, unique, parent node to $a$. If we were dealing only with binary trees, the function $s:\TT\setminus\{\rooot\}\to \TT$ that associates, to each node, its only sibling would be well-defined. However, since a node can have up to three children, that cannot be done. Nevertheless, we define the sibling of a node $\star$, when there is no ambiguity. That is the content of the next definition.
\end{remark}

\begin{definition}\label{pbf}
Let $\TT$ be a tree in the sense of Definition \ref{defTree}. 

\begin{enumerate}

\smallskip
\item[(i)] We define the function $\mathbf{p}: \TT\setminus\{\rooot \}\to \TT$ such that $\mathbf{p}(\star)$ is the parent node of $\star$.

\smallskip
\item[(ii)] If $\star \in \TT$ and $\mathbf{p}(\star)\in \TT^0_2$, we define $s(\star)$ as the unique sibling of $\star$, that is, the unique node in $\TT$ such that $\mathbf{p}(s(\star))=\mathbf{p}(\star)$. If $\mathbf{p}(\star)\in \TT^0_3$ we define $s_1(\star)$ and $s_2(\star)$ as the siblings of $\star$.

\smallskip
\item[(iii)] 
Given $\bul\in \TT^0_2$, we say $\bul$ is a \textit{final parent} if its children $\bul1, \bul2 \in \TT^\infty$. Naturally, we can define a final parent in $\TT^0_3$. The set of final parents is denoted by $\TT^{0,f}$, and we have $\TT^{0, f}=\TT^{0, f}_2\cup \TT^{0, f}_3$, where $\TT^{0, f}_i= \TT^0_i\cap \TT^{0, f}$ for $i=2,3$.

\end{enumerate}

\end{definition}

\begin{remark} In item $\textit{(ii)}$, we assure that there is no ambiguity in not specifying which sibling is $s_1(\star)$ and $s_2(\star)$. In fact, the only information that is going to be relevant for us, is that $\star$ has two different siblings.
\end{remark}

\begin{definition}
	Given a tree $\TT\in \Tr_j$, we define a function $\vec{\xi}_{\TT} : \TT\to \R$ (and denote $\vec{\xi}(\star):= \xi_\star$ for $\star \in \TT$), that satisfies
\begin{align}
\xi_\star = \xi_{\star1} + \xi_{\star2}, \quad \star\in \TT^0_2,\quad
\text{and} \quad
\xi_\star = \xi_{\star1} + \xi_{\star2}+\xi_{\star3}, \quad \star\in \TT^0_3.
\end{align}
We also refer to $\vec \xi$ as the vector $ (\xi_\star)_{\star\in \TT}\in \R^{|\TT|}$. Moreover, we define the set $\G_{\TT}$ as the convolution hyperplane associated with $\TT$:
\begin{align}
\G_{\TT} :=  \big\{ \vec \xi \in \R^{|\TT|}: \ \xi_\star = \xi_{\star1} + \xi_{\star2},  \ \star \in \TT^0_2,\quad 
 \text{and} \quad
\xi_\star = \xi_{\star1} + \xi_{\star2}+\xi_{\star3}, \quad \star\in \TT^0_3 \big\}. 
\end{align}
We will, often, use the notation 
\begin{align}
	\int_{\G_\TT} F(\vec{\xi}) d\vec{\xi},
\end{align}
to refer to the integral of a function that depends on the variables $\xi_\star, \star\in \TT$ for a fixed tree $\TT$, where $d\vec{\xi}$ is the $n-1$-dimensional volume measure of the hyperplane $\G_\TT$, where $n=|\TT^\infty|$.
\end{definition}
\noi
For $\TT \in \Tr_j$, we also define the phase function associated with $\TT$ and, for each non-terminal node, a multiplier. In the next subsection, this will encode the complexity of the symbols present in the nonlinearities of equation \eqref{formalGauge}.

\begin{definition}\label{phaseDef}
Given a tree $\TT$, we define the \textit{phase function} $\phi(\TT)$ by
\begin{align}
\phi(\TT)
:=
- \xi^5 + \sum_{\bul\in \TT^\infty} \xi_\bul^5. 
\end{align}
Given a parent node $\star\in\TT^0_2$, it is also useful to consider the phase function associated with the tree $\overset{\star}{\<12>}$ (analogously for $\star \in \TT^0_3$)
\begin{align}
\phi(\star): = \phi (\overset{\star}{\<12>})=- \xi^5_\star + \xi^5_{\star1} + \xi^5_{\star2}. 
\end{align}
Essentially, this represents the phase function of the truncated tree containing only $\{\star,\star1,\star2\}$.
\noi 
Also, for $\star\in \TT^0_i$, we define the multiplier $K_\star^i$ given by
\begin{align}
K^i_{\star} := \frac{m_i(\xi_{\star},\xi_{\star1},\xi_{\star2})}{\phi(\star)},
\end{align}
where 
\begin{align}
	m_2(\xi_{\star})= \xi_\star\xi_{\star1}(\xi_{\star2}+\xi_{\star 1}) \quad \text{and} \quad m_3(\xi_\star):= \xi_\star.
\end{align} 
Note that these symbols correspond to the quadratic and cubic nonlinearities of \eqref{5kdv} (see Remark \ref{paremeters}). When $\star = \rooot$, we denote $K^i_\star: = K^i$.
\end{definition}

\begin{remark}\label{addProp}
	One can easily check, from Definition \ref{phaseDef}, that the phase function $\phi(\TT)$ satisfies 
	\begin{align}\label{addPropEq}
		\phi(\TT) = \sum_{\star \in \TT^0} \phi(\star).
	\end{align}
\end{remark}

\begin{definition}\label{integralFunc}
	For a tree $\TT$, a multiplier $m:\R^{|{\TT}|}\to \mathbb{C}$, and a
function $v: \R\times \R \to\R$, we define the following integral functional, given by
\begin{align}
I(\TT, m; v)(t) :=   i \int_{\G_{\TT}}
e^{it\phi(\TT)}m(\vec{\xi})
\prod_{\bul\in \TT^\infty}  \ft v(\xi_{\bul},t) d\vec{\xi}.
\end{align}
\end{definition}

It will be clear, in the next subsection, that, each time a node is split into two or three leaves, corresponds to one new iteration of the normal form reduction. If one consider a tree $\TT$, that arises after $j$ iterations of this procedure, then the tree associated to the $(j+1)-th$ iteration corresponds to concatenating $\<12>$ or $\<13>$ to one of the leaves of $\TT$. Also note that, if a tree $\TT$ arises after $j$ iterations, then it must have come from concatenating $\<12>$ or $\<13>$ to one of the leaves of a tree in $\Tr_{j-1}$. These observations, naturally, lead us to the following definition.

\begin{definition} 
Given $ \star \in \TT^\infty$, we define the tree
\begin{align}
\TT \overset{\star}{\oplus} \<12>
: = \TT \cup \{\star1, \star2\},
\end{align}
by adding $\star$ to the set of final parents with two children, and adding its children $\star1, \star 2$ to the leaves of the resulting tree. Similarly, we can define 
\begin{align}
\TT \overset{\star}{\oplus} \<13>
: = \TT \cup \{\star1, \star2, \star3\}.
\end{align}
Also, for a final parent $\star  \in \TT^{0,f}_2$
\begin{align}
\TT \ominus \star 
: = \TT \setminus \{ \star1, \star2  \}
\end{align}
represents the tree that arises by removing the children $\star1, \star2$ of $\star$
from $\TT$. The definition of $\TT \ominus \star$ when $\star \in \TT^{0,f}_3$ is analogous. For a set $P\subseteq \TT^{0,f}$, the tree
\begin{align}
\TT \ominus P: =
 \bigcap_{\star \in P} ( \TT \ominus \star), 
\end{align}
corresponds to performing the above procedure on all nodes $\star \in P$.

\end{definition}

\subsection{First and second iterations}\label{Iteration12}
In this subsection, we calculate the first and second iterations of the normal form reduction. As we intend to perform an infinite number of iterations, this helps give an intuition for the overall procedure. The method formally consists of isolating the nonlinearity in equation \eqref{5kdv} by applying the linear group, at time $-t$, to the solution $u(t)$ of the integral equation associated to equation \eqref{5kdv} (we call this new function $v(t)$), and obtaining a formula for the time derivative of $v(t)$. After that, we follow the algorithm below:
\begin{enumerate}
	\item We separate the domain of integration, of the terms that contain the trees of the highest generation, into a "good" and a "bad" region, the good region, being a subset where we can estimate the integral, in low-regularity spaces.
	\item We rearrange the multipliers.
	\item In the bad region, we use the Leibniz rule to perform a differentiation by parts inside the integral.
	\item That gives rise to another time derivative of $v(t)$ inside the integral term, so we substitute the formula we got and repeat the process.
\end{enumerate} 
\begin{remark}
	It is not clear, at first, what is the meaning of rearranging the multipliers. For example, in the first iteration, that step just means doing nothing. From the second iteration onwards, the reason we need this step will be clearer. 
\end{remark}
In practice, the algorithm is as follows. Consider the Duhamel formula for the solution of equation \eqref{5kdv}
\begin{align}
	u(t)= e^{t\dx^5}u(0) + i\int_0^t e^{(t-t')\dx^5}(N_2[u(t')] + N_3[u(t')])dt',
\end{align}
where $N_2$ and $N_3$ are the quadratic and cubic nonlinearities. Applying the linear group, taking a Fourier transform and taking a time derivative, we get 
\begin{align}\label{defV}
	\dt \ft v(t)& : =\dt \Ft_x \big[e^{-t\dx^5}u(t)\big] \\
	& = i \int_{\xi=\xi_1+ \xi_2} e^{-it\xi^5}m_2\ft u(\xi_1)\ft u(\xi_2)d\xi_1 + i \int_{\xi=\xi_1+ \xi_2+ \xi_3} e^{-it\xi^5}m_3\ft u(\xi_1)\ft u(\xi_2) \ft u(\xi_3) d\xi_1 d\xi_2\\
	& = i \int_{\xi=\xi_1+ \xi_2} e^{-it(\xi^5-\xi_1^5-\xi_2^5)}m_2\ft v_1 \ft v_2 d\xi_1 + i \int_{\xi=\xi_1+ \xi_2 + \xi_3} e^{-it(\xi^5-\xi_1^5-\xi_2^5-\xi_3^5)}m_3\ft v_1 \ft v_2 \ft v_3d\xi_1d\xi_2,
\end{align}
where $\ft v_i:= \ft v(\xi_i,t)$. Using the notation of Subsection \ref{notTree}, identity \eqref{defV} becomes
\begin{align}\label{dtv2}
\dt\ft v(t) =  i \int_{\G_{\<12>}} e^{it \phi(\<12>)}  K^2 \phi(\<12>)   (\ft{v}_{1} \ft{v}_{2}) (t)
d\xi_{1} + i \int_{\G_{\<13>}} e^{it \phi(\<13>)}  K^3 \phi(\<13>)   (\ft{v}_{1} \ft{v}_{2} \ft{v}_3) (t)
d\xi_{1}d\xi_2.
\end{align}
Following the algorithm we define the good and bad regions. In fact, the normal form reduction works in the same way, if one consider any splitting of the space, into a set and its complement. The reason we define the good and bad sets, the way we do, is purely analytical. The intuition is to choose a set where $|\nabla \phi|$ is not too small. That allows us to perform a change of coordinates in one of the frequency variables and gain regularity when estimating the nonlinear terms. On the other hand, the bad must avoid the points where the phase function vanishes. As we intend to perform the same algorithm, infinitely many times, let us define the good and bad sets with respect to any node in a general tree.
\begin{definition}\label{goodSet}
	Given a node $\bul \in \TT$, we consider the following sets $A_\bul$, $B_\bul$, $A_\bul^c$ and $B_\bul^c$: 
\begin{align}
A_\bul& 
:=
 \big\{ (\xi_{\bul1}, \xi_{\bul2}) \in \R^2: \ \xi_\bul =
\xi_{\bul1}
+ \xi_{\bul2}, \ |\xi_{\bul1}| \vee  |\xi_{\bul2}|  \leq 1 
\ \text{or}
\ |\xi_{\bul1}| \vee |\xi_{\bul2}| \ge 1,\
|\xi_{\bul1} | \not \simeq |\xi_{\bul2}| 
 \big\} , \\
A_\bul^c & := \big\{ (\xi_{\bul1}, \xi_{\bul2}) \in \R^2: \ \xi_\bul =
\xi_{\bul1} +
\xi_{\bul2},\
|\xi_{\bul1}| \vee |\xi_{\bul2}| \ge1
 , |\xi_{\bul1} |  \simeq |\xi_{\bul2}| 
\big\} 
,
\end{align}
when $\bul\in \TT^0_2$, and 
\begin{align}
B_\bul & := \big\{ (\xi_{\bul 1}, \xi_{\bul2},\xi_{\bul3}) \in \R^3: \ \xi_{\bul1}+ \xi_{\bul2} +\xi_{\bul3}= \xi_\bul, \  |\xi_{\bul1}| \vee  |\xi_{\bul2}|\vee |\xi_{\bul3}| \leq 1  \text{ or } |\xi_{\bul1}| \vee  |\xi_{\bul2}|\vee |\xi_{\bul3}| \ge 1,\\
&\qquad  \ \text{and }|\xi_{\bul j}| \not\simeq |\xi_{\bul k}| \text{ for some $j,k=1,2,3$ or }|\xi_{\bul j}| \simeq |\xi_{\bul k}| \text{ for all $j,k = 1,2,3$, and not all}\\
&\qquad \ \text{frequencies have the same sign}  \big\}, \\
B^c_\bul & := \big\{ (\xi_{\bul1}, \xi_{\bul2}, \xi_{\bul3}) \in \R^3: \ \xi_{\bul1}+ \xi_{\bul2}+\xi_{\bul3} = \xi_\bul,  \ |\xi_{\bul1}| \vee |\xi_{\bul2}| \vee |\xi_{\bul3}|\ge 1 ,\text{and }\ |\xi_{\bul j}| \simeq |\xi_{\bul k}| \\
& \qquad \text{ for all $j,k = 1,2,3$, and all the frequencies have the same sign} \big\},
\end{align}
for $\bul\in \TT^0_3$. When $\bul = \rooot$ is the root node, we define $A_\bul :=A$ and $B_\bul:=B$.
\end{definition}
We continue the normal form reduction. We split the region of integration into $A\cup A^c$ in the first integral of \eqref{dtv2}, into $B\cup B^c$ in the second, and use the notation in Definition \ref{integralFunc} to get
\begin{align}\label{dtv1}
\dt\ft v
&
= 
I\big( \<12>, \ind_A K^2 \phi(\<12>); v 
\big)
+ I\big( \<12>, \ind_{A^c} K^2 \phi(\<12>) ;v 
\big) \\
&\quad + I\big( \<13>, \ind_B K^3 \phi(\<13>); v 
\big)
+ I\big( \<13>, \ind_{B^c} K^3 \phi(\<13>) ;v 
\big)
\\
&
=: \Ft_x[ \NN ( \<12>; v )] + \Ft_x[ \RR(\<12>; v)] + \Ft_x[\NN ( \<13>; v )] + \Ft_x[ \RR(\<13>; v)].
\end{align}
The next step is to perform a differentiation by parts in time, i.e., we note that
\begin{align}\label{diffByParts}
	e^{it\phi}F(t)=\dt\left(\frac{e^{it\phi}}{i\phi}F(t)\right) -  \frac{e^{it\phi}}{i\phi}\dt F(t),
\end{align}
and replace this formula into the remainders in equation \eqref{dtv1}, to get
\begin{align}
\dt\ft v(t)  
&=
\Ft_x[ \NN ( \<12>; v )] (t)
+ \dt\bigg[ \int_{\xi = \xi_1 + \xi_2} e^{it \phi(\<12>)} 
[\ind_{A^c}
 K^2 ] 
(\ft v_{1} \ft v_{2} )(t)
d\xi_{1} 
\bigg]
\\
&
\quad 
-
   \int_{\xi = \xi_1 + \xi_2} e^{it \phi(\<12>)} 
[ \ind_{A^c} K^2 ]
\dt (\ft v_{1} \ft v_{2} )(t)
d\xi_{1} 
\\
&\quad + \Ft_x[ \NN ( \<13>; v )] (t)
+ \dt\bigg[ \int_{\xi = \xi_1 + \xi_2+\xi_3} e^{it \phi(\<13>)} 
[\ind_{B^c}
 K^3 ] 
(\ft v_{1} \ft v_{2} \ft v_3)(t)
d\xi_{1} d\xi_2
\bigg]
\\
&
\quad 
-
   \int_{\xi = \xi_1 + \xi_2+\xi_3} e^{it \phi(\<13>)} 
[ \ind_{B^c} K^3 ]
\dt (\ft v_{1} \ft v_{2} \ft v_3)(t)
d\xi_{1}d\xi_2.
\end{align}
Next, we apply the time derivatives to the products of the $\ft v_i$, and replace $\dt \ft v$ by \eqref{dtv2}.
{\allowdisplaybreaks
\begin{align}
\dt \ft v(t)& =
\Ft_x[ \NN ( \<12>; v )] (t) +\Ft_x[ \NN ( \<13>; v )] (t) +  \dt\bigg[ \int_{\xi = \xi_1 + \xi_2} e^{it \phi(\<12>)} 
[\ind_{A^c}
 K^2 ] 
(\ft v_{1} \ft v_{2} )(t)
d\xi_{1} 
\bigg]\\
& \quad  + \dt\bigg[ \int_{\xi = \xi_1 + \xi_2+\xi_3} e^{it \phi(\<13>)} 
[\ind_{B^c}
 K^3 ] 
(\ft v_{1} \ft v_{2} \ft v_3)(t)
d\xi_{1} d\xi_2
\bigg]
\\
&
\quad 
- i
 \int_{\substack{\xi = \xi_1 + \xi_2 \\ \xi_1 = \xi_{11}+ \xi_{12}  }} e^{it \phi(\<12x12>)}
[ \ind_{A^c} K^2 K^2_1 \phi(1) ]
 (\ft v_{11} \ft v_{12} \ft v_2 )(t)
d\xi_{1} d\xi_{11} 
\\
&
\quad 
-i  \int_{\substack{\xi = \xi_1 + \xi_2 \\ \xi_2 = \xi_{21}+ \xi_{22}  }} e^{it \phi(\<12x22>)}
[ \ind_{A^c} K^2 K^2_2 \phi(2) ]
 (\ft v_{1} \ft v_{21} \ft v_{22} )(t)
d\xi_{1} d\xi_{21}\\
&
\quad 
- i
 \int_{\substack{\xi = \xi_1 + \xi_2 \\ \xi_1 = \xi_{11}+ \xi_{12}+\xi_{13}  }} e^{it \phi(\<12x13>)}
[ \ind_{A^c} K^2 K^3_1 \phi(1) ]
 (\ft v_{11} \ft v_{12} \ft v_{13} \ft v_2 )(t)
d\xi_{1} d\xi_{11} d\xi_{12}\\
&\quad - i
 \int_{\substack{\xi = \xi_1 + \xi_2 \\ \xi_2 = \xi_{21}+ \xi_{22}+\xi_{23}  }} e^{it \phi(\<12x23>)}
[ \ind_{A^c} K^2 K^3_2 \phi(2) ]
 (\ft v_1 \ft v_{21} \ft v_{22} \ft v_{23}  )(t)
d\xi_{1} d\xi_{21} d\xi_{22}\\
& \quad - i
 \int_{\substack{\xi = \xi_1 + \xi_2 +\xi_3\\ \xi_1 = \xi_{11}+ \xi_{12}+\xi_{13}  }} e^{it \phi(\<13x13>)}
[ \ind_{B^c} K^3 K^3_1 \phi(1) ]
 (\ft v_{11} \ft v_{12} \ft v_{13} \ft v_2 \ft v_3 )(t)
d\xi_{1} d\xi_2 d\xi_{11} d\xi_{12}\\
& \quad - i
 \int_{\substack{\xi = \xi_1 + \xi_2+\xi_3 \\ \xi_1 = \xi_{11}+ \xi_{12}  }} e^{it \phi(\<13x12>)}
[ \ind_{B^c} K^3 K^2_1 \phi(1) ]
 (\ft v_{11} \ft v_{12} \ft v_2 \ft v_3)(t)
d\xi_{1}d\xi_2 d\xi_{11}\\
& \quad - i
 \int_{\substack{\xi = \xi_1 + \xi_2+\xi_3 \\ \xi_2 = \xi_{21}+ \xi_{22}+\xi_{23}  }} e^{it \phi(\<13x23>)}
[ \ind_{B^c} K^3 K^3_2 \phi(2) ]
 (\ft v_{1} \ft v_{21} \ft v_{22} \ft v_{23} \ft v_3 )(t)
d\xi_{1}d\xi_2 d\xi_{21} d\xi_{22}\\
& \quad - i
 \int_{\substack{\xi = \xi_1 + \xi_2+\xi_3 \\ \xi_2 = \xi_{21}+ \xi_{22}  }} e^{it \phi(\<13x22>)}
[ \ind_{B^c} K^3 K^2_2 \phi(2) ]
 (\ft v_{1} \ft v_{21} \ft v_{22} \ft v_3 )(t)
d\xi_{1}d\xi_2 d\xi_{21}\\
& \quad - i
 \int_{\substack{\xi = \xi_1 + \xi_2+\xi_3 \\ \xi_3 = \xi_{31}+ \xi_{32}+\xi_{33}  }} e^{it \phi(\<13x33>)}
[ \ind_{B^c} K^3 K^3_3 \phi(3) ]
 (\ft v_{1} \ft v_{2} \ft v_{31} \ft v_{32} \ft v_{33} )(t)
d\xi_{1} d\xi_{2} d\xi_{31} d\xi_{32}\\
& \quad - i
 \int_{\substack{\xi = \xi_1 + \xi_2 +\xi_3\\ \xi_3 = \xi_{31}+ \xi_{32}  }} e^{it \phi(\<13x32>)}
[ \ind_{B^c} K^3 K^2_3 \phi(3) ]
 (\ft v_{1} \ft v_{2} \ft v_{31} \ft v_{32} )(t)
d\xi_{1} d\xi_{2} d\xi_{31}.
\end{align}}
We use the notation of Definition \ref{integralFunc} to write the above identity as
\begin{align}\label{normalForm1}
\dt\ft v 
&
=
 \Ft_x[ \NN ( \<12>; v )]+\Ft_x[ \NN ( \<13>; v )]  + 
\dt I \big( \<12>,  - i \ind_{A^c} K^2; v \big) +\dt I \big( \<13>,  - i \ind_{B^c} K^3; v \big)
\\
&
\quad 
+
I \Big( \<12x12>, - \ind_{A^c} K^2K^2_1\phi(1) ; v  \Big) 
+
I \Big( \<12x22>, - \ind_{A^c} K^2K^2_2\phi(2) ; v  \Big) \\
&
\quad 
+
I \Big( \<12x13>, - \ind_{A^c} K^2K^3_1\phi(1) ; v  \Big) 
+
I \Big( \<12x23>, - \ind_{A^c} K^2K^3_2\phi(2) ; v  \Big)\\
&
\quad 
+
I \Big( \<13x12>, - \ind_{B^c} K^3K^2_1\phi(1) ; v  \Big) 
+
I \Big( \<13x22>, - \ind_{B^c} K^3K^2_2\phi(2) ; v  \Big)+
I \Big( \<13x32>, - \ind_{B^c} K^3K^2_3\phi(3) ; v  \Big)\\
&
\quad 
+
I \Big( \<13x13>, - \ind_{B^c} K^3K^3_1\phi(1) ; v  \Big) 
+
I \Big( \<13x23>, - \ind_{B^c} K^3K^3_2\phi(2) ; v  \Big)+
I \Big( \<13x33>, - \ind_{B^c} K^3K^3_3\phi(3) ; v  \Big)
. 
\end{align}
Recall the definition of $K^i_\star$ in Definition \ref{phaseDef}. That concludes the first iteration. For the second iteration, we cannot repeat the same process right away. The reason is that the last terms appearing in \eqref{normalForm1}, i.e., the terms that are indexed by second-generation trees, do not contain a full second-generation tree on the multiplier. To resolve that, we do what we referred to, in the formal algorithm in the beginning of the subsection, as "rearranging the multipliers". Consider, for example, the term corresponding to the tree $\<12x12>$. We first split its region of integration
\begin{align}
I \Big( \<12x12>, - \ind_{A^c} K^2K^2_1\phi(1) ; v  \Big)& = I \Big( \<12x12>, - \ind_{A^c\cap A_1} K^2K^2_1\phi(1) ; v  \Big) + I \Big( \<12x12>, - \ind_{A^c\cap A_1^c} K^2K^2_1\phi(1) ; v  \Big)\\
&= \textbf{I}+\textbf{II}.
\end{align}
Following the algorithm, we want to isolate the bad part in order apply differentiation by parts. We use the properties of the phase function in $\textbf{II}$ (see Remark \ref{addProp}) to get
\begin{align}
\textbf{I}+\textbf{II} &= I \Big( \<12x12>, -K^2K^2_1 \left[\ind_{A^c\cap A_1} \phi(1)-\ind_{A^c\cap A_1^c}\phi(\<12>)\right] ; v  \Big)\\
& \quad +I \Big( \<12x12>, - \ind_{A^c\cap A_1^c} K^2K^2_1\phi(\<12x12>) ; v  \Big)\\
&:= \Ft_x [\NN (\<12x12>; v )] + \Ft_x [\RR (\<12x12>; v) ].
\end{align}
The reason we organize the equation this way is that when we apply formula \eqref{diffByParts} to $\Ft_x [\RR (\<12x12>; v) ]$, the phase function appearing on the denominator cancels out with the one in the numerator, causing a simplification of the terms. Of course, we pay the price of raising the complexity of $\Ft_x [\NN (\<12x12>; v )]$. Applying the same process to all the other terms in \eqref{normalForm1}, corresponding to $\TT\in \Tr_2$, we get 
\begin{align}\label{normalForm2}
\dt\ft v
&
= 
 \sum_{j=1}^2\sum_{\TT\in \Tr_j}\Ft_x[ \NN ( \TT; v )] 
+ 
\dt I \big( \<12>, - i  \ind_{A^c} K^2; v \big)+\dt I \big( \<13>, - i  \ind_{B^c} K^3; v \big)
\\
&\quad + \sum_{\TT\in \Tr_2}\Ft_x[\RR (\TT; v)]\\
&
:= 
 \sum_{j=1}^2\sum_{\TT\in \Tr_j}\Ft_x[ \NN ( \TT; v )] 
+ 
\Ft_x[\BB\big( \<12>; v \big)]+\Ft_x[\BB\big( \<13>; v \big)]
\\
&\quad + \sum_{\TT\in \Tr_2}\Ft_x[\RR (\TT; v)].
\end{align}
\begin{remark}
	Note that, between steps 2 and 3 of each iteration, we obtain a new iteration of the normal form equation with the terms $\BB(\TT;v)$ representing the boundary values. The goal of this section is to find an explicit formula for the $J$-th iteration.
\end{remark}
Applying formula \eqref{diffByParts} to each $\Ft_x[\RR (\TT; v)]$, we get the second iteration of the normal form reduction. Before, we note that we must consider the contributions of the terms involving trees that can be reached by more than one path (for example, the tree \<33> can be obtained by iterating the normal form reduction on \<12x12> or \<12x22>), and keep track of the multipliers associated with a specific tree in order to group them in a single term. The second iteration in this example becomes 
\begin{align}
& 
 \Ft_x[ 
\RR(\<12x12>;v)
] 
+
 \Ft_x[ 
\RR(\<12x22>;v)
] 
\\
&
= 
\dt I\left(\<12x12>, i \ind_{A^c \cap A_1^c} K^2K^2_1 ; v\right)
+
\dt I\left(\<12x22>, i \ind_{A^c \cap A_2^c} K^2K^2_2 ; v\right)
\\
&
\quad 
+ I\left( \<12x12x12> ,  \ind_{A^c\cap A_1^c} K^2 K^2_1 K^2_{11} \phi(11)   ; v \right)
+ I\left( \<12x12x22> ,  \ind_{A^c\cap A_1^c} K^2 K^2_1 K^2_{12}  \phi(12) ; v \right)\\
&\quad  
+ I\left( \<12x12x13> ,  \ind_{A^c\cap A_1^c} K^2 K^2_1 K^3_{11} \phi(11)   ; v \right)
+ I\left( \<12x12x23> ,  \ind_{A^c\cap A_1^c} K^2 K^2_1 K^3_{12}  \phi(12) ; v \right)
\\
&
\quad 
+ I\left( \<33> ,  [ \ind_{A^c\cap A_1^c} \phi(2)+ \ind_{A^c \cap A_2^c} \phi(1) ] K^2K^2_1 K^2_2    ; v \right)\\
&\quad  
+ I\left( \<38> ,  \ind_{A^c\cap A_2^c} K^2 K^3_1 K^2_2 \phi(1)   ; v \right)
+ I\left( \<39> ,  \ind_{A^c\cap A_1^c} K^2 K^2_1 K^3_{2}  \phi(2) ; v \right)
\\
&
\quad 
+ I\left( \<34> ,  \ind_{A^c \cap A_2^c } K^2 K^2_2 K^2_{21} \phi(21) ; v \right)
+ I\left( \<35> , \ind_{A^c \cap A_2^c } K^2 K^2_2 K^2_{22}  \phi(22)   ; v \right)\\
&
\quad 
+ I\left( \<37> ,  \ind_{A^c \cap A_2^c } K^2 K^2_2 K^3_{21} \phi(21) ; v \right)
+ I\left( \<36> , \ind_{A^c \cap A_2^c } K^2 K^2_2 K^3_{22}  \phi(22)   ; v \right). 
\end{align}
Again, we isolate one of the terms above to illustrate how the next iteration works. Pick the term corresponding to the tree $\<33>$. We have
\begin{align}
	I\left( \<33> ,  [ \ind_{A^c\cap A_1^c} \phi(2)+ \ind_{A^c \cap A_2^c} \phi(1) ] K^2K^2_1 K^2_2    ; v \right)& = I\left( \<33> ,  [ \ind_{A^c\cap A_1^c\cap A_2^c}( \phi(1)+ \phi(2)) ] K^2K^2_1 K^2_2    ; v \right) + \\
	& I\left( \<33> ,  [ \ind_{A^c\cap A_1^c\cap A_2} \phi(2)+ \ind_{A^c \cap A_1\cap A_2^c} \phi(1) ] K^2K^2_1 K^2_2    ; v \right)\\
	& =\Ft[ \NN(\<33>; v)] + \Ft [\RR(\<33>;v)],
\end{align}
where 
\begin{align}
	\Ft_x[ \NN(\<33>; v)]= I\left( \<33> ,  [ \ind_{A^c\cap A_1^c\cap A_2} \phi(2)+ \ind_{A^c \cap A_1\cap A_2^c} \phi(1)- \ind_{A^c\cap A_1^c\cap A_2^c} \phi(\<12>)] K^2K^2_1 K^2_2    ; v \right),
\end{align}
and 
\begin{align}
	\Ft_x [\RR(\<33>;v)] = I\left( \<33> ,   \ind_{A^c\cap A_1^c\cap A_2^c}\phi(\<33>)  K^2K^2_1 K^2_2    ; v \right).
\end{align}
Again, by applying the same argument to all the integral terms that appear after the differentiation by parts in \eqref{normalForm2}, and using the additivity property (Remark \ref{addProp}), we get
\begin{align}\label{normalForm3}
\sum_{\TT\in \Tr_2}\Ft_x[\RR (\TT; v)] := \sum_{\TT\in \Tr_2}\Ft_x[\BB(\TT;v)]+\sum_{\TT\in \Tr_3}\Ft_x[\NN(\TT;v)]+\sum_{\TT\in \Tr_3}\Ft_x[\RR(\TT;v)].
\end{align}
Replacing \eqref{normalForm3} in \eqref{normalForm2}, we obtain
\begin{align}\label{normalForm4}
\dt v
&
= \sum_{j=1}^2 \sum_{\TT \in \Tr_j} \BB(\TT ; v) 
+ 
\sum_{j=1}^3 \sum_{\TT\in \Tr_j} \NN(\TT; v) 
+ \sum_{\TT\in \Tr_3} \RR(\TT; v). 
\end{align}

The next proposition gives us the explicit shape of the nonlinear terms appearing in each iteration.
\begin{definition}\label{multipliers}
Given $\TT\in \Tr_j$, we define the multipliers $\mul(\TT)$ and $\mulsq(\TT)$ by
\begin{align}
\mulsq(\TT)
& =  (-1)^{j+1}  \prod_{\bul \in \TT^0_2}  \ind_{A^c_{\bul}} K^2_\bul \cdot \prod_{\bul \in \TT^0_3}  \ind_{B^c_{\bul}} K^3_\bul
,
\\
\mul(\TT) & = \\
& (-1)^{j+1} \bigg(\prod_{\bul \in \TT^0_2} K^2_\bul \bigg)\cdot\bigg(\prod_{\bul \in \TT^0_3} K^3_\bul \bigg) \bigg\{  \sum_{\star \in \TT^{0,f}_2}
\ind_{A_{\star}} \phi(\star) \bigg(\prod_{\bul \in \TT^0_2 \setminus\{\star\}
} \ind_{A^c_{\bul}} \bigg)\cdot \bigg(\prod_{\bul \in \TT^0_3
} \ind_{B^c_{\bul}} \bigg)+\\
& \sum_{\star \in \TT^{0,f}_3}
\ind_{B_{\star}} \phi(\star) \bigg(\prod_{\bul \in \TT^0_3 \setminus\{\star\}
} \ind_{B^c_{\bul}} \bigg)\cdot \bigg(\prod_{\bul \in \TT^0_2
} \ind_{A^c_{\bul}} \bigg)
-
\bigg( \prod_{\bul \in \TT^0_2} \ind_{A_\bul^c} \bigg)\cdot\bigg( \prod_{\bul \in \TT^0_3} \ind_{B_\bul^c} \bigg)
\sum_{\star\in \TT^0 \setminus \TT^{0,f}} \phi(\star)
 \bigg\},
\end{align}
where $K^i_\star$ and $\phi(\star)$ are as in Definition \ref{phaseDef}.
\end{definition}

\begin{proposition}\label{JnormalForm}
Let $u$ be a smooth solution to \eqref{5kdv}, and $v$ as defined in \eqref{defV}.
Then $v$ satisfies
\begin{align}
\dt v=
\sum_{j=1}^{J-1} \sum_{\TT\in \Tr_j} \BB(\TT; v) 
+ \sum_{j=1}^{J} \sum_{\TT\in \Tr_j} \NN(\TT; v) 
+ \sum_{\TT\in \Tr_{J}}
\RR(\TT; v),
\end{align} 
after $J$ iterations of the normal form reduction, where the terms are defined by
\begin{align}
\Ft_x [\BB(\TT;v)]  & = \dt I(\TT, - i \mulsq(\TT); v),\\
\Ft_x [\NN(\TT;v)]  & = I(\TT, \mul(\TT) ; v  ), \\
\Ft_x [\RR(\TT;v)] & = I(\TT, \phi(\TT)\mulsq(\TT); v),
\end{align}
and the multipliers are given in Definition \ref{multipliers}.
\end{proposition}
\noi
It will be useful for us to use the following lemma
\begin{lemma}\label{diffByPartsLemma}
Consider a tree $\TT$, a multiplier $m: \R^{|\TT|}\to \mathbb{C}$
and a be a smooth function $v$ such that $\ft v$ satisfies \eqref{dtv2}. Then, we have the following differentiation by parts formula
\begin{align}
I (\TT,m; v)
&= \dt I \Big(\TT,\frac{m}{ i \phi(\TT)} ; v \Big)+ \sum_{\star \in \TT^\infty} \Big[I 
\Big(\TT \overset{\star}{\oplus} \<12>
, - K^2_\star \phi(\star) \frac{m}{\phi(\TT)} ; v \Big)\\
&  +I 
\Big(\TT \overset{\star}{\oplus} \<13>
, - K^3_\star \phi(\star) \frac{m}{\phi(\TT)} ; v \Big)\Big].
\end{align}

\end{lemma}

\begin{proof}
By definition, we have 
\begin{align}
	I(\TT, m; v)(t) =   i \int_{\G_{\TT}}
e^{it\phi(\TT)}m(\vec{\xi})
\prod_{\bul\in \TT^\infty}  \ft v(\xi_{\bul},t) d\vec{\xi}.
\end{align}
Using formula \eqref{diffByParts}, we get
\begin{align}\label{diffByParts2}
	I(\TT, m; v)(t)& = \dt \int_{\G_{\TT}} e^{it\phi(\TT)} \frac{m(\vec \xi)}{\phi(\TT)}\prod_{\bul\in \TT^\infty}\ft v(\xi_{\bul},t) d\vec{\xi}\\
	&\quad - \sum_{\star \in \TT^\infty}\int_{\G_{\TT}} e^{it\phi(\TT)} \frac{m(\vec \xi)}{\phi(\TT)}\dt \ft v(\xi_\star,t)\prod_{\bul\in \TT^\infty\setminus\{\star\}}\ft v(\xi_{\bul},t) d\vec{\xi}.
\end{align}
Note that, for fixed $\star \in \TT^\infty$, we can use that $\ft v$ is a solution to \eqref{dtv2} to obtain
\begin{align}
	\dt \ft v(\xi_\star,t)\prod_{\bul\in \TT^\infty\setminus\{\star\}}\ft v(\xi_{\bul},t)& = i\prod_{\bul\in \TT^\infty\setminus\{\star\}}\ft v(\xi_{\bul},t) \int_{\xi_\star=\xi_{\star1}+\xi_{\star2}} e^{it \phi(\star)}  K_\star^2 \phi(\star)   (\ft{v}_{\star1} \ft{v}_{\star2}) (t)
d\xi_{\star1} \\
& \quad + i \prod_{\bul\in \TT^\infty\setminus\{\star\}}\ft v(\xi_{\bul},t)\int_{\xi_\star=\xi_{\star1}+\xi_{\star2}+\xi_{\star3}} e^{it \phi(\star)}  K_\star^3 \phi(\star)   (\ft{v}_{\star1} \ft{v}_{\star2} \ft{v}_{\star3}) (t)
d\xi_{\star1}d\xi_{\star2}\\
&= i\int_{\xi_\star=\xi_{\star1}+\xi_{\star2}} e^{it \phi(\star)}  K_\star^2 \phi(\star)   \prod_{\bul\in (\TT\overset{\star}{\oplus}\<12>)^\infty}\ft v(\xi_{\bul},t) d\xi_{\star1}\\
& \quad +i\int_{\xi_\star=\xi_{\star1}+\xi_{\star2}+\xi_{\star3}} e^{it \phi(\star)}  K_\star^3 \phi(\star) \prod_{\bul\in (\TT\overset{\star}{\oplus}\<13>)^\infty}\ft v(\xi_{\bul},t) d\xi_{\star1}d\xi_{\star2}.
\end{align}
Replacing in \eqref{diffByParts2} we get the result.
\end{proof}

\begin{proof}[Proof of Proposition \ref{JnormalForm}] The idea of the proof is precisely what we used in the first and second iterations. To prove the result we perform induction on $J$. By \eqref{normalForm4}, we know the formula works for $J=1,2,3$. If we assume that it holds for a given $J\in \N$, then it is sufficient to prove that
	\begin{align}
		\sum_{\TT\in \Tr_{J}}
\RR(\TT; v) = \sum_{\TT\in \Tr_J} \BB(\TT; v) 
+ \sum_{\TT\in \Tr_{J+1}} \NN(\TT; v) 
+ \sum_{\TT\in \Tr_{J+1}}
\RR(\TT; v).
	\end{align}
Fixing a tree $\TT\in \Tr_J$, we use Lemma \ref{diffByPartsLemma} in $\RR(\TT;v)$ to get
\begin{align}\label{proofMult1}
	I(\TT, \phi(\TT)\mulsq(\TT); v) &= \dt I(\TT, -i\mulsq(\TT);v) + \sum_{\star \in \TT^\infty} \Big[I 
\Big(\TT \overset{\star}{\oplus} \<12>
, - K^2_\star \phi(\star) \mulsq(\TT) ; v \Big)\\
& \quad +I 
\Big(\TT \overset{\star}{\oplus} \<13>
, - K^3_\star \phi(\star) \mulsq(\TT) ; v \Big)\Big]\\
& =\Ft_x[ \BB(\TT;v)] + \sum_{\star \in \TT^\infty} \Big[I 
\Big(\TT \overset{\star}{\oplus} \<12>
, - K^2_\star \phi(\star) \mulsq(\TT) ; v \Big)\\
&\quad  +I 
\Big(\TT \overset{\star}{\oplus} \<13>
, - K^3_\star \phi(\star) \mulsq(\TT) ; v \Big)\Big].
\end{align}
Here $\mulsq(\TT)$ is given by the Definition \ref{multipliers}. The first term of \eqref{proofMult1} is already what we want. Now we look at the second term. We sum over $\Tr_J$ to get 
\begin{align}\label{proofMult2}
	\sum_{\TT\in \Tr_J}\sum_{\star \in \TT^\infty}& \Big[I 
\Big(\TT \overset{\star}{\oplus} \<12>
, - K^2_\star \phi(\star) \mulsq(\TT) ; v \Big)   +I 
\Big(\TT \overset{\star}{\oplus} \<13>
, - K^3_\star \phi(\star) \mulsq(\TT) ; v \Big)\Big]\\
& = \sum_{\TT\in \Tr_{J+1}} \left[\sum_{\star \in \TT_2^{0,f}} I 
\Big(\TT, - K^2_\star \phi(\star) \mulsq(\TT\ominus \star) ; v \Big)+ \sum_{\star \in \TT_3^{0,f}}   I 
\Big(\TT, - K^3_\star \phi(\star) \mulsq(\TT\ominus\star) ; v \Big).\right]
\end{align}
In the first sum, we can rearrange the multiplier in the following manner
\begin{align}
	-\sum_{\star \in \TT^{0,f}_2} K^2_\star \phi(\star) \mulsq(\TT\ominus \star)& = (-1)^{J+2}\sum_{\star \in \TT^{0,f}_2}K^2_\star \phi(\star)\prod_{\bul \in \TT^0_2\setminus \{\star\} }  \ind_{A^c_{\bul}} K^2_\bul \cdot \prod_{\bul \in \TT^0_3}  \ind_{B^c_{\bul}} K^3_\bul\\
	& = (-1)^{J+2}\prod_{\bul \in \TT^0_2 }   K^2_\bul \cdot \prod_{\bul \in \TT^0_3}   K^3_\bul \ind_{B^c_{\bul}}\sum_{\star \in \TT^{0,f}_2}\left[ \phi(\star)\prod_{\bul \in \TT^0_2\setminus \{\star\} }  \ind_{A^c_{\bul}}\right].
\end{align}
Note that, by \eqref{addPropEq}
\begin{align}
	\sum_{\star \in \TT^{0,f}_2}\left[ \phi(\star)\prod_{\bul \in \TT^0_2\setminus \{\star\} }  \ind_{A^c_{\bul}}\right]& = \sum_{\star \in \TT^{0,f}_2}\left[ \ind_{A_\star}\phi(\star)\prod_{\bul \in \TT^0_2\setminus \{\star\} }  \ind_{A^c_{\bul}}\right] + \prod_{\bul \in \TT^0_2}\ind_{A^c_{\bul}}\cdot \sum_{\star \in \TT^{0,f}_2} \phi(\star)  \\
	&= \sum_{\star \in \TT^{0,f}_2}\left[ \ind_{A_\star}\phi(\star)\prod_{\bul \in \TT^0_2\setminus \{\star\} }  \ind_{A^c_{\bul}}\right] + \prod_{\bul \in \TT^0_2}\ind_{A^c_{\bul}}\cdot \left[-\sum_{\star \in \TT^0_2\setminus \TT^{0,f}_2} \phi(\star) + \sum_{\star \in \TT_2^0} \phi(\star)\right]\\
	& = \left[\sum_{\star \in \TT^{0,f}_2} \ind_{A_\star}\phi(\star)\prod_{\bul \in \TT^0_2\setminus \{\star\} }  \ind_{A^c_{\bul}}- \prod_{\bul \in \TT^0_2}\ind_{A^c_{\bul}}\sum_{\star \in \TT^0_2\setminus \TT^{0,f}_2} \phi(\star)\right]+ \prod_{\bul \in \TT^0_2}\ind_{A^c_{\bul}}\sum_{\star \in \TT_2^0} \phi(\star).
\end{align}
Just swapping $2$ and $3$, and $A$ and $B$ we obtain the same formula for 
\begin{align}
	\sum_{\star \in \TT_3^{0,f}}   I 
\Big(\TT, - K^3_\star \phi(\star) \mulsq(\TT\ominus\star) ; v \Big),
\end{align}
thus, replacing in \eqref{proofMult2} we get
\begin{align}
	-\sum_{\star \in \TT_2^{0,f}} K^2_\star \phi(\star) \mulsq(\TT\ominus \star)  - \sum_{\star \in \TT_3^{0,f}}K^3_\star \phi(\star) \mulsq(\TT\ominus\star)= \mul(\TT) + \phi(\TT)\mulsq(\TT),
\end{align}
which concludes the proof.
\end{proof}

In Section \ref{mainResult}, we will prove that the remainder terms go to zero, in some sense, as $J\to \infty$. In fact we prove that the equation below is equivalent to \eqref{5kdv} for smooth solutions, so we can assume the remainders vanish and consider the infinite normal form equation associated to $v$ 
\begin{align}\label{inftyNormalForm}
\dt v= \sum_{j=1}^{\infty} \sum_{\TT\in \Tr_j} \left(\NN(\TT;v) +
\BB(\TT;v) \right).
\end{align}

\subsection{Gauge transformation}\label{gaugeSubsec}

Similarly to \cite{CCR}, due to the time derivative, the boundary terms in equation \eqref{inftyNormalForm} make the analysis in Fourier restriction spaces more difficult. That motivates the introduction of a change of variables in the equation that eliminates the problematic terms (see Definition \ref{gauge1} below). In \cite{CCR}, for the KdV equation, the authors consider a perturbation of the identity by the boundary term associated with \<12>. In our case, however, that would not eliminate all boundary terms, since we are also dealing with leaves that split into three nodes. Instead, we consider a perturbation by the boundary terms of \<12> and \<13>.

Before we define the transformation and develop its properties, it is useful to introduce a version of the operator $I$ in Definition \ref{integralFunc} that takes into account the order of the variables $\xi_j$.
\begin{definition}\label{integralFuncLex}
For a tree $\TT\in \Tr_j$, a multiplier $m:\R^{|{\TT}|}\to \mathbb{C}$, and smooth functions $v_i: \R\times \R \to\R$, with $i=1,\dots,k:= |\TT^\infty|$, consider the ordering $\bul_1,\dots,\bul_k$ of the terminal nodes in $\TT$. We define the following integral functional
\begin{align}
I(\TT, m; v_1,\dots,v_k)(t) :=   i \int_{\G_{\TT}}
e^{it\phi(\TT)}m(\vec{\xi})
\prod_{i=1}^k  \ft v_i(\xi_{\bul_i},t) d\vec{\xi}.
\end{align}
\end{definition}

\begin{definition}\label{gauge1}
For smooth functions $f_1,f_2,f_3$, define the operators $\D_2$ and $\D_3$ given by
\begin{align}
\Ft_x\big[\D_2[f_1, f_2]\big]  = I(\<12>, - i \mulsq(\<12>); f_1,f_2)
\end{align}
and
\begin{align}
\Ft_x\big[\D_3[f_1,f_2,f_3]\big] = I(\<13>, - i \mulsq(\<13>); f_1,f_2,f_3).
\end{align}
Given a smooth function $v: \R \to \R $, consider the change of variables $v\mapsto w$, where
\begin{align}\label{gauge2}
v:= w + \D_2[w, w]+\D_3[w,w,w].
\end{align}
\end{definition}

\begin{definition}\label{gaugeDef}
For smooth functions $f_1,f_2,f_3$, define the operators $\DD_2$ and $\DD_3$ given by
\begin{align}
\Ft_x\big[\DD_2[f_1, f_2]\big] = \int_{\xi=\xi_1+ \xi_2}\ind_{A^c} K^2(\xi) \ft f_1(\xi_1) \ft f_2(\xi_2) d\xi_1,
\end{align}
and
\begin{align}
\Ft_x\big[\DD_3[f_1,f_2,f_3]\big] = \int_{\xi=\xi_1+ \xi_2+ \xi_3}\ind_{B^c} K^3(\xi) \ft f_1(\xi_1) \ft f_2(\xi_2) \ft f_3(\xi_3) d\xi_1d\xi_2.
\end{align}
Given a smooth function $u: \R \to \R $, consider the change of variables $u\mapsto z$, where
\begin{align}\label{gaugeDef2}
u:= z + \DD_2[z, z]+\DD_3[z,z,z]= \mathcal{G}^{-1}[z].
\end{align}
\end{definition}

We note that the transformations in Definitions \ref{gauge1} and \ref{gaugeDef} are defined in terms of their inverses. For example, in Definition \ref{gauge1}, we are assuming the existence of a function $w$ that satisfies this identity. In Subsection \ref{secInvGauge}, we will prove that these transformations are, indeed, invertible in the function spaces that interest us. For now, we may continue the calculations formally. Taking a time derivative and substituting \eqref{gauge2} into \eqref{inftyNormalForm}, we get
\begin{align}
\dt v
=
\dt w  + \BB(\<12>; w)+\BB(\<13>;w), 
\end{align}
and
\begin{align}\label{dtw}
\dt w & = -  \BB(\<12>;w) -\BB(\<13>;w) + \BB(\<12>;v) + \BB(\<13>;v) \\
&\quad + \NN(\<12>;v) + \NN(\<13>;v)
+ \sum_{j=2}^\infty \sum_{\TT\in\Tr_j} \Big( \NN(\TT; v)  +
\BB(\TT; v) 
 \Big) \\
& = 
 \BB\big(\<12>; w, \D_2[w, w] \big) 
+ \BB \big(\<12>; \D_2[w, w],w\big) 
+
\BB\big(\<12>; \D_2[w,w], \D_2[w, w]\big) 
  \\
&\qquad+ 
 \BB\big(\<12>; w, \D_3[w,w, w] \big) 
+ \BB \big(\<12>; \D_3[w,w, w],w\big) 
+
\BB\big(\<12>; \D_3[w,w,w], \D_3[w,w, w]\big) 
  \\
& \qquad +\BB\big(\<12>; \D_2[w,w], \D_3[w,w, w]\big)+\BB\big(\<12>; \D_3[w,w,w], \D_2[w, w]\big)  \\
&\qquad -\BB(\<13>;w)+\BB(\<13>;w+\D_2[w, w]+\D_3[w,w,w]) \\
& \qquad 
+ \NN(\<12>; w +\D_2[w, w]+\D_3[w,w,w] )  + \NN\big(\<13>; w+ \D_2[w, w]+\D_3[w,w,w]\big)\\
& \qquad 
+ \sum_{j=2}^\infty \sum_{\TT\in \Tr_j} 
\Big( \NN\big(\TT; w+
\D_2[w, w]+\D_3[w,w,w]
\big) 
+  \BB\big(\TT; w + \D_2[w, w]+\D_3[w,w,w]\big) \Big).
\end{align}

The equation for $w$ has two main features. First, although it may not be obvious, this change of variables causes the cancellation of all boundary terms. Second, the nonlinear terms can be rewritten in a much simpler way, in which the terms associated with most of the trees are canceled and the remaining ones have a simpler structure that helps us use the frequency-restricted estimates in Section \ref{analysis}. Those two properties are summarized in the next lemmas.

\begin{lemma}[Cancellation of boundary terms]\label{CancelBoundary}
Let $j\in\N$, $j+1\leq r \leq 2j+1$, let $w_1, \dots, w_{r}: \R\times \R \to \R$ be smooth functions, let $\TT\in \Tr_j$ with $|\TT^\infty|=r$, and let
$\star \in \TT^{0,f}_3$. Moreover, let $2 \leq k \leq r-1$ be such that $(\bul_{k-1},\bul_k, \bul_{k+1})$ are the children of $\star$ in $\TT$. 
Then we have 
\begin{align}
\BB\big(\TT ; w_1, \dots, w_{r} \big) 
+ \BB\big(\TT\ominus\star; w_1,  \dots, w_{k-2} , \D_3[w_{k-1},w_k,w_{k+1}] , w_{k+2}, \dots,  w_{r} \big) 
= 0.
\end{align}
Naturally, we have the same cancellation when $\star\in \TT^{0,f}_2$, considering $\D_2[w,w]$. This causes the cancellation of all boundary terms in \eqref{dtw}, namely
\begin{align}\label{Cancel}
&\BB\big(\<12>; w, \D_2[w, w] \big) 
+ \BB \big(\<12>; \D_2[w, w],w\big) 
+
\BB\big(\<12>; \D_2[w,w], \D_2[w, w]\big) 
  \\
&+ 
 \BB\big(\<12>; w, \D_3[w,w, w] \big) 
+ \BB \big(\<12>; \D_3[w,w, w],w\big) 
+
\BB\big(\<12>; \D_3[w,w,w], \D_3[w,w, w]\big) 
  \\
& +\BB\big(\<12>; \D_2[w,w], \D_3[w,w, w]\big)+\BB\big(\<12>; \D_3[w,w,w], \D_2[w, w]\big)  \\
& -\BB(\<13>;w)+\BB(\<13>;w+\D_2[w, w]+\D_3[w,w,w])\\
&  
+ \sum_{j=2}^\infty \sum_{\TT\in \Tr_j} 
\BB\big(\TT; w + \D_2[w, w]+\D_3[w,w,w]\big) = 0.
\end{align}

\end{lemma}

\begin{proof} For $j=1$, the result follows readily by the Definition \ref{gauge1}. For $j\geq 2$, calculating explicitly, we have
	\begin{align}\label{proofCancel1}
		\BB\big(&\TT\ominus\star; w_1,  \dots, w_{k-2} , \D_3[w_{k-1},w_k,w_{k+1}] , w_{k+2}, \dots,  w_{r} \big)\\
		& = \dt \left[(-1)^j\int_{\G_{\TT\ominus\star}}e^{it\phi(\TT\ominus\star)}\prod_{\bul\in \TT^0_2}\ind_{A_\bul^c}K^2_\bul\cdot \prod_{\bul\in \TT^0_3\setminus\{\star\}}\ind_{B_\bul^c}K^3_\bul\cdot\D_3[w,w,w](\xi_\star)\prod_{\bul\in \TT^0\setminus \{\star\}}\ft w_\bul d\vec \xi\right]\\
		&= \dt\left[\int_{\G_\TT}e^{it\phi(\TT)}\mulsq(\TT\ominus\star)\mulsq(\overset{\star}{\<13>})\prod_{\bul\in \TT^0}\ft w_\bul d\vec \xi\right]\\
		&= -\BB\big(\TT ; w_1, \dots, w_{r} \big).
	\end{align}
Now, for the cancellation of all the boundary terms, we will join together families of terms in \eqref{Cancel}. We proceed as follows. First, we interpret the functionals $\D_2$ and $\D_3$ as the splitting of the nodes they are in. For example, the boundary term $\BB\big(\<12>; w, \D_2[w, w] \big)$ will now be associated with the tree \<12x22>. With this, we have multiple boundary terms associated with the same tree. If we group all the terms associated with a tree $\TT$, we get 
\begin{align}
	\sum_{P\subseteq \TT^{0,f}}\BB\big(\TT\ominus P; f_\bul=w, \bul\in (\TT\ominus P)^\infty\setminus P, f_\star=\D_2[w,w], \star \in P\cap \TT^0_2, f_*=\D_3[w,w,w], *\in P\cap \TT^0_3\big),
\end{align}
and, by the same calculation as in \eqref{proofCancel1}, we get that the expression above becomes $\dt I(\TT,m(\TT);w)$, where
\begin{align}
	 m(\TT)& = \sum_{P\subseteq \TT^{0,f}} \mulsq(\TT\ominus P)\prod_{\star\in P\cap \TT^0_2}\mulsq(\overset{\star}{\<12>})\prod_{\star\in P\cap \TT^0_3}\mulsq(\overset{\star}{\<13>})\\
	 & = \sum_{P\subseteq \TT^{0,f}}(-1)^{j-|P|+1}\prod_{\bul \in \TT^0_2}  \ind_{A^c_{\bul}} K^2_\bul \cdot \prod_{\bul \in \TT^0_3}  \ind_{B^c_{\bul}} K^3_\bul\\
	 & = (-1)^{j+1}\prod_{\bul \in \TT^0_2}  \ind_{A^c_{\bul}} K^2_\bul \cdot \prod_{\bul \in \TT^0_3}  \ind_{B^c_{\bul}} K^3_\bul\sum_{P\subseteq \TT^{0,f}}(-1)^{|P|}\\
	 &=0,
\end{align}
where, in the last step, we just use the simple combinatorial fact that every finite nonempty set has the same number of subsets with an even number of elements as with an odd number of elements. That concludes the proof.

\end{proof}

\begin{remark}\label{combinatorial}
	The last observation in the proof of Lemma \ref{CancelBoundary}, about subsets with an even or an odd number of elements of a finite nonempty set, will be used many times in the next lemma.
\end{remark}

\begin{lemma}[Simplified nonlinear terms]\label{Nell}
Given a smooth function $w:\R \times \R\to \R$ and $\NN$ the nonlinear operator obtained in Proposition \ref{JnormalForm}, the nonlinear terms of \eqref{dtw} can be organized as follows
\begin{align}
\sum_{j=1}^\infty \sum_{\TT\in \Tr_j} \NN\big(\TT; w+
\D_2[w, w]+\D_3[w,w,w]
\big)&=\NN_1(\<12>;w) +\NN_1(\<13>;w) +\\
&\quad \sum_{j=2}^\infty \sum_{\TT\in\Tr_j} \sum_{\ell=2}^5  \NN_\ell(\TT; w),
\end{align}
where the nonlinearities $N_\ell$ are defined by
\begin{align}
\Ft_x \big[ \NN_\ell (\TT; w) \big] & =
I \big(\TT, {\mul}_\ell(\TT); w \big),\quad \ell=1,\dots, 5,
\end{align}
where the multipliers are given by 
\begin{align}
\allowdisplaybreaks
    \mul_1(\<12>)&= \ind_A K^2 \phi(\<12>),\qquad \mul_1(\<13>)= \ind_B K^3 \phi(\<13>)\\
    \mul_2(\TT)&=(-1)^{j+1} \ind_{A_\star} K^2_\star\phi(\star) \bigg( \prod_{\bul \in \TT^0_2 \setminus\{\star\}}  K^2_\bul  \ind_{A_\bul^c} \bigg)\cdot \bigg( \prod_{\bul \in \TT^0_3}  K^3_\bul  \ind_{B_\bul^c} \bigg), 
    && \text{if} \quad  \TT^{0,f}=\TT^{0,f}_2 = \{\star\}, j\geq 2, 
    \\
    \mul_2(\TT)&=(-1)^{j+1} \ind_{B_\star} K^3_\star\phi(\star) \bigg( \prod_{\bul \in \TT^0_3 \setminus\{\star\}}  K^3_\bul  \ind_{B_\bul^c} \bigg)\cdot \bigg( \prod_{\bul \in \TT^0_2}  K^2_\bul  \ind_{A_\bul^c} \bigg), 
    && \text{if} \quad  \TT^{0,f}=\TT^{0,f}_3 = \{\star\}, j\geq 2,
    \\
    \mul_3(\TT)&=(-1)^{j}  K^2_{\star}\phi(\star) \bigg( \prod_{\bul \in \TT^0_2 \setminus\{\star\}}  K^2_\bul  \ind_{A_\bul^c} \bigg)\cdot\bigg( \prod_{\bul \in \TT^0_3 }  K^3_\bul  \ind_{B_\bul^c} \bigg),
    &&
    \text{if} \quad  \TT^{0,f} = \{\star k\}\quad\text{and}\quad \star\in \TT^0_2\\
    \mul_3(\TT)&=(-1)^{j}  K^3_{\star}\phi(\star) \bigg( \prod_{\bul \in \TT^0_3 \setminus\{\star\}}  K^3_\bul  \ind_{B_\bul^c} \bigg)\cdot\bigg( \prod_{\bul \in \TT^0_2}  K^2_\bul  \ind_{A_\bul^c} \bigg),
    &&
    \text{if} \quad  \TT^{0,f} = \{\star k\}\quad\text{and}\quad \star\in \TT^0_3
    \\
     \mul_4(\TT)&=(-1)^{j+1}  K^3_\star\phi(\star) \bigg( \prod_{\bul \in \TT^0_3 \setminus\{\star\}}  K^3_\bul  \ind_{B_\bul^c} \bigg)\cdot\bigg( \prod_{\bul \in \TT^0_2}  K^2_\bul  \ind_{A_\bul^c} \bigg), 
    && \text{if} \quad  \TT^{0,f} = \{\star k, \star \ell\}\quad\text{and}\quad \star\in \TT^0_3, 
    \\
    \mul_4(\TT)&=(-1)^{j+1}  K^2_\star\phi(\star) \bigg( \prod_{\bul \in \TT^0_2 \setminus\{\star\}}  K^2_\bul  \ind_{A_\bul^c} \bigg)\cdot\bigg( \prod_{\bul \in \TT^0_3}  K^3_\bul  \ind_{B_\bul^c} \bigg), 
    && \text{if} \quad  \TT^{0,f} = \{\star 1, \star 2\}\quad\text{and}\quad \star\in \TT^0_2,
    \\
    \mul_5(\TT)&=(-1)^{j}  K^3_\star\phi(\star) \bigg( \prod_{\bul \in \TT^0_3 \setminus\{\star\}}  K^3_\bul  \ind_{B_\bul^c} \bigg)\cdot\bigg( \prod_{\bul \in \TT^0_2}  K^2_\bul  \ind_{A_\bul^c} \bigg), 
    && \text{if} \quad  \TT^{0,f} = \{\star 1, \star 2,\star 3\}, 
    \\
    \mul_{\ell}(\TT) & = 0, \ \ell=1,2,3,4,5 && \text{otherwise}. 
\end{align}

\end{lemma}

\begin{proof}
For the trees in $\Tr_1$, the multipliers agree with Definition \ref{multipliers}. Consider a tree $\TT\in \Tr_j$ with $j\geq 2$. We recall the idea of Lemma \ref{CancelBoundary} and consider $\D_2[\cdot,\cdot]$ and $\D_3[\cdot,\cdot,\cdot]$ as the splitting of the node that they are in, thus, the nonlinear term in \eqref{dtw} is given by 
\begin{align}
	\sum_{P\subseteq \TT^{0,f}}\NN\big(\TT\ominus P; f_\bul=w, \bul\in (\TT\ominus P)^\infty\setminus P, f_\star=\D_2[w,w], \star \in P\cap \TT^0_2, f_*&=\D_3[w,w,w], *\in P\cap \TT^0_3\big),
\end{align}
which is equal to $I(\TT, m(\TT);w)$ for 
\begin{align}
	m(\TT)&= \sum_{P\subseteq \TT^{0,f}} \mul(\TT\ominus P)\prod_{\star\in P\cap \TT^0_2}\mulsq(\overset{\star}{\<12>})\prod_{\star\in P\cap \TT^0_3}\mulsq(\overset{\star}{\<13>})\\
	 & = \sum_{P\subseteq \TT^{0,f}}(-1)^{j-|P|+1}\bigg(\prod_{\bul \in \TT^0_2\setminus P} K^2_\bul \bigg)\cdot\bigg(\prod_{\bul \in \TT^0_3 \setminus P} K^3_\bul \bigg)\cdot \bigg(  \prod_{\bul \in P\cap \TT^0_2}  \ind_{A^c_{\bul}} K^2_\bul\bigg) \cdot \bigg(\prod_{\bul \in P\cap \TT^0_3}  \ind_{B^c_{\bul}} K^3_\bul\bigg)\\
	 & \qquad \times \bigg\{  \sum_{\star \in (\TT\ominus P)^{0,f}_2}
\ind_{A_{\star}} \phi(\star) \bigg(\prod_{\bul \in \TT^0_2 \setminus(P\cup\{\star\})
} \ind_{A^c_{\bul}} \bigg)\cdot \bigg(\prod_{\bul \in \TT^0_3\setminus P
} \ind_{B^c_{\bul}} \bigg)\\
& \qquad \qquad + \sum_{\star \in (\TT\ominus P)^{0,f}_3}
\ind_{B_{\star}} \phi(\star) \bigg(\prod_{\bul \in \TT^0_3 \setminus(P\cup \{\star\})
} \ind_{B^c_{\bul}} \bigg)\cdot \bigg(\prod_{\bul \in \TT^0_2 \setminus P
} \ind_{A^c_{\bul}} \bigg)\\
&\qquad \qquad -
\bigg( \prod_{\bul \in \TT^0_2\setminus P} \ind_{A_\bul^c} \bigg)\cdot\bigg( \prod_{\bul \in \TT^0_3\setminus P} \ind_{B_\bul^c} \bigg)
\sum_{\star\in (\TT\ominus P)^0 \setminus (\TT\ominus P)^{0,f}} \phi(\star)
 \bigg\}\\
 & := \textbf{I}_2 + \textbf{I}_3 - \textbf{J}.
\end{align}
We organize $\textbf{I}_3$ first. We have 
\begin{align}
	\textbf{I}_3& = (-1)^{j+1}\bigg(\prod_{\bul \in \TT^0_2} K^2_\bul \bigg)\bigg(\prod_{\bul \in \TT^0_3} K^3_\bul \bigg)\sum_{P\subseteq \TT^{0,f}}(-1)^{|P|}\sum_{\star \in (\TT\ominus P)^{0,f}_3}
\ind_{B_{\star}} \phi(\star) \bigg(\prod_{\bul \in \TT^0_3 \setminus \{\star\}
} \ind_{B^c_{\bul}} \bigg) \bigg(\prod_{\bul \in \TT^0_2} \ind_{A^c_{\bul}} \bigg)\\
& =(-1)^{j+1}\bigg(\prod_{\bul \in \TT^0_2} K^2_\bul \bigg)\bigg(\prod_{\bul \in \TT^0_3} K^3_\bul \bigg) \sum_{\star\in \TT^0_3}\ind_{B_{\star}} \phi(\star)\bigg(\prod_{\bul \in \TT^0_3 \setminus \{\star\}
} \ind_{B^c_{\bul}} \bigg) \bigg(\prod_{\bul \in \TT^0_2} \ind_{A^c_{\bul}} \bigg)\sum_{P\subseteq \TT^{0,f}}(-1)^{|P|}\ind_{\star \in (\TT\ominus P)^{0,f}_3}.
\end{align}
The meaning of $\ind_{\star \in (\TT\ominus P)^{0,f}_3}$ is that, for fixed $\star\in \TT^0_3$ and $P\subseteq \TT^{0,f}$, this indicator is $0$ if $\star \notin (\TT\ominus P)^{0,f}_3$ and $1$ otherwise. This implies that, for a given $\star \in \TT^0_3$, all the children of $\star$ must be in $\TT^{0,f}\cup \TT^\infty$. That gives us four cases where the sum above might be nonzero.
\smallskip

\noi
\textbf{Case 1}: $\star1,\star2,\star3
\in \TT^\infty$. In this case, we note that $\ind_{\star \in (\TT\ominus P)^{0,f}_3}$ is nonzero when $\star \notin P$, thus, the last sum is only over the subsets of $\TT^{0,f}\setminus\{\star\}$. The only case where this sum is not null is for the trees for which $P$ can only be the empty set (see Remark \ref{combinatorial}), or, in other words, when $\TT^{0,f}=\{\star\}$. Therefore, we get
\begin{align}
\sum_{P\subseteq \TT^{0,f}}(-1)^{|P|}\ind_{\star \in (\TT\ominus P)^{0,f}_3}= \ind_{\TT^{0,f}=\{\star\}}.	
\end{align}
\smallskip

\noi
\textbf{Case 2}: $\star1\in \TT^{0,f}$ and $\star2, \star3 \in \TT^\infty$. In this case, $\ind_{\star \in (\TT\ominus P)^{0,f}_3}$ is nonzero when $\star1 \in P$, thus, the sum is only over the subsets $P$ that contain $\star1$, which can be identified (by the natural bijection) with the subsets $P'$ that do not contain $\star1$. Again, this sum can only be nonzero when $P'$ is empty, that is, when $P=\{\star1\}$. That leaves us with
\begin{align}
\sum_{P\subseteq \TT^{0,f}}(-1)^{|P|}\ind_{\star \in (\TT\ominus P)^{0,f}_3}= -\ind_{\TT^{0,f}=\{\star1\}}.	
\end{align}
It is clear that we get the analogous expression when $\star2$ or $\star3$ is the only node in $\TT^{0,f}$.
\smallskip

\noi
\textbf{Case 3}: $\star1,\star2\in \TT^{0,f}$ and $\star3 \in \TT^\infty$. By the same reasoning, we must have $\star1,\star2 \in P$ in order for the sum not to be $0$, and that means we are only summing over the subsets that contain both nodes, which gives us 
\begin{align}
\sum_{P\subseteq \TT^{0,f}}(-1)^{|P|}\ind_{\star \in (\TT\ominus P)^{0,f}_3}= \ind_{\TT^{0,f}=\{\star1,\star2\}}.	
\end{align}
Again, it is clear that the cases where $\star2$ or $\star3$ is in $\TT^\infty$ are analogous.
\smallskip

\noi
\textbf{Case 4}: $\star1,\star2,\star3\in \TT^{0,f}$. Lastly, we have that the sum does not vanish only when all the nodes are in $P$ and, for the same reason as in the previous cases, we have 
\begin{align}
\sum_{P\subseteq \TT^{0,f}}(-1)^{|P|}\ind_{\star \in (\TT\ominus P)^{0,f}_3}= -\ind_{\TT^{0,f}=\{\star1,\star2,\star3\}}.	
\end{align}
Combining all the cases above, we get 
\begin{align}\label{I3}
	\textbf{I}_3& = (-1)^{j+1}\bigg(\prod_{\bul \in \TT^0_2} K^2_\bul \bigg)\bigg(\prod_{\bul \in \TT^0_3} K^3_\bul \bigg) \sum_{\star\in \TT^0_3}\ind_{B_{\star}} \phi(\star)\bigg(\prod_{\bul \in \TT^0_3 \setminus \{\star\}
} \ind_{B^c_{\bul}} \bigg) \bigg(\prod_{\bul \in \TT^0_2} \ind_{A^c_{\bul}} \bigg)\\
& \qquad \times \left\{\ind_{\TT^{0,f}=\{\star\}}-\ind_{\TT^{0,f}=\{\star k\},k=1,2,3}+ \ind_{\TT^{0,f}=\{\star k,\star \ell\}, k,\ell=1,2,3, k\neq \ell}-\ind_{\TT^{0,f}=\{\star1,\star2,\star3\}}\right\}.
\end{align}
Now we focus on $\textbf{J}$. We further divide the sum as follows
\begin{align}
\textbf{J}& = \sum_{P\subseteq \TT^{0,f}}(-1)^{j-|P|+1}\bigg(\prod_{\bul \in \TT^0_2\setminus P} K^2_\bul \bigg)\cdot\bigg(\prod_{\bul \in \TT^0_3 \setminus P} K^3_\bul \bigg)\cdot \bigg(  \prod_{\bul \in P\cap \TT^0_2}  \ind_{A^c_{\bul}} K^2_\bul\bigg) \cdot \bigg(\prod_{\bul \in P\cap \TT^0_3}  \ind_{B^c_{\bul}} K^3_\bul\bigg)\\
	 & \qquad \times \bigg\{\bigg( \prod_{\bul \in \TT^0_2\setminus P} \ind_{A_\bul^c} \bigg)\cdot\bigg( \prod_{\bul \in \TT^0_3\setminus P} \ind_{B_\bul^c} \bigg)
\sum_{\star\in (\TT\ominus P)^0 \setminus (\TT\ominus P)^{0,f}} \phi(\star)
 \bigg\}\\
 & = \sum_{P\subseteq \TT^{0,f}}(-1)^{j-|P|+1}\bigg(\prod_{\bul \in \TT^0_2\setminus P} K^2_\bul \bigg)\cdot\bigg(\prod_{\bul \in \TT^0_3 \setminus P} K^3_\bul \bigg)\cdot \bigg(  \prod_{\bul \in P\cap \TT^0_2}  \ind_{A^c_{\bul}} K^2_\bul\bigg) \cdot \bigg(\prod_{\bul \in P\cap \TT^0_3}  \ind_{B^c_{\bul}} K^3_\bul\bigg)\\
	 & \qquad \times \bigg\{\bigg( \prod_{\bul \in \TT^0_2\setminus P} \ind_{A_\bul^c} \bigg)\cdot\bigg( \prod_{\bul \in \TT^0_3\setminus P} \ind_{B_\bul^c} \bigg)\left(
\sum_{\star\in (\TT\ominus P)^0_2 \setminus (\TT\ominus P)^{0,f}_2} \phi(\star) + \sum_{\star\in (\TT\ominus P)^0_3 \setminus (\TT\ominus P)^{0,f}_3} \phi(\star) \right) \bigg \} \\
& := \textbf{J}_2 + \textbf{J}_3.
\end{align}
For $\textbf{J}_3$, we have
\begin{align}
\textbf{J}_3=(-1)^{j+1} \bigg(  \prod_{\bul \in \TT^0_2}  \ind_{A^c_{\bul}} K^2_\bul\bigg) \cdot \bigg(\prod_{\bul\in \TT^0_3}  \ind_{B^c_{\bul}} K^3_\bul\bigg)\sum_{\star \in \TT^0_3} \phi(\star)\sum_{P\subseteq \TT^{0,f}}(-1)^{|P|}\ind_{\star \in (\TT\ominus P)^0_3 \setminus (\TT\ominus P)^{0,f}_3}.
\end{align}
Note that if $\star \in \TT^0_3\setminus \TT^{0,f}_3$ with at least one child of $\star$ in $\TT^0\setminus \TT^{0,f}$, then $\ind_{\star \in (\TT\ominus P)^0_3 \setminus (\TT\ominus P)^{0,f}_3}=1$ for every $P$ and thus the sum over all $P$ is zero. That means we must have all of the children of $\star$ in $\TT^{0,f}\cup \TT^\infty$. Again, we divide the analysis into cases.
\smallskip

\noi
\textbf{Case 1}: $\star \in \TT^{0,f}_3$. In this case, $\ind_{\star \in (\TT\ominus P)^0_3 \setminus (\TT\ominus P)^{0,f}_3}$ is always 0, thus, the sum vanishes. This case implies that we cannot have all the children of $\star$ in $\TT^\infty$ in the next cases.

For the next cases, consider $\star \in \TT^0_3\setminus \TT^{0,f}_3$.
\smallskip

\noi
\textbf{Case 2}: $\star1\in \TT^{0,f}$ and $\star2,\star3 \in \TT^\infty$. We have that $\ind_{\star \in (\TT\ominus P)^0_3 \setminus (\TT\ominus P)^{0,f}_3}$ is nonzero only when $\star1\notin P$, so the last sum vanishes unless $P$ is empty, that is, $\TT^{0,f}=\{\star1\}$. In that case, we have  
\begin{align}
	\sum_{P\subseteq \TT^{0,f}}(-1)^{|P|}\ind_{\star \in (\TT\ominus P)^0_3 \setminus (\TT\ominus P)^{0,f}_3}= \ind_{\TT^{0,f}=\{\star1\}}.
\end{align}
\smallskip

\noi
\textbf{Case 3}: $\star1,\star2 \in \TT^{0,f}$ and $\star3 \in \TT^\infty$. This is the most complicated case. We note that the only scenario where $\ind_{\star \in (\TT\ominus P)^0_3 \setminus (\TT\ominus P)^{0,f}_3}$ does not vanish is when at least one of the nodes $\star1$ or $\star2$ is not in $P$. 
\smallskip

\textbf{Case 3.1}:The sum is taken over the subsets where $\star1 \in P$ and $\star2 \notin P$. In that case, we argue, as in the previous case, to obtain that $\TT^{0,f}=\{\star2\}$, which is impossible, since we are assuming $\TT^{0,f}$ has at least two elements.
\smallskip

\textbf{Case 3.2}: The sum is taken over the subsets where $\star1,\star2 \notin P$. In this case, we apply the same principle to obtain $\TT^{0,f}=\{\star1,\star2\}$, and the sum becomes
\begin{align}
	\sum_{P\subseteq \TT^{0,f}}(-1)^{|P|}\ind_{\star \in (\TT\ominus P)^0_3 \setminus (\TT\ominus P)^{0,f}_3}= -\ind_{\TT^{0,f}=\{\star1,\star2\}}.
\end{align}
Again, the cases where $\star1$ or $\star2$ is in $\TT^\infty$ are analogous.
\smallskip

\noi
\textbf{Case 4}: $\star1,\star2,\star3\in \TT^{0,f}$. For the same reason as in the previous cases, we get $\TT^{0,f}=\{\star1,\star2,\star3\}$, and we have 
\begin{align}
	\sum_{P\subseteq \TT^{0,f}}(-1)^{|P|}\ind_{\star \in (\TT\ominus P)^0_3 \setminus (\TT\ominus P)^{0,f}_3}= \ind_{\TT^{0,f}=\{\star1,\star2,\star3\}}.
\end{align}
Combining all the cases for $\textbf{J}_3$, we obtain
\begin{align}\label{J3}
	\textbf{J}_3& =(-1)^{j+1} \bigg(  \prod_{\bul \in \TT^0_2}  \ind_{A^c_{\bul}} K^2_\bul\bigg) \cdot \bigg(\prod_{\bul\in \TT^0_3}  \ind_{B^c_{\bul}} K^3_\bul\bigg)\sum_{\star \in \TT^0_3} \phi(\star)\\&\qquad \times \left\{\ind_{\TT^{0,f}=\{\star k\},k=1,2,3}-\ind_{\TT^{0,f}=\{\star k,\star \ell\}, k,\ell=1,2,3, k\neq \ell}+ \ind_{\TT^{0,f}=\{\star1,\star2,\star3\}}\right\}.
\end{align}
Now we subtract \eqref{J3} from \eqref{I3}, which yields
\begin{align}
\textbf{I}_3 - \textbf{J}_3& =(-1)^{j+1} \sum_{\star\in \TT^0_3}K^3_\star \phi(\star) \bigg(  \prod_{\bul \in \TT^0_2}  \ind_{A^c_{\bul}} K^2_\bul\bigg) \cdot \bigg(\prod_{\bul\in \TT^0_3\setminus \{\star\}}  \ind_{B^c_{\bul}} K^3_\bul\bigg)\\
& \qquad \times \big(\ind_{B_\star}\{\ind_{\TT^{0,f}=\{\star\}}-\ind_{\TT^{0,f}=\{\star k\},k=1,2,3}+ \ind_{\TT^{0,f}=\{\star k,\star \ell\}, k,\ell=1,2,3, k\neq \ell}-\ind_{\TT^{0,f}=\{\star1,\star2,\star3\}}\}\\
&\qquad \qquad - \ind_{B^c_\star}\{\ind_{\TT^{0,f}=\{\star k\},k=1,2,3}-\ind_{\TT^{0,f}=\{\star k,\star \ell\}, k,\ell=1,2,3, k\neq \ell}+ \ind_{\TT^{0,f}=\{\star1,\star2,\star3\}}\}\big)\\
& = \mul_2(\TT) + \mul_3(\TT) + \mul_4(\TT) + \mul_5(\TT),
\end{align}
for the trees that have $\star \in \TT^0_3$. One can obtain, analogously, the multipliers for the trees that have $\star \in \TT^0_2$ by calculating the expression for $\textbf{I}_2- \textbf{J}_2$. Note that Case 4 of $\textbf{J}_2$ does not exist, and that is why $\mul_5(\TT)$ only appears for trees that have $\star \in \TT^0_3$. That concludes the proof of Lemma \ref{Nell}.

\end{proof}

\begin{remark}
We can see that this simplification is of the same nature as Lemma 2.10 in \cite{CCR}, that is, the remaining trees are of the same type as in their work, except that we must account for the possibility of nodes splitting into two or three leaves. 
\end{remark}

Combining the two lemmas above, equation \eqref{dtw} becomes
\begin{align}
\dt w & = \sum_{j=1}^\infty \sum_{\TT \in \Tr_j} \sum_{\ell=1}^5  \NN_\ell(\TT;w).
\end{align}
Since $w$ was obtained via a change of unknown in the variable $v$, which itself was the evaluation of the linear group of \eqref{5kdv} on the solution $u$ at time $-t$, we reverse the operation in order to obtain a new variable $z$, namely
\begin{align}
z(t) : = e^{t\dx^5} w(t).
\end{align}
Note that the transformation $u(t)\mapsto z(t)$ at any time $t$ is the gauge transformation $\mathcal{G}$, whose inverse is defined in Definition \ref{gaugeDef}. In fact, we have
\begin{align}
	u(t)=e^{t\dx^5}v(t)& =e^{t\dx^5}\big[w+\D_2[w, w]+\D_3[w,w,w]\big]\\
	& = z(t) + e^{t\dx^5}\big[\D_2[e^{-t\dx^5}z, e^{-t\dx^5}z]+\D_3[e^{-t\dx^5}z,e^{-t\dx^5}z,e^{-t\dx^5}z]\big]\\
	& = z(t) + \DD_2[z,z] + \DD_3[z,z,z]\\
	& = \mathcal{G}^{-1}[z(t)].
\end{align} 
The equation satisfied by $z$ is 
\begin{align}\label{gauge3}
\dt z 
- \dx^5 z
&
= \sum_{j=1}^\infty \sum_{\TT \in \Tr_j} \sum_{\ell=1}^5  
e^{t\dx^5}
\NN_\ell(\TT;e^{-t\dx^5}z)
\\
&
:= \sum_{j=1}^\infty \sum_{\TT \in \Tr_j} \sum_{\ell=1}^5  N_\ell(\TT;z)
.
\end{align}
As we mentioned at the end of Subsection \ref{Iteration12}, the derivation of equation \eqref{gauge3} is formal. In Section \ref{mainResult}, (see Proposition \ref{equivalence}), we prove that, for sufficiently smooth initial data, a function $u(t)$ is a solution to equation \eqref{5kdv} with initial data $u_0$ if and only if $z(t):= \mathcal{G}[u(t)]$ is a solution to \eqref{gauge3} with initial data $z_0:=\mathcal{G}[u_0]$.

\section{Linear and multilinear estimates}\label{analysis}
In this section, we engage with the analysis of the nonlinearities constructed in Section \ref{nfr}. We prove the invertibility of the gauge transformation, define the function spaces in which the solutions will lie and list some of their basic properties, and, lastly, prove the necessary multilinear estimates by reducing them to frequency-restricted estimates. Together, these three subsections give us the three regularity restrictions in Theorem \ref{LWP}.

\subsection{Invertibility of the gauge transformation}\label{secInvGauge}
In this subsection, we prove the invertibility of the gauge transformation $\mathcal{G}$ (see Definition \ref{gaugeDef}) in $\Ft L^{s,p}(\R)$ spaces. It is useful to note that, in the definition of the transformation, the quadratic term $\DD_2[\cdot,\cdot]$ localizes the frequencies on the set $A^c$, where the problematic high$\times$low interactions are not present. For that reason, we are able to invert $\mathcal{G}$ for $2\leq p \leq \infty$. However, in Section \ref{FREsection}, we will see that well-posedness can only hold for a more restricted range of $p$.

\begin{lemma}\label{InvGaugeLemma}
	Let $p\in [2,\infty]$, $s'\geq s> -\frac{1}{2}-\frac{1}{p}$ and $\delta>0$. Define the set $\mathcal{B}_\delta^{s',s}\subseteq \Ft L^{s',p}$ by 
	\begin{align}\label{ssBall}
		\mathcal{B}_\delta^{s',s}= \left\{f\in \Ft L^{s',p}: \|f\|_{\Ft L^{s,p}}< \delta \right\}.
	\end{align}
Then, for $\delta,\varepsilon>0$ small, with $\delta \ll \varepsilon$, the map $\mathcal{G}^{-1}$ in Definition \ref{gaugeDef} is a continuous bijection from $\mathcal{B}_\delta^{s',s}$ into a subset of $\mathcal{B}_{(1+\varepsilon)\delta}^{s',s}$ in the topology of $\Ft L^{s',p}$. Moreover, its inverse $\mathcal{G}$ is continuous and $\mathcal{B}_{(1-\varepsilon)\delta}^{s',s} \subseteq  \mathcal{G}^{-1}(\mathcal{B}_\delta^{s',s})$.
\end{lemma}
\begin{proof}
Assume first $s=s'$. Then $\mathcal{B}^{s,s}_\delta$ is just the ball of radius $\delta$ in $\Ft L^{s,p}(\R)$. If we prove that $\mathcal{G}^{-1}$ is just a small Lipschitz perturbation of the identity, then we have invertibility by the inverse function theorem. Assume $s<0$. For $p=\infty$, we have 
\begin{align}
	\|\DD_2[z_1,z_2]\|_{\Ft L^{s,\infty}} &\les \sup_{\xi}\int_{A^c} \frac{\jap{\xi}^s |\ft z_1(\xi_1)||\ft z_2(\xi_2)|}{\jap{\xi_1}^2}d\xi_1\\
	&\les \int_\R\frac{1}{\jap{\xi_1}^{2+2s}}d\xi_1 \|z_1\|_{\Ft L^{s,\infty}}\|z_2\|_{\Ft L^{s,\infty}}\\
	& \les \|z_1\|_{\Ft L^{s,\infty}}\|z_2\|_{\Ft L^{s,\infty}},
\end{align}
for $s>-\frac{1}{2}$. For the cubic term, we have
\begin{align}
	\|\DD_3[z_1,z_2,z_3]\|_{\Ft L^{s,\infty}} &\les \sup_{\xi}\int_{B^c} \frac{\jap{\xi}^s |\ft z_1(\xi_1)||\ft z_2(\xi_2)||\ft z_3(\xi_3)|}{\jap{\xi_1}^4}d\xi_1d\xi_2\\
	&\les \int_{\R^2}\frac{1}{\jap{\xi_1}^{4+3s}}d\xi_1d\xi_2 \|z_1\|_{\Ft L^{s,\infty}}\|z_2\|_{\Ft L^{s,\infty}}\|z_3\|_{\Ft L^{s,\infty}}\\
	& \les \|z_1\|_{\Ft L^{s,\infty}}\|z_2\|_{\Ft L^{s,\infty}}\|z_3\|_{\Ft L^{s,\infty}},
\end{align}
for $s>-\frac{2}{3}$. Now, for $p=2$, we have 
\begin{align}
	\|\DD_2[z_1,z_2]\|_{H^s} &\les \left(\int_\R\jap{\xi}^{2s}\left(\int_{A^c} \frac{ |\ft z_1(\xi_1)||\ft z_2(\xi_2)|}{\jap{\xi_1}^2}d\xi_1\right)^{2} d\xi\right)^{\frac{1}{2}}\\
	&\les \left(\int_\R \int_\R\frac{\jap{\xi}^{2s}}{\jap{\xi_1}^{4s+4}}|\ft z_1(\xi_1)|^2d\xi_1d\xi\right)^{\frac{1}{2}}\|z_2\|_{H^s}\\
	& \les \left(\int_\R\frac{1}{\jap{\xi_1}^{2s+4}}d\xi_1\right)^\frac{1}{2}\|z_1\|_{H^s}\|z_2\|_{H^s}\\
	&\les \|z_1\|_{H^s}\|z_2\|_{H^s},
\end{align}
for $s>-1$. For the cubic term
\begin{align}
	\|\DD_3[z_1,z_2,z_3]\|_{H^s}&\les \left(\int_\R\jap{\xi}^{2s}\left(\int_{B^c} \frac{ |\ft z_1(\xi_1)||\ft z_2(\xi_2)||\ft z_3(\xi_3)|}{\jap{\xi_1}^4}d\xi_1d\xi_2\right)^{2} d\xi\right)^{\frac{1}{2}}\\
	&\les \left(\int_\R \int_\R\frac{\jap{\xi}^{2s}}{\jap{\xi_1}^{6s+8}}|\ft z_1(\xi_1)|^2d\xi_1d\xi\right)^{\frac{1}{2}}\|z_2\|_{H^s}\|z_3\|_{H^s}\\
	& \les \left(\int_\R\frac{1}{\jap{\xi_1}^{4s+8}}d\xi_1\right)^\frac{1}{2}\|z_1\|_{H^s}\|z_2\|_{H^s}\|z_3\|_{H^s}\\
	&\les \|z_1\|_{H^s}\|z_2\|_{H^s}\|z_3\|_{H^s},
\end{align}
for $s>-\frac{7}{4}$. By interpolation, we have that 
\begin{align}\label{LpContraction}
	\|\DD_2[z_1,z_2]\|_{\Ft L^{s,p}}&\leq C\|z_1\|_{\Ft L^{s,p}}\|z_2\|_{\Ft L^{s,p}},\\
	\|\DD_3[z_1,z_2,z_3]\|_{\Ft L^{s,p}}&\leq C\|z_1\|_{\Ft L^{s,p}}\|z_2\|_{\Ft L^{s,p}}\|z_3\|_{\Ft L^{s,p}},
\end{align}
for $s>-\frac{1}{2}-\frac{1}{p}$. By taking $\delta>0$ small enough depending on $C$, $\varepsilon$ and the growth rate of $|\Tr_j|$, we have that $\DD_2$ and $\DD_3$ are $\varepsilon$-contractions on $\mathcal{B}^{s,s}_\delta$. The result of Lemma \ref{InvGaugeLemma} for $s=s'$, except for the last inclusion, immediately follows by the inverse function theorem. We now recall that the construction in Subsection \ref{gaugeSubsec} gives us 
\begin{align}
\mathcal{G}[u]= u + \sum_{j=1}^\infty \sum_{\TT\in \Tr_j}I(\TT, -i\mulsq(\TT);u),
\end{align}
where the sum converges in $\Ft L^{s,p}$ by \eqref{LpContraction}. Also, a calculation similar to the one for the case $s=s'$ gives us
\begin{align}
	\|I(\TT, -i\,\mulsq(\TT); u_1,\dots,u_{r})\|_{\Ft L^{s,p}}
\les C^j \prod_{k=1}^{r} \|u_k\|_{\Ft L^{s,p}},
\end{align}
where $r=|\TT^\infty|$. Since $|\xi| \leq r \max_{\bul \in \TT^\infty} |\xi_\bul|$, we have
\begin{align}
	\|I(\TT, -i\,\mulsq(\TT); u_1,\dots,u_r)\|_{\Ft L^{s',p}}
\les C^j \max_{\ell = 1,\dots,r}
\left\{ \|u_\ell\|_{\Ft L^{s',p}} \cdot \prod_{\substack{k=1 \\ k \neq \ell}}^{r} \|u_k\|_{\Ft L^{s,p}} \right\}.
\end{align}
For $\varepsilon$ small and $\delta C<\varepsilon$, we have 
\begin{align}\label{ineq1}
	\|\mathcal{G}[u]\|_{\Ft L^{s',p}}
\leq \left( 1 + \sum_{j = 1}^\infty |\Tr_j| (C\delta)^j \right) \|u\|_{\Ft L^{s',p}}
\leq (1+\varepsilon) \|u\|_{\Ft L^{s',p}},
\end{align}
and 
\begin{align}\label{ineq2}
	\|\mathcal{G}[u_1] - \mathcal{G}[u_2]\|_{\Ft L^{s',p}}
& \les \left( 1 + \sum_{j = 1}^\infty |\Tr_j| (C\delta)^{j-1} \max_{k=1,2} \|u_k\|_{\Ft L^{s',p}} \right) \|u_1 - u_2\|_{\Ft L^{s',p}}\\
& \les \left( 1 + \max_{k=1,2} \|u_k\|_{\Ft L^{s',p}} \right) \|u_1 - u_2\|_{\Ft L^{s',p}}. 
\end{align}
Recall that $j+1\leq r \leq 2j+1$ and that $|\Tr_j|$ grows exponentially with $j$. Inequalities \eqref{ineq1} and \eqref{ineq2} conclude the proof of continuity. Moreover, \eqref{ineq1} give us the last inclusion.
\end{proof}
\begin{remark}
The fact that we can obtain the result of Lemma \ref{InvGaugeLemma} for $2\leq p \leq \infty$ is merely a technical shortcut due to the interpolation. Although it does not improve the well-posedness results of Section \ref{mainResult}, it is further evidence of the obstructions caused by the high$\times$low interactions in the quadratic nonlinearity of equation \eqref{5kdv}.
\end{remark}
	
	\subsection{Fourier restriction spaces}
	The spaces for which we will derive the estimates are an adaptation of the classical Bourgain spaces (see \cite{Bourgain1}, \cite{Bourgain2}, \cite{LP}, and \cite{Tao2}) to the Fourier-Lebesgue context, following \cite{CCR} and \cite{Grunrock2}. Let $s,b\in \R$ and $1\leq p,q \leq \infty$. We define the Fourier restriction spaces $X^{s,b}_{p,q}$ as the closure of the Schwartz class $\mathcal{S}(\R_t \times\R_x)$ with respect to the norm
		\begin{align}
			\| u \|_{X^{s,b}_{p,q}} := \| \jap{\xi}^s \jap{\tau-\xi^5}^b \Ft_{t,x}(u) (\tau, \xi) \|_{L^p_\xi L^q_\tau}
            =
            \| \jap{\xi}^s \jap{\tau}^b \Ft_{t,x}(e^{-t \dx^5} u ) (\tau, \xi) \|_{L^p_\xi L^q_\tau}. 
		\end{align}
        Also, consider a smooth function $\psi\in C_c^\infty(\R)$ with $\psi\equiv 1$ on $[-1,1]$ and $\psi\equiv 0$ on $\R\setminus [-2,2]$, and, given $T>0$, denote $\psi_T(t)=\psi(t/T)$.

\begin{lemma}[{\cite[Lemmas 1 and 2]{Grunrock1}}]\label{Linear_p}
			Assume $2\leq p<\infty$, $b' +1\ge b \ge 0 \ge b'> -\frac{1}{p}$ and $b>\frac{1}{p'}$.

			\noi{(i)} The following embedding holds: $X^{s,b}_{p} \hookrightarrow C(\R;\Ft L^{s,p}(\R))$. 
            
			\smallskip
			\noi{(ii)} For $0<T\leq 1$, $f \in \Ft L^{s,p}(\R)$ and $F \in X^{s, b'}_{p}$, we have
			\begin{align}
				\| \psi e^{t\dx^5} f \|_{X^{s,b}_{p}} &\les \| f \|_{\Ft L^{s,p}}, \label{Linear_pEst1}
                \\
				\bigg\| \psi_T (t) \int_0^t e^{(t-t')\dx^5 } F(t') \, dt' \bigg\|_{X^{s,b}_{p} } 
                &
                \les T^{1+b'-b} \| F \|_{X^{s,b'}_{p}}. \label{Linear_pEst2}
			\end{align}
			
		\end{lemma}

For the $p=\infty$ case, we have
		\begin{lemma}[{\cite[Lemma 3.2]{CCR}}]\label{Linear_infty}
			Let $s\in\R$ and $b,\tilde b, b', \tilde b'\in\R$ satisfy
            \begin{align}
                -1 < b' \leq 0 \leq b < 1 + b'
                \quad 
                \text{and} 
                \quad 
                -1 < \tilde b' \leq 0 \leq \tilde b < 1 + \tilde b', 
            \end{align}
        and let $\widetilde{u}(t) := e^{-t\dx^5 } u(t)$. 
        
            \noi 
			{(i)} For $b>0$,  given $u\in X^{s,b}_{\infty,1}$, we have $\widetilde{u}\in C(\R;\Ft L^{s,\infty}(\R))$ with
			\begin{align}
				\|\widetilde{u}\|_{L^\infty_t\Ft L^{s, \infty}_x}\les \|u\|_{X^{s,b}_{\infty,1}}, 
			\end{align}
			and the following embedding holds
			\begin{align}
				X^{s,b}_{\infty, 1} &
                \hookrightarrow C(\R; \Ft L_{\mathrm{loc}}^{s,\infty}(\R))\cap L^\infty(\R; \Ft L^{s,\infty}(\R)), 
			\end{align}
            where $f \in \Ft L^{s, \infty}_{\mathrm{loc}}(\R)$ if, for any compact set $K\subset \R$, $P_K f \in \Ft L^{s, \infty}(\R)$ (recall the definition of $P_K$ in Subsection \ref{notation1}).

			\smallskip
			
			\noi {(ii)} 
            For $ 1 \leq q \leq \infty$, we have 
			\begin{align}
				\| \psi e^{t\dx^5} f \|_{X^{s,b}_{\infty,q}} \les \| f \|_{\Ft L^{s,\infty}}.
			\end{align}

			\noi{(iii)} 
            The following inhomogeneous estimates hold
			\begin{align}
				\bigg\| \psi_T (t) \int_0^t e^{(t-t')\dx^5 } F(t') \, dt' \bigg\|_{X^{s,\tilde{b}}_{\infty,1} } & \les T^{1+\tilde{b}'-\tilde{b}} \| F \|_{X^{s,\tilde{b}'}_{\infty,1}}
                ,
            \\
				\bigg\| \psi_T (t) \int_0^t e^{(t-t')\dx^5} F(t') \, dt' \bigg\|_{X^{s,b}_{\infty, \infty} } 
                &
                \les T^{1+b'-b} \| F\|_{X^{s, b'}_{\infty, \infty}} + T^{2+\tilde{b}' -b} \|F\|_{X^{s, \tilde{b}'}_{\infty, 1}}.
			\end{align}

		\end{lemma}

\subsection{Reduction to frequency-restricted estimates}\label{Reduction}
	
	This subsection is devoted to proving the results about how we can reduce a local well-posedness result to a frequency-restricted estimate on the nonlinearity. We use the techniques developed in \cite{COS}, \cite{CLS} and \cite{CCR}, quoting some of the results whose proofs can be found there and, when the adaptation to our context is not direct, we point out the main differences. We highlight the fact that the estimates in \cite{CCR} are obtained via an interpolation between $L^2$ and $L^\infty$ estimates. In our case, since well-posedness for equation \eqref{5kdv} cannot be proved by a standard fixed point argument in the $L^2$-based spaces, we must prove estimates for a general $p\in (4,\infty)$ (see Remark \ref{Highlow}).

    Now, we give an overview of the frequency-restricted method. Essentially, if one considers a general dispersive PDE of the form 
    \begin{align}
    \dt u-iL(D)u=N[u],
    \end{align}
where $L$ is a pseudo-differential operator with a real symbol, that is, $L(D)u=[L(\xi)\ft{u}]^\vee$ for a real function $L$. Also, $N$ is a nonlinearity of the form
		\begin{align}\label{nonlinearity}
			\Ft_x (N[u_1,\dots, u_k])(\xi)=\int_{\xi=\xi_1+\dots+\xi_k} m(\xi_1,\dots,\xi_k)\prod_{j=1}^k\ft{u}_j(\xi_j) d\xi_1\cdots d\xi_{k-1}, 
		\end{align}
where $m$ denotes a Fourier multiplier, then, a standard fixed point argument to prove local well-posedness in $X^{s,b}_{\tau=L(\xi)}$ essentially follows from an estimate of the form 
\begin{align}\label{multilinearEst}
\|N[u_1,\dots,u_k]\|_{X^{s,b-1}_{\tau=L(\xi)}}\les \prod_{j=1}^k\|u_j\|_{X^{s,b}_{\tau=L(\xi)}}.
\end{align}
In \cite{CCR}, the authors show that the same principle applies to our Fourier restriction spaces $X^{s,b}_{p,q}$, in a slightly more delicate fashion when $p=\infty$. The proofs of Lemmas \ref{frequency1} and \ref{frequency3}, that is, the $p=\infty$ case, are essentially the same as for the Bourgain spaces with the KdV symbol in \cite{CCR}. We include a sketch of their proof of Lemma \ref{frequency1} for completeness.

Let $\Phi = \Phi(\xi, \xi_1, \dots, \xi_k)$ denote the phase function given by
\begin{align}\label{phase}
 \Phi=-\xi^5+\sum_{j=1}^k\xi_j^5.
\end{align}
		\begin{lemma}[{\cite[Lemma 3.3]{CCR}}]\label{frequency1}
			Let $m= m(\xi_1,\xi_2)$ be a multiplier and $N$ a bilinear operator as in \eqref{nonlinearity} with $k=2$. 
Suppose that there exist $s\in\R$ and $\beta,\lambda\ge 0$ with $\beta+\lambda<1$ such that
			\begin{align}
				\sup_{\xi} \int_{\xi=\xi_1+\xi_2}\frac{|m(\xi_1,\xi_2)|\jap{\xi}^s}{\jap{\xi_1}^s\jap{\xi_2}^s} \ind_{|\Phi-\alpha|<M} d\xi_1 \les \jap{\alpha}^\lambda M^\beta, 
			\end{align}
for any $\alpha\in \R$ and $M>1$,
where $\Phi$ is as in \eqref{phase}.
Then, choosing $b,\tilde b\in\R$ satisfying 
\begin{align}
 \beta<b<1-\lambda
\quad 
\text{and}
\quad 
 0<\tilde{b}<b-\beta, 
\end{align}
the following estimate holds
\begin{align}
    \left\|\psi_T (t)\int_0^t e^{(t-t')\dx^5}N[u_1,u_2](t')dt' \right\|_{X^{s,b}_{\infty, \infty} \cap X^{s,\tilde{b}}_{\infty,1}}  \les T^{0+}\|u_1\|_{X^{s,b}_{\infty, \infty} \cap X^{s,\tilde{b}}_{\infty,1}}\|u_2\|_{X^{s,b}_{\infty, \infty} \cap X^{s,\tilde{b}}_{\infty,1}}.
\end{align}

		\end{lemma}

		\begin{proof} Choosing $b, \tilde b$ as in the hypotheses and $b', \tilde b'$ satisfying
			\begin{align}
				b < 1+b' < 1-\lambda
             \quad
             \text{and}
             \quad 
             -1+\tilde{b}<\tilde{b}'<b-\beta-1,
			\end{align} 
allows us to use Lemma \ref{Linear_infty}, and the proof is reduced to proving 
\begin{align}
	\left\|N[u_1,u_2] \right\|_{X^{s,b'}_{\infty, \infty} \cap X^{s,\tilde{b}'}_{\infty,1}}\les \|u_1\|_{X^{s,b}_{\infty, \infty} \cap X^{s,\tilde{b}}_{\infty,1}}\|u_2\|_{X^{s,b}_{\infty, \infty} \cap X^{s,\tilde{b}}_{\infty,1}}.
\end{align}
First, we estimate $\left\|N[u_1,u_2] \right\|_{X^{s,b'}_{\infty, \infty}}$. By definition, we have 
\begin{align}
	(\tau - \xi^5) - \Phi = (\tau_1 - \xi_1^5 ) + (\tau_2 - \xi_2^5), 
\end{align}
then, by symmetry, we may assume that $|\Phi - (\tau-\xi^5) | \les |\tau_1 - \xi_1^5|$. That gives us 
\begin{align}
	\|N[u_1,u_2] \|_{X^{s,b'}_{\infty, \infty}} &\les \sup_{\tau,\xi} \int 
|m(\vec\xi) | \jap{\xi}^s
\jap{\tau-\xi^5}^{b'}
|\ft{u}_1(\tau_1, \xi_1) 
\ft{u}_2(\tau_2, \xi_2)
| 
d\tau_1 d\xi_1 
\\
& 
\les 
 \|u_1\|_{X^{s,b}_{\infty,\infty}}
 \|u_2\|_{X^{s,0}_{\infty, 1}}
\sup_{\tau,\xi} 
\int_{\xi = \xi_1 + \xi_2} 
\frac{|m(\vec\xi)| \jap{\xi}^s}{\jap{\xi_1}^s \jap{\xi_2}^s}
\frac{\jap{\tau-\xi^5}^{b'}}{\jap{\Phi - (\tau-\xi^5)}^{b}}
d\xi_1 
\\
& 
\les 
 \|u_1\|_{X^{s,b}_{\infty,\infty}}
 \|u_2\|_{X^{s,0}_{\infty, 1}}
\sup_{\alpha,\xi} 
\int_{\xi = \xi_1 + \xi_2}\frac{|m(\vec\xi)| \jap{\xi}^s}{\jap{\xi_1}^s \jap{\xi_2}^s}  \frac{\jap{\alpha}^{b'}}{\jap{\Phi-\alpha}^b  } d\xi_1 \\
&
\les 
\|u_1\|_{X^{s,b}_{\infty,\infty}}
 \|u_2\|_{X^{s,0}_{\infty, 1}}\sup_{\alpha,\xi}
\ \jap{\alpha}^{b'}
\bigg( 
\int \frac{|m(\vec\xi)| \jap{\xi}^s}{\jap{\xi_1}^s \jap{\xi_2}^s}\ind_{|\Phi-\alpha|\leq 1} d\xi_1
\\
&\qquad \qquad \qquad \qquad \qquad \qquad \qquad+
\sum_{M> 1 \text{ dyadic}} \frac{1}{M^{b}}\int \frac{|m(\vec\xi)| \jap{\xi}^s}{\jap{\xi_1}^s \jap{\xi_2}^s}\ind_{|\Phi-\alpha|\sim M} d\xi_1 
\bigg)
\\
&\les \|u_1\|_{X^{s,b}_{\infty,\infty}}
 \|u_2\|_{X^{s,0}_{\infty, 1}}
\sup_{\alpha,\xi}\sum_{M \text{ dyadic}} \frac{\jap{\alpha}^{b'}}{M^{b}}\int \frac{|m(\vec\xi)| \jap{\xi}^s}{\jap{\xi_1}^s \jap{\xi_2}^s}\ind_{|\Phi-\alpha|<M} d\xi_1
\\
&
\les \|u_1\|_{X^{s,b}_{\infty,\infty}}
 \|u_2\|_{X^{s,0}_{\infty, 1}}\sup_{\alpha,\xi}\sum_{M \text{ dyadic}} \frac{\jap{\alpha}^{b'+\lambda}}{M^{b-\beta}} \\
 & \les \|u_1\|_{X^{s,b}_{\infty,\infty}}
 \|u_2\|_{X^{s,0}_{\infty, 1}}.
\end{align}
Now, for the estimate of $\left\|N[u_1,u_2] \right\|_{X^{s,\tilde{b}'}_{\infty,1}}$, we have two cases.

\noi
\textbf{Case 1.} $|\tau-\xi^5|\ges |\Phi|$. We have
 \begin{align}
	\|N[u_1,u_2]\|_{X^{s,\tilde{b}'}_{\infty,1}} & \les \sup_\xi
\int  \int 
|m(\vec\xi)|
\jap{\xi}^s
 \jap{\tau-\xi^5}^{\tilde{b}'}  | \ft{u}_1 (\tau_1, \xi_1) \ft{u}_2(\tau_2, \xi_2)|  d\tau_1 d\xi_1 d\tau\\
 & \les \bigg( 
\prod_{j=1, 2}\|u_j\|_{X^{s,\tilde{b}}_{\infty,1}}
\bigg)
\sup_\xi \int_{\xi=\xi_1+\xi_2} \frac{|m(\vec\xi)| \jap{\xi}^s}{\jap{\xi_1}^s \jap{\xi_2}^s} \jap{\Phi}^{\tilde{b}'} d\xi_1  \\
&
\les 
\bigg( 
\prod_{j=1, 2}\|u_j\|_{X^{s,\tilde{b}}_{\infty,1}}
\bigg)
\sum_{M \text{ dyadic}} M^{\tilde{b}'} \sup_\xi \int \frac{|m(\vec\xi)| \jap{\xi}^s}{\jap{\xi_1}^s \jap{\xi_2}^s}
\ind_{|\Phi|<M} d\xi_1 \\
& 
 \les 
\prod_{j=1, 2}\|u_j\|_{X^{s,\tilde{b}}_{\infty,1}}.
\end{align}

\noi
\textbf{Case 2.} $|\tau-\xi^5|\ll |\Phi|$. We can assume that $|\tau_1-\xi_1^5|\ges |\Phi|$ to obtain 
\begin{align}
	\|N[u_1,u_2]\|_{X^{s,\tilde{b}'}_{\infty,1}} 
&
\les \sup_\xi \int \int 
|m(\vec\xi)|
\jap{\xi}^s \frac{\jap{\tau-\xi^5}^{\tilde{b}'}}{\jap{\tau_1-\xi_1^5}^b} \jap{\tau_1-\xi_1^5}^b
|\ft{u}_1(\tau_1, \xi_1)
\ft{u}_2(\tau_2, \xi_2)
|
 d\tau_1 d\xi_1 d\tau
 \\
 & \les\|u_1\|_{X^{s,b}_{\infty,\infty}} \|u_2\|_{X^{s,\tilde{b}}_{\infty,1}} \sup_\xi \int \int 
\frac{|m(\vec\xi)| \jap{\xi}^s}{\jap{\xi_1}^s \jap{\xi_2}^s} \frac{\jap{\tau-\xi^5}^{\tilde{b}'+1+}}{\jap{\tau_1-\xi_1^5}^b\jap{\tau-\xi^5}^{1+}}
 d\xi_1 d\tau\\
&
\les 
\|u_1\|_{X^{s,b}_{\infty,\infty}} \|u_2\|_{X^{s,\tilde{b}}_{\infty,1}} 
\sup_\xi \int \frac{|m(\vec\xi)| \jap{\xi}^s}{\jap{\xi_1}^s \jap{\xi_2}^s} \frac{1}{\jap{\Phi}^{b-\tilde{b}'-1-}\jap{\tau-\xi^5}^{1+} } d\tau d\xi_1 
\\
&
\les 
\|u_1\|_{X^{s,b}_{\infty,\infty}} \|u_2\|_{X^{s,\tilde{b}}_{\infty,1}} 
\sum_{M \text{ dyadic}} M^{1-b+\tilde{b}'+} \sup_\xi \int \frac{|m(\vec\xi)| \jap{\xi}^s}{\jap{\xi_1}^s \jap{\xi_2}^s} \ind_{|\Phi|<M} d\xi_1
\\
&
 \les\|u_1\|_{X^{s,b}_{\infty,\infty}}  \|u_2\|_{X^{s,\tilde{b}}_{\infty,1}},
\end{align}
which concludes the proof.
		\end{proof}

		\begin{lemma}[{\cite[Lemma 3.5]{CCR}}]\label{frequency3}
			Fix $2\leq \ell\leq k$. Suppose that there exist $0\leq \beta<1$ and multipliers $\mathcal{M}_1:\R^\ell \to \R^+$ and $\mathcal{M}_2:\R^{k-\ell}\to \R^+$ such that
			\begin{align}
				\frac{|m(\xi_1, \dots, \xi_k)|\jap{\xi}^s}{\prod_{j=1}^k\jap{\xi_j}^s} \les \mathcal{M}_1(\xi_1,\dots, \xi_{\ell})\mathcal{M}_2(\xi_{\ell+1},\dots, \xi_{{k}}),
			\end{align}

            \noi 
            satisfying the following bounds
            \begin{align}
                \sup_{\xi, \xi_{\ell+1},\dots , \xi_{k},\alpha} \int_{\xi=\xi_1 + \cdots + \xi_k} \mathcal{M}_1(\xi_1,\dots,\xi_\ell) \ind_{|\Phi-\alpha|<M} d\xi_1\cdots d\xi_{\ell-1} &
                \les  
                M^\beta, 
                 \\
                 \int \mathcal{M}_2(\xi_{\ell+1},\dots, \xi_{{k}}) d\xi_{\ell+1}\cdots d\xi_k
                &
                \les 1,
            \end{align}
            for $\Phi$ as in \eqref{phase}. 
            Then given $b,\tilde b\in \R$ with
            \begin{align}
            1-\frac{1-\beta}{\ell}<b<1,\quad 0<\tilde{b}<b-\beta, 
            \end{align}
            the following  bound holds:
			\begin{align}
				\left\|\psi_T (t)\int_0^te^{(t-t')\dx^5}N[u_1,\dots, u_k](t')dt' \right\|_{X^{s,b}_{\infty, \infty}\cap X^{s,\tilde{b}}_{\infty, 1}} & \les T^{0+}\prod_{j=1}^k\|u_j\|_{X^{s,b}_{\infty, \infty} \cap X^{s,\tilde{b}}_{\infty,1}}.
			\end{align}
		
		\end{lemma}

\begin{lemma}\label{frequency2}
            Let $s\in\R$ and $2\leq p<\infty$. 
			Suppose that there exists $0<\beta<1$ such that, for all $M>1$, 
			\begin{align}\label{frequencyLp}
					\sup_{\xi,\alpha}\int_{\xi=\xi_1+\cdots+ \xi_k}
                    \frac{|m(\xi_1,\dots,\xi_k)|^{p'}\jap{\xi}^{p's}}{\prod_{j=1}^k\jap{\xi_{j}}^{p's}}\ind_{|\Phi-\alpha|<M} d\vec \xi \les M^\beta;
            \end{align}
with $\Phi$ as in \eqref{phase}.
			Then, for $b=\frac{1}{p'}+$, we have
			\begin{align}
				\left\|\psi_T (t)\int_0^te^{(t-t')\dx^5} N[u_1,\dots, u_k](t')dt'\right\|_{X^{s,b}_{p}} \les T^{0+}\prod_{j=1}^k\|u_j\|_{X^{s,b}_{p}}.
			\end{align}
        
		\end{lemma}
\begin{proof} Choose $b'=(b-1)+$. By Lemma \ref{Linear_p}, we only need to prove  
	\begin{align}
		\|N[u_1,\dots,u_k]\|_{X^{s,b'}_{p}}& \les \prod_{j=1}^k\|u_j\|_{X^{s,b}_{p}}.
	\end{align}
By duality,
\begin{align}
\|N[u_1,\dots,u_k]\|_{X^{s,b'}_{p}}& =\sup_{\substack{f\in L^{p'}_{\tau,\xi}\\ \|f\|_{L^{p'}_{\tau,\xi}}=1}}\left|\int_{\substack{\xi=\xi_1+ \dots + \xi_k\\ \tau=\tau_1+\dots + \tau_k}} m(\xi_1,\dots,\xi_k)\jap{\xi}^s\jap{\tau - \xi^5}^{b'} f(\xi,\tau)\prod_{j=1}^k\Ft_{x,t}(u_j) d\xi_1\dots d\xi_k d\tau_1\dots d\tau_k\right|	\\
& :=\textbf{I}.
\end{align}
We use H\"older's inequality to obtain
\begin{align}\label{holder1}
\textbf{I}\leq \sup_{f}\left(\int \frac{|m(\xi_1,\dots,\xi_k)|^{p'}\jap{\xi}^{sp'}}{\prod_{j=1}^k\jap{\xi_j}^{sp'}}F(f, \xi_1,\dots,\xi_k)^{p'}d\xi_1\dots d\xi_k \right)^{\frac{1}{p'}}\prod_{j=1}^k \|u_j\|_{X^{s,b}_{p}},
\end{align}
where $F$ is given by
\begin{align}
	F =\left( \int_{\tau=\tau_1+\dots+\tau_k} \frac{\jap{\tau -\xi^5}^{p'b'}|f(\xi,\tau)|^{p'}}{\prod_{j=1}^k\jap{\tau_j - \xi_j^5}^{p'b}}d\tau_1\dots d\tau_k \right)^{\frac{1}{p'}}.
\end{align}
We use the elementary estimate
\begin{align}
	\int_\R \frac{1}{\jap{\tau - a_1}^{p'b}\jap{\tau - a_2}^{p'b}}d\tau \les \frac{1}{\jap{a_1-a_2}^{p'b}},
\end{align}
for $a_1,a_2\in \R$, in each of the first $k-1$ integrals with respect to $\tau_j$, to obtain 
\begin{align}\label{holder2}
	\int \frac{\jap{\tau -\xi^5}^{p'b'}}{\prod_{j=1}^k\jap{\tau_j - \xi_j^5}^{p'b}}d\tau_1 \dots d\tau_{k-1} \les \frac{\jap{\tau -\xi^5}^{p'b'}}{\jap{\tau - \xi^5 + \Phi}^{p'b}}\les \frac{1}{\jap{\tau - \xi^5 +\Phi}^{p'b}},
\end{align}
where we used that $b'\leq 0$. Replacing \eqref{holder2} into \eqref{holder1}, we have 
\begin{align}
	\|N[u_1,\dots,u_k]\|_{X^{s,b'}_{p}}& \les  \sup_{\xi,\alpha}\left(\int \frac{|m(\xi_1,\dots,\xi_k)|^{p'}\jap{\xi}^{sp'}}{\jap{\Phi-\alpha}^{p'b}\prod_{j=1}^k\jap{\xi_j}^{sp'}}d\xi_1\dots d\xi_{k-1} \right)^{\frac{1}{p'}}\prod_{j=1}^k \|u_j\|_{X^{s,b}_{p}}\\
	& \les \sum_{M \text{dyadic}}\frac{1}{M^{b}} \sup_{\xi,\alpha}\left(\int \frac{|m(\xi_1,\dots,\xi_k)|^{p'}\jap{\xi}^{sp'}\ind_{|\Phi-\alpha|<M}}{\prod_{j=1}^k\jap{\xi_j}^{sp'}}d\xi_1\dots d\xi_{k-1} \right)^{\frac{1}{p'}}\prod_{j=1}^k \|u_j\|_{X^{s,b}_{p}}\\
	& \les \sum_{M \text{dyadic}}\frac{M^\frac{\beta}{p'}}{M^{b}}\prod_{j=1}^k \|u_j\|_{X^{s,b}_{p}} \les \prod_{j=1}^k \|u_j\|_{X^{s,b}_{p}},
\end{align}
since $\beta < bp'$.
\end{proof}

\begin{lemma}\label{frequency4}
Let $s\in\R$ and $2\leq p<\infty$, and fix $2\leq \ell \leq k$. Suppose there exist $0<\beta <1$ and  $\mathcal{M}_1:\R^\ell\to \R^+$, $\mathcal{M}_2: \R^{k-\ell} \to \R^+$ multipliers such that
            \begin{align}
            \frac{|m(\xi_1, \dots, \xi_k)|^{p'}\jap{\xi}^{p's}}{\prod_{j=1}^k\jap{\xi_{j}}^{p's}}
            \les 
                \mathcal{M}_1\cdot \mathcal{M}_2,
            \end{align}
            and
			\begin{align}
                \sup_{\xi,\alpha} \int_{\xi=\xi_1 + \cdots + \xi_k} \mathcal{M}_1 \ind_{|\Phi-\alpha|<M} d\xi_1\cdots d\xi_{\ell-1} &
                \les  
                M^\beta, 
                 \\
                 \int \mathcal{M}_2 d\xi_{\ell+1}\cdots d\xi_k
                &
                \les 1,
            \end{align}
            for all $M\ge 1$, 
            where $\Phi$ is as in \eqref{phase}. 
			Then the following estimate holds for $b=\frac{1}{p'}+$
            \begin{align}
				\bigg\|\psi_T(t)\int_0^te^{(t-t')\dx^5}N[u_1,\dots, u_k](t')dt' \bigg\|_{X^{s,b}_{p}} & \les T^{0+}\prod_{j=1}^k\|u_j\|_{X^{s,b}_{p}}.
			\end{align} 
		\end{lemma}
		\begin{proof} We will show that, under these conditions, we can recover the hypotheses of Lemma \ref{frequency2}. In fact, we have 
			\begin{align}
				\sup_{\xi,\alpha}\int_{\xi=\xi_1+\cdots+ \xi_k}
                    \frac{|m(\xi_1,\dots,\xi_k)|^{p'}\jap{\xi}^{p's}}{\prod_{j=1}^k\jap{\xi_{j}}^{p's}}\ind_{|\Phi-\alpha|<M} d\vec \xi& \les \sup_{\xi,\alpha} \int_{\xi=\xi_1+\dots+\xi_k} \mathcal{M}_1\cdot \mathcal{M}_2 \ind_{|\Phi-\alpha|<M} d\xi_1\dots d\xi_{k-1}\\
					& := \textbf{I}.
			\end{align}
		Note that 
		\begin{align}
			\textbf{I}& \leq \sup_{\xi,\alpha} \int_{\xi=\xi_1 + \cdots + \xi_k} \mathcal{M}_1(\vec{\xi}) \ind_{|\Phi-\alpha|<M}  \cdot \left(\sup_{ \xi_{1},\dots , \xi_{\ell}}\int \mathcal{M}_2(\vec \xi) d\xi_{\ell+1}\cdots d\xi_{k}\right)d\xi_1\dots d\xi_{\ell -1} \\
			&\les \sup_{\xi, \xi_{\ell+1},\dots , \xi_{k},\alpha} \int_{\xi=\xi_1 + \cdots + \xi_k} \mathcal{M}_1(\vec{\xi}) \ind_{|\Phi-\alpha|<M}  d\xi_1\cdots d\xi_{\ell-1}\\
              &  \les 
                M^\beta.
		\end{align}
		By Lemma \ref{frequency2}, we have the result.
        \end{proof}

		\begin{lemma}[{\cite[Lemma 3.3]{CLS}}]\label{frequency5}
			Let $K:\R^n\times \R^m\times \R\to \R^+$ be a positive measurable function such that, for some $N\in \N$,
			\begin{align}
			|K(x,y,M)|\les \max\{1,|x|,|y|\}^N,\quad \forall x\in\R^n,y\in \R^m, M\in \R.
			\end{align}
			Suppose that
			\begin{align}
			\sup_y \int K(x,y,M)\max\{1,|x|,|y|\}^{0+} dx \les M,\quad \text{for all }M>1.
			\end{align}
			Then there exists $0<\beta<1$ such that
			\begin{align}
			\sup_y \int K(x,y,M) dx \les M^{\beta},\quad \text{for all } M>1.
			\end{align}
		\end{lemma}
    
		\begin{lemma}[{\cite[Lemma 3.11]{BH}}]\label{morse}
		Let $\Phi: \R^2\times \R^d \to \R$, $\Phi=\Phi(x,y;z)$ be a smooth function such that 
        \begin{align}
		\nabla_{xy} \Phi(x_0,y_0;z_0) = 0,\qquad\det(D^2_{xy} \Phi)(x_0,y_0;z_0) \ne 0.
		\end{align}
Then, for $|z-z_0|$ small, there exist a unique critical point $(x_0(z),y_0(z))$ near $(x_0,y_0)$ and  a smooth local change of variables $f^z: (p,q) \mapsto (x,y) $ such that $f^z(0,0) = (x(z),y(z))$ and 
\begin{align}
\Phi(x,y;z) = \Phi(x_0(z), y_0(z)) + \lambda_1 p^2 + \lambda_2 q^2, 
\end{align}
where $\lambda_1,\lambda_2 \in \{\pm1\}$ are the signs of the eigenvalues of $D^2_{xy}\Phi(x_0,y_0;z_0)$. 
		\end{lemma}
         
		\begin{lemma}[Sublevel Estimates {\cite[Lemma 5]{COS}}]\label{sublevel}
			Given $\alpha\in \R$ and $M\geq 1$, the following estimates hold
			\begin{align}
				 \int_{|q_1|, |q_2|\leq 1}  \ind_{|q_1^2\pm q_2^2-\alpha|<M}dq_1dq_2 &\les M^{1-}, \\
				\int_{-1}^{1} \ind_{|q^2  -\alpha | < M} dq 
                &\les \sqrt M.
			\end{align}

		\end{lemma}

\subsection{Frequency-restricted estimates}\label{FREsection}

As we have seen in Subsection \ref{Reduction}, local well-posedness for equation \eqref{gauge3} reduces to proving an estimate like \eqref{multilinearEst} for the nonlinearities $N_\ell$ defined in Lemma \ref{Nell}. The goal of this subsection is to prove the frequency estimates in the hypotheses of Lemmas \ref{frequency1}--\ref{frequency4}, for $N_\ell$, $\ell=1,\dots,5$, and $p\in (4,\infty)$.
\begin{remark}\label{Highlow}
	We recall that, in \cite{Pilod}, Pilod proved that the data-to-solution map for equation \eqref{5kdv} cannot be $C^2$ in $H^s(\R)$ for any $s\in \R$. In that work, the author explores the high$\times$low interactions between $\xi_1$ and $\xi_2$ in the nonlinearity $\dx(u\dx^2 u)$. This is the reason why we have to consider $p>4$ in Proposition \ref{propLpEst} below. More precisely, if we want to prove a frequency estimate like \eqref{frequencyLp} for the nonlinearity $\NN(\<12>, u)$, we have to bound
	\begin{align}
		\sup_{\alpha, M} 
\int_{\xi=\xi_1+\xi_2}\frac{ \jap{\xi}^{p's } }{\jap{\xi_1}^{p's} \jap{\xi_2}^{p's} } |\mul_{1} (\TT)|^{p'} \ind_{|\phi(\TT) - \alpha| < M }d\xi_1 \les  \sup_{\alpha, M} 
\int_{\xi=\xi_1+\xi_2}\frac{\jap{\xi}^{p'(s+1)}|\xi_1|^{2p'} \ind_{A}}{\jap{\xi_1}^{p's}\jap{\xi_2}^{p's}} \ind_{|\phi(\TT) - \alpha| < M }d\xi_1,
	\end{align}
assuming $|\xi_1|\geq |\xi_2|$. Assuming also that $s<0$, note that, in the set $A$, if we have $|\xi_1|\geq 1$, then $|\xi|\sim |\xi_1|\ges |\xi_2|$. Hence, if we perform a change of variables $\xi_1\mapsto \phi$, we get $|\partial_{\xi_1}\phi|\sim |\xi_1|^4$ and  
\begin{align}
	\sup_{\alpha, M} 
\int_{\xi=\xi_1+\xi_2}\frac{\jap{\xi}^{p'(s+1)}|\xi_1|^{2p'} \ind_{A}}{\jap{\xi_1}^{p's}\jap{\xi_2}^{p's}} \ind_{|\phi(\TT) - \alpha| < M }d\xi_1 \les \sup_{\alpha,M} \int \jap{\xi_1}^{3p'-4}\ind_{|\phi - \alpha| < M }d\phi,
\end{align}
which we cannot control unless $3p'-4<0$, that is, $p>4 $.
\end{remark}

 \begin{proposition}\label{propInftyEst}
Let $s>-\frac{2}{3}$, $j \in\N$, $\TT \in \Tr_j$, with $|\TT^\infty|=m\in [j+1,2j+1]$ and $N_\ell(\TT)$, $\ell=1,\dots, 5$. Then there exist 
$b=1-$ and $\tilde{b}=0+$ such that
	\begin{align}\label{inftyEst}
		\left\| \int_0^t e^{(t-t')\dx^5}N_\ell(\TT; z_1,\dots, z_{m})(t')dt'\right\|_{X^{s,b}_{\infty, \infty} (0,T)\cap X^{s,\tilde b}_{\infty, 1}(0,T)}
        \leq T^{0+} C^j\prod_{k=1}^{m}\|z_k\|_{X^{s,b}_{\infty, \infty} (0,T) \cap X^{s,\tilde{b}}_{\infty,1}(0,T)}, 
	\end{align}
for some constant $C>0$ independent of $j$ and $\TT$. 
\end{proposition}
\begin{proof}
	Recall that the nonlinearities $N_\ell$ are of the same type as equation \eqref{nonlinearity}, where the multipliers are given in Lemma \ref{Nell}. Then, in order to get \eqref{inftyEst}, we just need to prove that $N_\ell$ satisfies the hypotheses of Lemmas \ref{frequency1} and \ref{frequency3}. We divide the analysis into 5 cases, namely $\ell=1,\dots 5$, and each of those cases into subcases regarding the division of the frequency regions and the cases where the nodes split into two or three leaves. We also assume $s<0$ for simplicity.
\smallskip

\noi
\textbf{Case 1:} $\ell=1$. By Lemma \ref{Nell}, we only have to consider the trees \<12> and \<13>. For $\TT=\<12>$, we have 
\begin{align}
\jap{\xi}^s
| {\mul}_1(\<12>) | 
\prod_{\bul\in \TT^\infty} \jap{\xi_\bul}^{-s}
\les 
\frac{\jap{\xi}^s |\xi||\xi_1|(|\xi_1|+|\xi_2|)}{\jap{\xi_1}^s \jap{\xi_2}^s} \ind_{A}.
\end{align}
By symmetry, we assume that $|\xi_1| \ge |\xi_2|$.
Due to the restriction to the set $A$, we have either $|\xi_1| \leq 1$ or $|\xi| \sim |\xi_1| \sim | \xi_1 - \xi_2 | \ges |\xi_2|$. 
In the first case, the multiplier is bounded and we are integrating over a bounded domain, thus, the frequency integral is bounded by a constant  
\begin{align}
\sup_{\alpha, M} 
\int_{\xi=\xi_1+\xi_2}\frac{ \jap{\xi}^{s+ } }{\jap{\xi_1}^s \jap{\xi_2}^s } |\mul_{1} (\TT)| \ind_{|\phi(\TT) - \alpha| < M }d\xi_1 \les 1.
\end{align}
In the second case, we perform the change of variables $\xi_1 \mapsto \phi $, where $\phi=\phi(\<12>)$. By definition, $\phi = \phi(\<12>) = -\xi^5+\xi_1^5+\xi_2^5$, so 
\begin{align}
| \partial_{\xi_1} \phi | \sim  |\xi_1^2 \xi (\xi_1 - \xi_2)| \sim |\xi|^4,
\end{align}
and that gives us
	\begin{align}
    \sup_\xi
\int_{\xi=\xi_1+\xi_2} 
\frac{ \jap{\xi}^{s+ } }{\jap{\xi_1}^s \jap{\xi_2}^s } |\mul_{1} (\TT)| \ind_{|\phi - \alpha| < M }d\xi_1
 &
\les 
\sup_\xi
\int_{A} \frac{\jap{\xi_1}^{3 + s + }}{\jap{\xi_{1}}^{s}\jap{\xi_{2}}^{s}} \ind_{|\phi - \alpha| < M } d\xi_{1} 
\\&\les 
\sup_\xi
 \int \frac{\ind_{|\phi-\alpha| < M} }{ \jap{\xi}^{1 + s- }} d\phi \les M, 
	\end{align}
	for $s>-1$. Combined with Lemma \ref{frequency5}, that gives us the hypotheses of Lemma \ref{frequency1} with $\lambda=0$ and $\beta=1-$. For the second tree, we have 
    \begin{align}
    \jap{\xi}^s
| {\mul}_1(\<13>) | 
\prod_{\bul\in \TT^\infty} \jap{\xi_\bul}^{-s}
\les
\frac{\jap{\xi}^s |\xi|}{\jap{\xi_1}^s \jap{\xi_2}^s\jap{\xi_3}^s} \ind_{B}.
    \end{align}
Again, by symmetry, we can assume $|\xi_1|\geq |\xi_2|\geq |\xi_3|$ and consider the restriction to the set $B$ to reduce the analysis to the case where $|\xi_1|\geq 1$. When $|\xi_1|\not\simeq |\xi_3|$, we have $|\xi_1|\sim |\xi_1-\xi_3|\ges |\xi_2|\vee |\xi_3| \vee |\xi|$. Now, in order to use 
Lemma \ref{frequency3}, we consider 
\begin{align}\frac{\jap{\xi}^s |\xi|}{\jap{\xi_1}^s \jap{\xi_2}^s\jap{\xi_3}^s} \ind_{B} := \mathcal{M}_1\cdot\mathcal{M}_2,
\end{align}
where 
\begin{align} 
\mathcal{M}_1= \frac{\jap{\xi}^s |\xi|\jap{\xi_2}^2}{\jap{\xi_1}^s\jap{\xi_3}^s} \ind_{B}\quad\text{and}\quad \mathcal{M}_2= \frac{1}{\jap{\xi_2}^{s+2}}\ind_{B}.
\end{align}
It is clear that 
\begin{align} 
\sup_{\xi,\xi_1,\xi_3}\int \mathcal{M}_2(\xi_2) d\xi_2 \les 1,
\end{align}
for $s>-1$. For the first factor, we again perform the change of variables $\phi \mapsto \xi_1$ and note that 
$|\partial_{\xi_1}\phi|\sim |\xi_1|^4$, and we have
\begin{align}
\sup_{\alpha,\xi,\xi_2}\int_{B}\frac{\jap{\xi}^{s+} |\xi|\jap{\xi_2}^2}{\jap{\xi_1}^s\jap{\xi_3}^s} \ind_{|\phi-\alpha|<M}d\xi_1 & \les \int_B \frac{\jap{\xi_1}^{3+s+}}{\jap{\xi_1}^{4+2s}}\ind_{|\phi-\alpha|<M}d\phi\\
&\les  \int_B \frac{1}{\jap{\xi_1}^{1+s-}}\ind_{|\phi-\alpha|<M}d\phi \les M,
\end{align}
for $s>-1$. When $|\xi_1|\simeq |\xi_3|$, we have $|\xi|\sim|\xi_1|\simeq |\xi_2| \simeq |\xi_3|$ and at least one frequency, which we assume to be $\xi_2$, has the opposite sign to $\xi$. That means we are near a stationary point of $\phi(\xi,\xi_1)$, that is, $|\nabla\phi|\ll 1$ in this region, so we cannot proceed by simply making a regular change of variables. Instead, we need to use Morse's lemma (Lemma \ref{morse}) to perform a local change of variables in a neighborhood of the stationary point. First, we renormalize the variables
\begin{align}
	\phi(\xi,\xi_1)= -\xi^5 + \xi_1^5+\xi_2^5 + (\xi - \xi_1 - \xi_2)^5= \xi^5\phi(1,\frac{\xi_1}{\xi}):= \xi^5\phi(1,p_1). 
\end{align}
Since 
\begin{align}
	\partial_{p_1}\phi=5(p_1^4-p_3^4),
\end{align}
the only stationary point of $\phi$ is $p_1=\frac{1-p_2}{2}$. Calculating $\partial_{p_1}^2\phi= 20(p_1^3+p_3^3)$, we know, by the sign restriction on the frequencies, that it does not vanish at the stationary point, thus, Morse's lemma gives us a local change of variables $p_1\mapsto q_1$ such that $|q_1|\les 1$ and 
\begin{align}
	\phi(1,p_1)=\phi(1,c)+ \lambda q_1^2, \quad \lambda=\pm1.
\end{align}
That yields
\begin{align}
	\int \frac{\jap{\xi}^{s} |\xi|\jap{\xi_2}^2}{\jap{\xi_1}^s\jap{\xi_3}^s} \ind_{|\phi-\alpha|<M}d\xi_1 & \les \jap{\xi}^{-s+ 3}\int\ind_{|\phi-\alpha|<M}\xi dp_1\\
	& \les  \jap{\xi}^{-s+4}\int \ind_{|\xi^5\phi(1,p_1)-\alpha|<M}dq_1\\
	&\les \jap{\xi}^{-s-1}M^{\frac{1}{2}}\les M^{\frac{1}{2}},
\end{align}
for $s>-1$, where, in the last step, we used Lemma \ref{sublevel}. The result follows by Lemma \ref{frequency5}.

\smallskip

\noi
\textbf{Case 2:} $\ell=2$. From Lemma \ref{Nell}, we only need to consider $\TT\in \Tr_j$, $j\ge 2$, with $\TT^{0,f}=\{\star\}$. Also, from Lemma \ref{Nell}, we know that we have to consider the cases where $\star\in \TT^{0,f}_2$ and where $\star\in \TT^{0,f}_3$. Furthermore, we need to consider two subcases, depending on whether $\mathbf{p}(\star)$ is in $\TT^0_2$ or $\TT^0_3$. For all the remaining estimates in this proof, it is useful to note that, if $\bul \in \TT^0_2$, then 
\begin{align}\label{boundK2}
	|K^2_\bul\ind_{A^c}|\les \frac{1}{\jap{\xi_{\bul1}}^2},
\end{align}
and, if $\bul \in \TT^0_3$, then 
\begin{align}\label{boundK3}
	|K^3_\bul\ind_{B^c}|\les \frac{1}{\jap{\xi_{\bul1}}^4}.
\end{align}
\smallskip
\noi
\textbf{Case 2.1:} $\star,\mathbf{p}(\star)\in \TT^0_2$. In this case, we can use \eqref{boundK2} and \eqref{boundK3} to control the multiplier by 
\begin{align}
\jap{\xi}^s |\mul_2(\TT)| \prod_{\bul \in \TT^\infty} \frac{1}{\jap{\xi_\bul}^s}
&
\leq
C^j
\frac{ \ind_{A_\star} \ind_{A^c_{\mathbf{p}(\star)}} |\xi_{\star 1}|^2}{ \jap{\xi_{\star1}}^s \jap{\xi_{\star2}}^s  \jap{\xi_{s(\star)}}^{s+1} } \prod_{\bul \in \TT^{\infty}_\star } \frac{1}{\jap{\xi_{\bul}}^{s+2}}
\\
&
=: 
C^j
\mathcal{M}_1(\xi_{\star1}, \xi_{\star2}, \xi_{s(\star)})\mathcal{M}_2(\xi_{\bul\in \TT^\infty_\star}) 
,
\end{align}
 where 
 $\TT^\infty_\star : = \TT^\infty\setminus \{s(\star), \star1, \star2\}$.
For the $\mathcal{M}_2$ term, we have that
\begin{align}
    \int \mathcal{M}_2(\xi_{\bul\in \TT^\infty_\star})  d\xi_{\bul\in\TT^\infty_\star} \les
\prod_{\bul \in \TT^\infty_\star }
\int \frac{1}{ \jap{\xi_{\bul}}^{s+2} } d\xi_{\bul}   \leq C^j,
\end{align}
for $s>-1$. It remains to bound the $\mathcal{M}_1$ term
\begin{align}
\sup_{\xi, \xi_{\bul\in\TT^\infty_\star}}
\int \mathcal{M}_1(\xi_{\star1}, \xi_{\star2}, \xi_{s(\star)})\ind_{|\phi(\TT) - \alpha| < M} d\xi_{\star1} d\xi_{s(\star)}.
\end{align}
Similarly to the analysis of \textit{Case 1}, we assume that
$|\xi_{\star1} | \ge |\xi_{\star2}|$, and, from the restriction to the set $A_\star\cap A^c_{\mathbf{p}(\star)}$, we only need to worry about the case $|\xi_{\star1}|\geq 1$. In this region, we have 
\begin{align}
|\xi_{\star1}   - \xi_{\star2}| \sim |\xi_{\star1}| \sim |\xi_\star| \sim |\xi_{s(\star)}| \ges |\xi_{\star2}|. 
\end{align}
Then, we fix $\xi_{s(\star)}$ and perform the change of variables $\xi_{\star1} \mapsto \phi=\phi(\TT)$ in the first integral. Since we have $|\partial_{\xi_{\star1}} \phi |  \sim |\xi_{\star}|^4$, we get 
\begin{align}
\sup_{\xi, \xi_{\bul\in\TT^\infty_\star}}
\int \mathcal{M}_1(\xi_{\star1}, \xi_{\star2}, \xi_{s(\star)})\ind_{|\phi(\TT) - \alpha| < M} d\xi_{\star1} d\xi_{s(\star)}
&
\les
\sup_{\xi, \xi_{\bul\in\TT^\infty_\star}}
\int \frac{\ind_{A_\star} \ind_{A^c_{\mathbf{p}(\star)}} |\xi_{\star 1}|^2 }{ \jap{\xi_{s(\star)}}^{3s+1}  } \ind_{|\phi - \alpha| < M } d\xi_{\star1} d\xi_{s(\star)}\\
& \les 
\int \frac{\ind_{|\phi - \alpha| < M } }{ \jap{\xi_{s(\star)}}^{3s+3}  } d\phi d\xi_{s(\star)} \les M,
\end{align}
for $s>-\frac{2}{3}$.

\smallskip
\noi
\textbf{Case 2.2:} $\star\in \TT^0_3$ and $\mathbf{p}(\star)\in \TT^0_2$. In this case, we control the multiplier by 
\begin{align}
\jap{\xi}^s |\mul_2(\TT)| \prod_{\bul \in \TT^\infty} \frac{1}{\jap{\xi_\bul}^s}
&
\leq
C^j
\frac{ \ind_{B_\star} \ind_{A^c_{\mathbf{p}(\star)}}  }{ \jap{\xi_{\star1}}^s \jap{\xi_{\star2}}^s  \jap{\xi_{\star3}}^s \jap{\xi_{s(\star)}}^{s+1} }\cdot \prod_{\bul \in \TT^{\infty}_\star } \frac{1}{\jap{\xi_{\bul}}^{s+2}}
\\
&
=: 
C^j
\mathcal{M}_1(\xi_{\star1},\xi_{\star2},\xi_{\star3}, \xi_{s(\star)})\mathcal{M}_2(\xi_{\bul\in \TT^\infty_\star}) 
.
\end{align}
As before, we have
    \begin{align}
    \int \mathcal{M}_2(\xi_{\bul\in \TT^\infty_\star})  d\xi_{\bul\in\TT^\infty_\star} \les
\prod_{\bul \in \TT^\infty_\star }
\int \frac{1}{ \jap{\xi_{\bul}}^{s+2} } d\xi_{\bul}  \leq C^j,
\end{align}
for $s>-1$. To bound $\mathcal{M}_1$, we exploit the restrictions to the sets $B_{\star}$ and $A_{\mathbf{p}(\star)}^c$. In the region where $|\xi_{\star1}|\not \simeq |\xi_{\star3}|$, we have $|\xi_{\star1}|\ges |\xi_{\star3}|$ and $|\xi_{\star}| \sim |\xi_{s(\star)}|\les |\xi_{\star1}|$. In this way, we can bound 
\begin{align}
    \int|\xi_{\star1}|^{0+} \mathcal{M}_1(\xi_{\star1},\xi_{\star2}, \xi_{\star3}, \xi_{s(\star)})\ind_{|\phi(\TT) - \alpha| < M} d\xi_{\star1}d\xi_{\star2} d\xi_{s(\star)} & \les \int \frac{ \ind_{B_\star} \ind_{A^c_{\mathbf{p}(\star)}}|\xi_{\star1}|^{0+} \ind_{|\phi-\alpha|<M} }{ \jap{\xi_{\star1}}^s\jap{\xi_{\star2}}^s  \jap{\xi_{\star3}}^s \jap{\xi_{s(\star)}}^{s+1} } d\xi_{\star1}d\xi_{\star2} d\xi_{s(\star)}\\
& \les \int \frac{\ind_{|\phi-\alpha|<M}}{\jap{\xi_{\star1}}^{3s+4-}\jap{\xi_{s(\star)}}^{s+1}}d\phi d\xi_{\star2} d\xi_{s(\star)}\\
& \les \int \frac{\ind_{|\phi-\alpha|<M}}{\jap{\xi_{s(\star)}}^{2s+5/2-}\jap{\xi_{\star2}}^{2s+5/2-}}d\phi d\xi_{\star2} d\xi_{s(\star)}\\
& \les M,
\end{align}
for $s>-\frac{3}{4}$, where, in the second step, we perform the change of variables $\xi_{\star1}\mapsto \phi$ and note that $|\partial_{\xi_{\star1}}\phi|\sim |\xi_{\star1}|^4$. If $|\xi_{\star1}|\simeq |\xi_{\star3}|$, then we have 
\begin{align}
	|\xi_{\star1}|\simeq|\xi_{\star2}|\simeq|\xi_{\star3}|\sim|\xi_{\star}|\simeq|\xi_{s(\star)}|.
\end{align}
That means we are near a stationary point of $\phi(\xi_\star,\xi_{\star1},\xi_{\star2})$, and we must use Morse's lemma. We renormalize the variables by defining $p_\bul=\frac{\xi_\bul}{\xi_\star}$, and we have
\begin{align}
	\phi(\xi_\star,\xi_{\star1},\xi_{\star2})=\xi_\star^5\phi(1,p_{\star1},p_{\star2}).
\end{align}
Since
\begin{align}
	\nabla \phi= (5(p_{\star1}^4-p_{\star3}^4),5(p_{\star2}^4-p_{\star3}^4)),
\end{align}
the stationary points of $\phi$ are 
\begin{align}
	(k_0, k_0), 
\quad
(k_0, -k_0), 
\quad 
(-k_0,k_0), 
\quad 
\text{and}
\quad 
(\frac{k_0}{3}, \frac{k_0}{3}),
\end{align} 
with $k_0$ given by 
\begin{align}
	k_0=p-1-p_{s(\star)}-\sum_{\bul\in \TT^\infty_\star}p_\bul.
\end{align}
Lastly, $\det(D^2\phi)= 400(p_{\star1}^3p_{\star3}^3+ p_{\star1}^3p_{\star2}^3 + p_{\star2}^3p_{\star3}^3)\neq 0$ at the stationary points, thus, we have the local change of variables $(p_{\star1},p_{\star2}) \mapsto (q_{\star1}, q_{\star2})$ with
\begin{align}
\phi(1, p_{\star1},p_{\star2}) = \phi(1, c) + \lambda_1q_{\star1}^2 + \lambda_2q_{\star2}^2, \quad \lambda_1,\lambda_2\in\{\pm1\}.
\end{align}
That gives us 
\begin{align}
	\int \mathcal{M}_1\ind_{|\phi(\TT) - \alpha| < M} d\xi_{\star1}d\xi_{\star2} d\xi_{s(\star)} & \les \int \jap{\xi_{s(\star)}}^{-4s-1}\int \ind_{|\xi^5\phi(1,p_{\star1},p_{s(\star)})-\alpha|<M}\xi_\star^2dp_{\star1}dp_{\star2}d\xi_{s(\star)}\\
	&\les \int \jap{\xi_{s(\star)}}^{-4s+1}\int \ind_{|\xi_{\star}^5(\Phi(1, c) + \lambda_1q_{\star1}^2 + \lambda_2q_{s(\star)}^2)-\alpha|<M}dq_{\star1}dq_{\star2}d\xi_{s(\star)}\\
	&\les \int \jap{\xi_{s(\star)}}^{-4s-4}d\xi_{s(\star)}M^{1-}\\
	&\les M^{1-},
\end{align}
for $s>-\frac{3}{4}$, where, in the last inequality, we used Lemma \ref{sublevel}.

\smallskip
\noi
\textbf{Case 2.3:} $\star \in \TT^0_2$ and $\mathbf{p}(\star)\in \TT^0_3$. Now, we have 
\begin{align}
\jap{\xi}^s |\mul_2(\TT)| \prod_{\bul \in \TT^\infty} \frac{1}{\jap{\xi_\bul}^s}
&
\leq
C^j
\frac{ \ind_{A_\star} \ind_{B^c_{\mathbf{p}(\star)}} |\xi_{\star1}|^2  }{ \jap{\xi_{\star1}}^s  \jap{\xi_{\star2}}^s \jap{\xi_{\star}}^{2s+3} }\cdot \prod_{\bul \in \TT^{\infty}_\star } \frac{1}{\jap{\xi_{\bul}}^{s+2}}
\\
&
=: 
C^j
\mathcal{M}_1(\xi_{\star1}, \xi_{\star2}, \xi_{s_1(\star)}, \xi_{s_2(\star)})\mathcal{M}_2(\xi_{\bul\in \TT^\infty_\star}) 
.
\end{align}
As in the previous cases, we only need to bound the $\mathcal{M}_1$ integral. Performing the change of variables $\xi_{\star1}\mapsto \phi$, we get 
\begin{align}
    \int \frac{|\xi_{\star1}|^{2+}\ind_{|\phi-\alpha|<M}}{\jap{\xi_{\star1}}^{2s+2}\jap{\xi_{\star}}^{3+2s}} d\phi d\xi_{s_1(\star)}d\xi_{s_2(\star)} & \les \int \frac{\ind_{|\phi-\alpha|<M}}{\jap{\xi_{\star}}^{4s+5-}}d\phi d\xi_{s_1(\star)}d\xi_{s_2(\star)} \\
    & \les M,
\end{align}
for $s> -\frac{3}{4}$. 

\smallskip
\noi
\textbf{Case 2.4:} $\star, \mathbf{p}(\star) \in \TT^0_3$. Lastly, we bound the multiplier by 
\begin{align}
\jap{\xi}^s |\mul_2(\TT)| \prod_{\bul \in \TT^\infty} \frac{1}{\jap{\xi_\bul}^s}
&
\leq
C^j
\frac{ \ind_{B_\star} \ind_{B^c_{\mathbf{p}(\star)}} }{ \jap{\xi_{\star1}}^s \jap{\xi_{\star2}}^s  \jap{\xi_{\star3}}^s \jap{\xi_{\star}}^{2s+3} }\cdot \prod_{\bul \in \TT^{\infty}_\star } \frac{1}{\jap{\xi_{\bul}}^{s+2}}
\\
&
=: 
C^j
\mathcal{M}_1(\xi_{\star1}, \xi_{\star2}, \xi_{\star3}, \xi_{s_1(\star)}, \xi_{s_2(\star)})\mathcal{M}_2(\xi_{\bul\in \TT^\infty_\star}) 
.
\end{align}
Again, we only need to bound $\mathcal{M}_1$. When $|\xi_{\star1}|\not \simeq |\xi_{\star3}|$, we perform a change of variables to get 
\begin{align}
    \int \frac{|\xi_{\star1}|^{0+}\ind_{|\phi-\alpha|<M}}{\jap{\xi_{\star1}}^{2s}\jap{\xi_{\star2}}^s\jap{\xi_{\star}}^{3+2s}} d\xi_{\star1}d\xi_{\star2} d\xi_{s_1(\star)}d\xi_{s_2(\star)} & \les \int \frac{\ind_{|\phi-\alpha|<M}}{\jap{\xi_{\star1}}^{3s+4-}\jap{\xi_{\star}}^{2s+3}}d\phi d\xi_{\star2} d\xi_{s_1(\star)}d\xi_{s_2(\star)} \\
    & \les M,
\end{align}
for $s> -\frac{4}{5}$. When $|\xi_{\star1}|\simeq |\xi_{\star3}|$, all the frequencies are comparable. We again renormalize the variables by defining $p_\bul=\frac{\xi_\bul}{\xi_\star}$ and use Morse's lemma to obtain a change of variables $(p_{\star1},p_{\star2}) \mapsto (q_{\star1}, q_{\star2})$ with
\begin{align}
\phi(1, p_{\star1},p_{\star2}) = \phi(1, c) + \lambda_1q_{\star1}^2 + \lambda_2q_{\star2}^2, \quad \lambda_1,\lambda_2\in\{\pm1\}.
\end{align}
With this, we get
\begin{align}
	\int \mathcal{M}_1\ind_{|\phi-\alpha|<M}d\xi_{\star1}d\xi_{\star2} d\xi_{s_1(\star)}d\xi_{s_2(\star)} & \les \int \jap{\xi_{s_1(\star)}}^{-5s-6}d\xi_{s_1(\star)}d\xi_{s_2(\star)}M^{1-}\\
	& \les M^{1-},
\end{align}
for $s>-\frac{4}{5}$. Combining the results of all subcases of $\ell=2$ with Lemma \ref{frequency5}, we prove that $N_\ell$ satisfies the hypotheses of Lemma \ref{frequency3} with $\beta=1-$.

\smallskip
\noi
\textbf{Case 3:} $\ell=3$. As for the $\ell=2$ terms, we can restrict to $\TT\in \Tr_j$, $j\ge 2$,  with only one element in $\TT^{0,f}$, which we denote $\star k$. In fact, we can consider $k=1$ without loss of generality. Also, as in the $\ell=2$ estimates, we need to consider the cases where $\star 1$ is in $\TT^0_2$ or $\TT^0_3$, and the subcases where $\star$ is in $\TT^0_2$ or $\TT^0_3$. 

\smallskip
\noi
\textbf{Case 3.1:} $\star, \star 1 \in \TT^0_2$. In this case, by \eqref{boundK2} and \eqref{boundK3}, we have
\begin{align}
    \jap{\xi}^s | \mul_3 (\TT)| 
    \prod_{\bul \in \TT^\infty} \frac{1}{\jap{\xi_\bul}^s}
    &
    \leq 
    C^j
    \frac{|\xi_{\star}||\xi_{\star 1}|^2  \ind_{A_{\star 1}^c} }{ \jap{\xi_{\star11}}^{s+1} \jap{\xi_{\star12}}^{s+1} \jap{\xi_{\star 2}}^s} \prod_{\bul \in \TT^\infty_\star} \frac{1}{\jap{\xi_\bul}^{s+2}}
    \\
    &=: C^j 
    \mathcal{M}_1(\xi_{\star11}, \xi_{\star12}, \xi_{\star 2})\mathcal{M}_2(\xi_{\bul\in \TT^\infty_\star}) 
    ,
\end{align}
where $\TT_\star^\infty=\TT^\infty\setminus\{\star 2,\star11,\star12\}$. As always, we can restrict the analysis to bounding the $\mathcal{M}_1$ term, which is equivalent to bounding 
\begin{align}
\sup_{\xi, \alpha}
\int_{\xi=\xi_{11}+\xi_{12}+\xi_2} \mathcal{M}_1(\xi_{11}, \xi_{12}, \xi_{2})\ind_{|\Phi - \alpha| < M} d\xi_{11} d\xi_{2},
\end{align}
where $\Phi=-\xi^5+\xi_{11}^5+\xi_{12}^5+\xi_2^5$.

\smallskip
\noi
\textbf{Case 3.1.1:} $|\xi_{11}| \ll |\xi_2|.$ In this situation, we have $|\xi| \sim |\xi_2| \gg  |\xi_{11}| \sim |\xi_{12}| \ges |\xi_1|$. Performing the change of variables $\xi_2 \mapsto \Phi$, and noting that $|\partial_{\xi_{2}} \Phi|
\sim |\xi|^4$, we obtain
\begin{align}
\int_{\xi=\xi_{11} + \xi_{12} + \xi_2} \frac{ \ind_{A_1^c} \jap{\xi}^{1 + } |\xi_1|^2 }{ \jap{\xi_{11}}^{s+1  } \jap{\xi_{12}}^{s+1} \jap{\xi_{2}}^s }
\ind_{|\Phi - \alpha| < M}
 d\xi_2 d\xi_{11}
&
\les \int \frac{ \jap{\xi}^{  - s +  1 + } }{ \jap{\xi_{11}}^{2s+2} |\xi|^2  } \ind_{|\Phi - \alpha| < M } d\Phi d\xi_{11} 
\\
&
\les \int \frac{\ind_{|\phi - \alpha|< M }}{ \jap{\xi_{11}}^{3s+3 - } } d\Phi d\xi_{11} \les M, 
\end{align}
given that $s>-\frac{2}{3}$.

\smallskip
\noi
\textbf{Case 3.1.2:} $|\xi_{11}| \ges |\xi_2|$ and $\big| |\xi_{11}| - |\xi_2| \big| \sim |\xi_{11}|.$ For this case, we integrate with respect to $\xi_{12}$ and perform the change of variables $\xi_{11} \mapsto \Phi$, and we have 
\begin{align}
| \partial_{\xi_{11}} \Phi|
&
\sim |\xi_{11}^4 - \xi_2^4| \ges |\xi_{11}|^4,
\end{align}
which yields
\begin{align}
\int_{\xi=\xi_{11} + \xi_{12} + \xi_2} \frac{\ind_{A_1^c} 
\jap{\xi}^{ 1+} |\xi_1|^2 }{ \jap{\xi_{11}}^{s+1} \jap{\xi_{12}}^{s+1} \jap{\xi_2}^s}
\ind_{|\Phi - \alpha| < M}
d\xi_{11}  d\xi_{12}
&
\les \int \frac{\jap{\xi_{11}}^{ - s + 1 +} }{ \jap{\xi_{11}}^{2s+4}  } \ind_{|\Phi - \alpha | < M } d\Phi d\xi_{12}
\\
&
\les \int \frac{\ind_{|\phi - \alpha|< M }}{ \jap{\xi_{12}}^{3s + 3 -} } d\Phi d\xi_{12} 
\les M, 
\end{align}
for $s>-\frac{2}{3}$.

\smallskip

\noi
\textbf{Case 3.1.3:}  $\big| |\xi_{11}| - |\xi_2| \big| \ll |\xi_{11}| \sim |\xi_2|$. In this case, we have $|\xi| \sim |\xi_{11}| \sim |\xi_{12}| \sim |\xi_2|$. As before, we need to use Morse's lemma to perform a local change of variables in a neighborhood of the stationary point. First, we renormalize the variables 
\begin{align}
\Phi(\xi, \xi_{11}, \xi_2) = - \xi^5 + \xi_{11}^5 +  \xi_2^5 + (\xi - \xi_{11} - \xi_2)^5  = \xi^5 \Phi(1, \tfrac{\xi_{11}}{\xi}, \tfrac{\xi_2}{\xi}) =: \xi^5 \Phi(1, p_{11}, p_2).
\end{align}
Since 
\begin{align}
	\nabla\Phi =(5(p_{11}^4-p_{12}^4), 5(p_{2}^4-p_{12}^4) ),
\end{align}
the stationary points of $\Phi$ are
\begin{align}
(1, 1), 
\quad
(1, -1), 
\quad 
(-1,1), 
\quad 
\text{and}
\quad 
(\tfrac13, \tfrac13). 
\end{align}
The determinant of the Hessian is $\det(D^2\Phi)= 400(p_{11}^3p_{12}^3+ p_{11}^3p_{2}^3 + p_{2}^3p_{12}^3)\neq 0$ at the stationary points above, thus, Morse's lemma gives us a local change of variables $(p_{11},p_2) \mapsto (q_{11}, q_2)$ such that
\begin{align}
\Phi(1, p_{11},p_2) = \Phi(1, c) + \lambda_1q_{11}^2 + \lambda_2q_2^2, \quad \lambda_1,\lambda_2\in\{\pm1\}.
\end{align}
With this, we have
\begin{align}
\int_{\xi = \xi_{11} + \xi_{12} + \xi_2} \frac{\ind_{A_1^c}  \jap{\xi} |\xi_1|^2 \ind_{|\Phi - \alpha| < M}}{ \jap{\xi_{11}}^{s+1} \jap{\xi_{12}}^{s+1} \jap{\xi_2}^s}
d\xi_{11} d\xi_2
&\les 
\jap{\xi}^{ - 3 s + 1   } \int \ind_{|\xi^5 \Phi(1, p_{11}, p_2) - \alpha| < M} \xi^2 dp_{11} dp_2\\
&\les 
\jap{\xi}^{- 3s + 3  } \int_{|q_{11}|, |q_2| \les 1} \ind_{| \xi^5( \Phi(1,c) + \lambda_1q_{11}^2 +  \lambda_2q_2^2 )- \alpha | < M  } dq_{11} d q_2\\
&\les 
\jap{\xi}^{- 3s -2   } M^{1-} \les M^{1-}
\end{align}
for $s>-\frac{2}{3}$, where, in the last inequality, we used Lemma \ref{sublevel}.

\smallskip

\noi
\textbf{Case 3.2:} $\star1\in \TT^0_2 $ and $\star \in \TT^0_3$. In this case, we have 
\begin{align}
    \jap{\xi}^s | \mul_3 (\TT)| 
    \prod_{\bul \in \TT^\infty} \frac{1}{\jap{\xi_\bul}^s}
    &
    \leq 
    C^j
    \frac{|\xi_{\star}|  \ind_{A_{\star 1}^c} }{ \jap{\xi_{\star11}}^{s+1} \jap{\xi_{\star12}}^{s+1} \jap{\xi_{\star 2}}^s\jap{\xi_{\star3}}^s}\cdot  \prod_{\bul \in \TT^\infty_\star} \frac{1}{\jap{\xi_\bul}^{s+2}}
    \\
    &=: C^j 
    \mathcal{M}_1(\xi_{\star11}, \xi_{\star12}, \xi_{\star 2},\xi_{\star3})\mathcal{M}_2(\xi_{\bul\in \TT^\infty_\star}). 
\end{align}
As in Case 3.1, it suffices to bound $\mathcal{M}_1$. 
\begin{align}\label{int1}
\sup_{\xi, \alpha}
\int_{\xi=\xi_{11}+\xi_{12}+\xi_2+ \xi_3} \mathcal{M}_1(\xi_{11}, \xi_{12}, \xi_{2},\xi_3)\ind_{|\Phi - \alpha| < M} d\xi_{11} d\xi_{2}d\xi_3.
\end{align}
Also, there is no loss of generality in assuming $|\xi_2|\geq |\xi_3|$.
\smallskip

\noi
\textbf{Case 3.2.1:} $|\xi_{11}| \ll |\xi_2|$. In this situation, we have $|\xi_1|\les|\xi_{12}|\sim|\xi_{11}|\ll |\xi_2|$ and $|\xi|\les |\xi_2|$. Performing the change of variables $\xi_2\mapsto \Phi$, we have $|\partial_{\xi_2}\Phi |\sim |\xi_2|^4$, which yields
\begin{align}
\eqref{int1}\les\int \frac{|\xi_2|^{0+}|\xi|  \ind_{A_1^c}}{\jap{\xi_{11}}^{2s+2}\jap{\xi_2}^s\jap{\xi_{ 3}}^s} \ind_{|\Phi-\alpha |<M} d\xi_{11}d\xi_2d\xi_3 & \les \int \frac{\jap{\xi_2}^{-2s+1+}}{\jap{\xi_{11}}^{2s+2}|\xi_2|^4}\ind_{|\Phi-\alpha |<M} d\Phi d\xi_{11}d\xi_3\\
	& \les \int \frac{\ind_{|\Phi-\alpha |<M}}{\jap{\xi_{11}}^{2s+2}\jap{\xi_2}^{3+2s-}} d\Phi d\xi_{11} d\xi_3 \les M,
\end{align}
for $s>-\frac{3}{4}$.
\smallskip 

\noi
\textbf{Case 3.2.2:} $|\xi_{11}|\ges |\xi_2|$ and $\big| |\xi_{11}|-|\xi_2|\big|\sim |\xi_{11}|$. For this case, we integrate with respect to $\xi_{12}$ and perform the change of variables $\xi_{11} \mapsto \phi$, so we get $|\partial_{\xi_{11}}\Phi|\sim |\xi_{12}|^4$, and that gives us
\begin{align}
	\int \frac{|\xi_{12}|^{0+}|\xi|  \ind_{A_1^c}}{\jap{\xi_{11}}^{2s+2}\jap{\xi_2}^s\jap{\xi_{ 3}}^s} \ind_{|\Phi-\alpha |<M} d\xi_{11}d\xi_{12}d\xi_3 & \les \int \frac{\jap{\xi_{12}}^{-2s+1+}}{\jap{\xi_{12}}^{2s+6}}\ind_{|\Phi - \alpha| < M }  d\Phi d\xi_{12}d\xi_3\\
	& \les \int \frac{\ind_{|\Phi-\alpha |<M}}{\jap{\xi_{12}}^{4s+ 5-}}d\Phi d\xi_{12}d\xi_3 \les M,
\end{align}  
for $s>-\frac{3}{4}.$ 
\smallskip 

\noi
\textbf{Case 3.2.3:} $\big| |\xi_2|-|\xi_{11}|\big| \ll |\xi_{11}|\sim |\xi_2|$. In this case, we have $|\xi_{12}| \simeq |\xi_{11}|\simeq |\xi_2|\sim |\xi|\ges |\xi_3|$. As in the previous case, that means we have to use Morse's lemma, but with $\xi_3$ fixed. The frequency restriction in this case means we are near a stationary point of $\Phi(\xi,\xi_{11},\xi_2)$. As before, we renormalize the variables 
\begin{align}
	\Phi(\xi,\xi_{11},\xi_2) = -\xi^5(1-p^5_{11}-p^5_{12}-p^5_2-p^5_3)= \xi^5\Phi(1,p_{11},p_2).
\end{align}
Since $\xi_3$ is fixed, we have 
\begin{align}
	\nabla\Phi =(5(p_{11}^4-p_{12}^4), 5(p_{2}^4-p_{12}^4) ),
\end{align}
and the stationary points of $\Phi$ are 
\begin{align}
	(k_0, k_0), 
\quad
(k_0, -k_0), 
\quad 
(-k_0,k_0), 
\quad 
\text{and}
\quad 
(\frac{k_0}{3}, \frac{k_0}{3}),
\end{align} 
for $k_0= 1-p_3$. Lastly, $\det(D^2\Phi)= 400(p_{11}^3p_{12}^3+ p_{11}^3p_{2}^3 + p_{2}^3p_{12}^3)\neq 0$ at the stationary points, thus, we have the local change of variables $(p_{11},p_2) \mapsto (q_{11}, q_2)$ with
\begin{align}
\Phi(1, p_{11},p_2) = \Phi(1, c) + \lambda_1q_{11}^2 + \lambda_2q_2^2, \quad \lambda_1,\lambda_2\in\{\pm1\},
\end{align}
and that gives us
\begin{align}
	\int \frac{|\xi|  \ind_{A_1^c}}{\jap{\xi_{11}}^{2s+2}\jap{\xi_2}^s\jap{\xi_{ 3}}^s} \ind_{|\Phi-\alpha |<M} d\xi_{11}d\xi_2d\xi_3 & \les \int \jap{\xi}^{-4s-1}\int \ind_{|\Phi - \alpha|<M}\xi^2 dp_{11}dp_2 d\xi_3\\
	& \les\int \jap{\xi}^{-4s+1}\int \ind_{| \xi^5(\Phi(1, c) + \lambda_1q_{11}^2 + \lambda_2q_2^2)- \alpha|<M} dq_{11}dq_2 d\xi_3\\
&\les \int \jap{\xi_3}^{-4s-4}d\xi_3 M^{1-}\\
&\les M^{1-},
\end{align}
for $s>-\frac{3}{4}$, where, in the last step, we used Lemma \ref{sublevel}.

\smallskip

\noi
\textbf{Case 3.3:} $\star1\in \TT^0_3 $ and $\star \in \TT^0_2$. In this case, we have 
\begin{align}
    \jap{\xi}^s | \mul_3 (\TT)| 
    \prod_{\bul \in \TT^\infty} \frac{1}{\jap{\xi_\bul}^s}
    &
    \leq 
    C^j
    \frac{|\xi_{\star}||\xi_{\star1}|^2  \ind_{B_{\star 1}^c} }{ \jap{\xi_{\star11}}^{s+2} \jap{\xi_{\star12}}^{s+2}\jap{\xi_{\star13}}^s \jap{\xi_{\star 2}}^s}\cdot  \prod_{\bul \in \TT^\infty_\star} \frac{1}{\jap{\xi_\bul}^{s+2}}
    \\
    &=: C^j 
    \mathcal{M}_1(\xi_{\star11}, \xi_{\star12},\xi_{\star13}, \xi_{\star 2})\mathcal{M}_2(\xi_{\bul\in \TT^\infty_\star}). 
\end{align}

As in the previous cases, it suffices to bound $\mathcal{M}_1$.
\smallskip

\noi
\textbf{Case 3.3.1:} $|\xi_{11}| \ll |\xi_2|$. In this situation, we have $|\xi_1|\les|\xi_{13}|\sim |\xi_{12}|\sim|\xi_{11}|\ll |\xi_2|\sim |\xi|$. Performing the change of variables $\xi_2\mapsto \Phi$, we have $|\partial_{\xi_2}\Phi |\sim |\xi_2|^4$, which yields
\begin{align}
	\int \frac{|\xi_2|^{0+}|\xi||\xi_1|^2  \ind_{B_1^c}}{\jap{\xi_{11}}^{3s+4}\jap{\xi_2}^s} \ind_{|\Phi-\alpha |<M} d\xi_{11}d\xi_{13}d\xi_2 & \les \int \frac{\jap{\xi_2}^{-s+1+}}{\jap{\xi_{11}}^{3s+2}|\xi_2|^4}\ind_{|\Phi-\alpha |<M} d\Phi d\xi_{13} d\xi_2\\
	& \les \int \frac{\ind_{|\Phi-\alpha |<M}}{\jap{\xi_{11}}^{3s+2}\jap{\xi_2}^{3+s-}} d\Phi d\xi_{13} d\xi_2 \les M,
\end{align}
for $s>-\frac{3}{4}$.
\smallskip 

\noi
\textbf{Case 3.3.2:} $|\xi_{11}|\ges |\xi_2|$ and $\big| |\xi_{11}|-|\xi_2|\big|\sim |\xi_{11}|$. For this case, we integrate with respect to $\xi_{12}$ and perform the change of variables $\xi_{11} \mapsto \Phi$, so we get $|\partial_{\xi_{11}}\Phi|\sim |\xi_{12}|^4$, and that gives us
\begin{align}
	\int \frac{|\xi_{12}|^{0+}|\xi| |\xi_1|^2 \ind_{B_1^c}}{\jap{\xi_{11}}^{3s+4}\jap{\xi_2}^s} \ind_{|\Phi-\alpha |<M} d\xi_{11}d\xi_{12}d\xi_{13} & \les \int \frac{\jap{\xi_{12}}^{-s+3+}}{\jap{\xi_{12}}^{3s+8}}\ind_{|\Phi - \alpha| < M } d\Phi d\xi_{12}d\xi_{13}\\
	& \les \int \frac{\ind_{|\phi-\alpha |<M}}{\jap{\xi_{12}}^{4s+ 5-}}d\Phi d\xi_{12}d\xi_{13} \les M,
\end{align}  
for $s>-\frac{3}{4}.$ 
\smallskip 

\noi
\textbf{Case 3.3.3:} $\big| |\xi_2|-|\xi_{11}|\big| \ll |\xi_{11}|\sim |\xi_2|$. This case is very similar to Case 3.2.3, in the sense that we are near a stationary region and want to use Morse's lemma on the first variables, fixing $\xi_{13}$. We have $|\xi_{13}|\simeq|\xi_{12}| \simeq |\xi_{11}|\simeq |\xi_2|\sim |\xi|$. We renormalize the variables 
\begin{align}
	\Phi(\xi,\xi_{11},\xi_2)& = -\xi^5(1-p_{11}^5-p_{12}^5-p_{13}^5-p_2^5)= \xi^5\Phi(1,p_{11},p_2),
\end{align}
and since 
\begin{align}
	\nabla\Phi =(5(p_{11}^4-p_{12}^4), 5(p_{2}^4-p_{12}^4) ),
\end{align}
the stationary points of $\Phi$ are 
\begin{align}
	(k_0, k_0), 
\quad
(k_0, -k_0), 
\quad 
(-k_0,k_0), 
\quad 
\text{and}
\quad 
(\frac{k_0}{3}, \frac{k_0}{3}),
\end{align} 
for $k_0= 1-p_{13}$. Calculating $\det(D^2\Phi)= 400(p_{11}^3p_{12}^3+ p_{11}^3p_{2}^3 + p_{2}^3p_{12}^3)$, we know that it does not vanish at the stationary points above, thus, Morse's lemma gives us a local change of variables $(p_{11},p_2) \mapsto (q_{11}, q_2)$ such that $|q_{11}|, |q_2| \les 1$ and 
\begin{align}
\Phi(1, p_{11},p_2) = \Phi(1, c) + \lambda_1q_{11}^2 + \lambda_2q_2^2, \quad \lambda_1,\lambda_2\in\{\pm1\}.
\end{align}
That yields
\begin{align}
	\int \frac{|\xi||\xi_1|^2  \ind_{B_1^c}}{\jap{\xi_{11}}^{3s+4}\jap{\xi_2}^s} \ind_{|\Phi-\alpha |<M} d\xi_{11}d\xi_{13}d\xi_2 & \les \int \jap{\xi_{13}}^{-4s-1}\int \ind_{|\Phi - \alpha|<M}\xi^2 dp_{11}dp_2d\xi_{13}\\
	& \les\int \jap{\xi_{13}}^{-4s+1}\int \ind_{| \xi^5(\Phi(1, c) + \lambda_1q_{11}^2 + \lambda_2q_2^2)- \alpha|<M} dq_{11}dq_2d\xi_{13}\\
&\les\int  \jap{\xi_{13}}^{-4s-4}d\xi_{13}M^{1-}\\
&\les M^{1-},
\end{align}
for $s>-\frac{3}{4}$, where, in the last step, we used Lemma \ref{sublevel}.

\smallskip
\noi
\textbf{Case 3.4:} $\star, \star 1 \in \TT^0_3$. For the last case, we bound the multiplier by 
\begin{align}
    \jap{\xi}^s | \mul_3 (\TT)| 
    \prod_{\bul \in \TT^\infty} \frac{1}{\jap{\xi_\bul}^s}
    &
    \leq 
    C^j
    \frac{|\xi_{\star}|  \ind_{B_{\star 1}^c} }{ \jap{\xi_{\star11}}^{s+2} \jap{\xi_{\star12}}^{s+2} \jap{\xi_{\star 13}}^s \jap{\xi_{\star 2}}^s \jap{\xi_{\star 3}}^s }\cdot \prod_{\bul \in \TT^\infty_\star} \frac{1}{\jap{\xi_\bul}^{s+2}}
    \\
    &=: C^j 
    \mathcal{M}_1(\xi_{\star11}, \xi_{\star12},\xi_{\star 13}, \xi_{\star 2}, \xi_{\star 3})\mathcal{M}_2(\xi_{\bul\in \TT^\infty_\star}). 
\end{align}

Again, it suffices to bound $\mathcal{M}_1$.
\smallskip

\noi
\textbf{Case 3.4.1:} $|\xi_{11}| \ll |\xi_2|$. In this situation, we have $|\xi_1|\les|\xi_{13}|\sim|\xi_{12}|\sim|\xi_{11}|\ll |\xi_2|$ and $|\xi|\les |\xi_2|$. Performing the change of variables $\xi_2\mapsto \Phi$, we have $|\partial_{\xi_2}\Phi |\sim |\xi_2|^4$, which yields 
\begin{align}
	\int \frac{|\xi_2|^{0+}|\xi|  \ind_{B_1^c}}{\jap{\xi_{11}}^{3s+4}\jap{\xi_2}^{2s}} \ind_{|\Phi-\alpha |<M} d\xi_{11}d\xi_2 d\xi_3d\xi_{13} & \les \int \frac{\jap{\xi_2}^{-2s+1+}}{\jap{\xi_{11}}^{3s+4}|\xi_2|^4}\ind_{|\Phi-\alpha |<M} d\Phi d\xi_2 d\xi_3d\xi_{13} \\
	& \les \int \frac{\ind_{|\Phi-\alpha |<M}}{\jap{\xi_{11}}^{3s+4}\jap{\xi_2}^{3+2s-}} d\Phi d\xi_2 d\xi_3d\xi_{13} \les M,
\end{align}
for $s>-\frac{4}{5}$.
\smallskip 

\noi
\textbf{Case 3.4.2:} $|\xi_{11}|\ges |\xi_2|$ and $\big| |\xi_{11}|-|\xi_2|\big|\sim |\xi_{11}|$. For this case, we integrate with respect to $\xi_{12}$ and perform the change of variables $\xi_{11} \mapsto \Phi$, so we get $|\partial_{\xi_{11}}\Phi|\sim |\xi_{12}|^4$, and that gives us
\begin{align}
	\int \frac{|\xi_{12}|^{0+}|\xi| \ind_{B_1^c}}{\jap{\xi_{11}}^{3s+4}\jap{\xi_2}^{2s}} \ind_{|\Phi-\alpha |<M} d\xi_{11}d\xi_{12}d\xi_3d\xi_{13} & \les \int \frac{\jap{\xi_{12}}^{-2s+1+}}{\jap{\xi_{12}}^{3s+8}}\ind_{|\Phi - \alpha| < M } d\Phi d\xi_{12}d\xi_3d\xi_{13}\\
	& \les \int \frac{\ind_{|\Phi-\alpha |<M}}{\jap{\xi_{12}}^{5s+ 7-}}d\phi d\xi_{12}d\xi_3d\xi_{13} \les M,
\end{align}  
for $s>-\frac{4}{5}.$ 
\smallskip 

\noi
\textbf{Case 3.4.3:} $\big| |\xi_2|-|\xi_{11}|\big| \ll |\xi_{11}|\sim |\xi_2|$. As before, we will use Morse's lemma with $\xi_3$ and $\xi_{13}$ fixed. In this case, we have $|\xi_{13}|\simeq |\xi_{12}| \simeq |\xi_{11}|\simeq |\xi_2|\sim |\xi|\ges |\xi_3|$. That means we are near a stationary point of $\Phi(\xi,\xi_{11},\xi_2)$. We renormalize the variables 
\begin{align}
	\Phi(\xi,\xi_{11},\xi_2)& = -\xi^5(1-p^5_{11}-p^5_{12}- p^5_{13}-p^5_2-p^5_3)= \xi^5\Phi(1,p_{11},p_2).
\end{align}
Since 
\begin{align}
	\nabla\Phi =(5(p_{11}^4-p_{12}^4), 5(p_{2}^4-p_{12}^4) ),
\end{align}
we have that the stationary points of $\Phi$ are 
\begin{align}
	(k_0, k_0), 
\quad
(k_0, -k_0), 
\quad 
(-k_0,k_0), 
\quad 
\text{and}
\quad 
(\frac{k_0}{3}, \frac{k_0}{3}),
\end{align} 
for $k_0= 1-p_{13} - p_3$. We note that $\det(D^2\Phi)= 400(p_{11}^3p_{12}^3+ p_{11}^3p_{2}^3 + p_{2}^3p_{12}^3)\neq 0$ at the stationary points above, thus, Morse's lemma gives us a local change of variables $(p_{11},p_2) \mapsto (q_{11}, q_2)$ such that $|q_{11}|, |q_2| \les 1$ and 
\begin{align}
\Phi(1, p_{11},p_2) = \Phi(1, c) + \lambda_1q_{11}^2 + \lambda_2q_2^2, \quad \lambda_1,\lambda_2\in\{\pm1\},
\end{align}
and that gives us
\begin{align}
	\int \frac{|\xi| \ind_{B_1^c}\ind_{|\Phi-\alpha |<M}}{\jap{\xi_{11}}^{3s+4}\jap{\xi_2}^{2s}}  d\xi_{11}d\xi_2d\xi_3d\xi_{13} & \les\int \jap{\xi_{13}}^{-5s-3}\int \ind_{|\Phi - \alpha|<M}\xi^2 dp_{11}dp_2d\xi_3d\xi_{13}\\
	& \les\int \jap{\xi_{13}}^{-5s-1}\int \ind_{| \xi^5(\Phi(1, c) + \lambda_1q_{11}^2 + \lambda_2q_2^2)- \alpha|<M} dq_{11}dq_2d\xi_3d\xi_{13}\\
&\les\int \jap{\xi_{13}}^{-5s-6}d\xi_3d\xi_{13}M^{1-}\\
& \les M^{1-},
\end{align}
for $s>-\frac{4}{5}$, where, in the last step, we used Lemma \ref{sublevel}. Combining all the estimates in Case 3 with Lemma \ref{frequency5}, we have that $N_\ell$ satisfies the hypotheses of Lemma \ref{frequency3} with $\beta=1-$.

\smallskip
\noi
\textbf{Case 4:} $\ell=4$. As usual, we have to consider different cases depending on whether the nodes are in $\TT^0_2$ or $\TT^0_3$, and subcases depending on the regions in which the frequencies are localized. Also, without loss of generality, we can suppose $\{\star1, \star 2\} = \TT^{0,f}$. 
\smallskip 

\noi
\textbf{Case 4.1:} $\star, \star 1, \star 2 \in \TT^0_2$. In this case, we can bound the multiplier by 
\begin{align}
\jap{\xi}^s  |\mul_4(\TT)| 
\prod_{\bul \in \TT^\infty} \frac{1}{\jap{\xi_\bul}^s}
&\le
C^{j}
\frac{|\xi_{\star1}|^2|\xi_\star| \ind_{A^c_{\star1}} \ind_{A^c_{\star2}} }{ 
\jap{\xi_{\star11}}^{2s+2} \jap{\xi_{\star21}}^{2s+2}  } \prod_{\bul\in \TT^\infty_\star} \frac{1}{\jap{\xi_\bul}^{s+2}}, \\ &=:
C^j
\mathcal{M}_1(\xi_{\star11}, \xi_{\star12}, \xi_{\star21}, \xi_{\star22})
\mathcal{M}_2(\xi_{\bul\in\TT^\infty_\star}),
\end{align}
where $\TT^\infty_\star = \TT^\infty \setminus\{ \star11, \star12, \star21, \star22\}$. Since $\mathcal{M}_2$ is clearly bounded for $s>-1$, it remains to bound $\mathcal{M}_1$, which is equivalent to bounding
\begin{align}\label{int2}
	\sup_{\xi, \alpha} 
\int_{\xi=\xi_{11} + \xi_{12} + \xi_{21} + \xi_{22}} \mathcal{M}_1(\xi_{11}, \xi_{12}, \xi_{21}, \xi_{22}) \ind_{|\Phi-\alpha|<M}d\xi_{11}d\xi_{12}d\xi_{21},
\end{align}
where $\Phi= -\xi^5 + \xi_{11}^5 + \xi_{12}^5+ \xi_{21}^5+ \xi_{22}^5$.
\smallskip 

\noi
\textbf{Case 4.1.1:} $\big||\xi_{1 \ell_1}|-|\xi_{2\ell_2}|\big| \ges |\xi|$, for some $\ell_1,\ell_2\in\{1,2\}$. There is no loss of generality in assuming that $\ell_1 = \ell_2=1$. We integrate with respect to $\xi_{11},\xi_{12}, \xi_{22}$ and perform the change of variables $\xi_{11}\mapsto \Phi$. Since either $\xi_{11}$ and $\xi_{21}$ have the same sign or opposite signs, we have that  
\begin{align}
	|\partial_{\xi_{11}}\Phi| \ges |\xi||\xi_{11}|^3, 
\end{align}
thus 
\begin{align}
\eqref{int2}&\les  
\int
\frac{|\xi||\xi_{ 1}|^2 |\xi_{11}|^{0+}  }{\jap{\xi_{11}}^{2s+2} \jap{\xi_{21}}^{2s+2} } \ind_{| \Phi - \alpha | < M } d\xi_{11} d\xi_{12} d\xi_{22}
\\
&
\les \int \frac{1}{\jap{\xi_{12}}^{2s+3-} \jap{\xi_{22}}^{2s+2}} \ind_{| \Phi - \alpha  | < M } d\Phi d\xi_{12} d\xi_{22} 
\les M, 
\end{align}
for $s>-\frac{3}{4}$.
\smallskip 

\noi
\textbf{Case 4.1.2:} $ \big| |\xi_{1\ell_1}| - |\xi_{2\ell_2}| \big|\ll |\xi| $ for all $\ell_1,\ell_2=1,2$. First, we note that, in this case, 
\begin{align}
	|\xi_{11}|\simeq|\xi_{12}|\simeq |\xi_{21}|\simeq |\xi_{22}|,
\end{align}
hence, we are near the stationary points of $\Phi$. Note also that we cannot have two pairs of frequencies with opposite signs. For example, if $\xi_{11},\xi_{21}>0> \xi_{12},\xi_{22}$, then, by the restriction of this subcase, we have 
\begin{align}
	|\xi|= |\xi_{11}+\xi_{12}+\xi_{21}+\xi_{22}|\leq  |\xi_{11}+\xi_{22}|+|\xi_{12}+\xi_{21}|\ll |\xi|,
\end{align}
which is a contradiction. That gives us 
\begin{align}
	|\xi|\sim |\xi_{11}| \sim |\xi_{12}| \sim |\xi_{21}| \sim |\xi_{22}|.
\end{align}
As before, we want to use Morse's lemma, so we renormalize the frequencies to get 
\begin{align}
	\Phi(\xi,\xi_{11},\xi_{12})&= -\xi^5(1-p^5_{11}-p^5_{12}- p^5_{21}-p^5_{22})= \xi^5\Phi(1,p_{11},p_{12}).
\end{align}
Similarly to the $\ell=3$ terms, the stationary points of $\Phi$ are \begin{align}
	(k_0, k_0), 
\quad
(k_0, -k_0), 
\quad 
(-k_0,k_0), 
\quad 
\text{and}
\quad 
(\frac{k_0}{3}, \frac{k_0}{3}),
\end{align} 
for $k_0= 1-p_{21}$, and the determinant of the Hessian is nonzero at those points, hence, by Morse's lemma, there exists a local change of variables $(p_{11},p_{12})\mapsto (q_{11},q_{12})$ such that 
\begin{align}
	\Phi(1, p_{11},p_{12}) = \Phi(1, c) + \lambda_1q_{11}^2 + \lambda_2q_{12}^2, \quad \lambda_1,\lambda_2\in\{\pm1\},
\end{align} 
which gives us 
\begin{align}
	\eqref{int2}&\les  
\int
\frac{\jap{\xi}\jap{\xi_{ 1}}^2  }{\jap{\xi_{11}}^{2s+2} \jap{\xi_{21}}^{2s+2} } \ind_{| \Phi - \alpha | < M } d\xi_{11} d\xi_{12} d\xi_{21}
\\
& \les \int \frac{1}{\jap{\xi_{21}}^{4s +1}}\left(\int \ind_{|\Phi-\alpha|<M}\xi^2 dp_{11}dp_{12}  \right) d\xi_{21}\\
& \les \int \frac{1}{\jap{\xi_{21}}^{4s -1}}\left(\int \ind_{|\xi^5(\Phi(1, c) + \lambda_1q_{11}^2 + \lambda_2q_{12}^2)-\alpha|<M} dq_{11}dq_{12}  \right) d\xi_{21}\\
&\les \int \frac{1}{\jap{\xi_{21}}^{4s+4}}d\xi_{21}M^{1-}\les M^{1-},
\end{align}
for $s>-\frac{3}{4}$. 
\begin{remark}\label{analogous}
	The next cases that we would need to consider are the cases where $\star\in \TT^0_2$ and one or both of the nodes $\star1$ and $\star2$ are in $\TT^0_3$. Since the multiplier restricts us to the sets $B_{\star1}^c\cap A_{\star2}^c$, $A_{\star1}^c\cap B_{\star2}^c$ and $B_{\star1}^c\cap B_{\star2}^c$, in each case, those cases become completely analogous to Case 4.1. We omit the details.
\end{remark}

\noi
\textbf{Case 4.2:} $\star 1, \star 2 \in \TT^0_2$ and $\star  \in \TT^0_3$. In this case, we bound the multiplier by
\begin{align}\label{mul1}
\jap{\xi}^s  |\mul_4(\TT)| 
\prod_{\bul \in \TT^\infty} \frac{1}{\jap{\xi_\bul}^s}
&\le
C^{j}
\frac{|\xi_\star| \ind_{A^c_{\star1}} \ind_{A^c_{\star2}} }{ 
\jap{\xi_{\star11}}^{2s+2} \jap{\xi_{\star21}}^{2s+2} \jap{\xi_{\star 3}}^s } \prod_{\bul\in \TT^\infty_\star} \frac{1}{\jap{\xi_\bul}^{s+2}},
\end{align}
and we have either $|\xi_{21}|\leq |\xi_{11}|$ or $|\xi_{11}|\leq |\xi_{21}|$. Assume, without loss of generality, that we are in the first case. Then, we have 
\begin{align}
	\eqref{mul1}& \les C^{j}
\frac{|\xi_\star| \ind_{A^c_{\star1}}  \jap{\xi_{\star 21}}^2 }{ 
\jap{\xi_{\star11}}^{2s+2} \jap{\xi_{\star 3}}^s }\cdot\frac{\ind_{A^c_{\star2}}}{\jap{\xi_{\star21}}^{2s+4} } \prod_{\bul\in \TT^\infty_\star} \frac{1}{\jap{\xi_\bul}^{s+2}}\\
& := \mathcal{M}_1(\xi_{\star 11},\xi_{\star 12},\xi_{\star 3})\cdot\mathcal{M}_2(\xi_{\star 21},\xi_{\star 22}, \xi_{\bul \in \TT^\infty_\star}).
\end{align} 
The $\mathcal{M}_2$ term is clearly bounded, and $\mathcal{M}_1$ is of the same form as the term in Case 3.1 in the $\ell=3$ estimates, so we know we can bound $\mathcal{M}_1$ for $s>-\frac{2}{3}$.
\begin{remark}
	Again, we would have to consider the cases where one or both of the nodes $\star1$ and $\star2$ are in $\TT^0_3$, but those cases are analogous for the same reason given in Remark \ref{analogous}.
\end{remark}

Combining all the estimates in Case 4 with Lemma \ref{frequency5}, we have that $N_\ell$ satisfies the hypotheses of Lemma \ref{frequency3} with $\beta=1-$.

\smallskip
\noi
\textbf{Case 5:} $\ell=5$. This case concerns the trees that have $\star \in \TT^0_3$ and $\TT^{0,f}=\{\star 1, \star 2,\star 3\}$.
\smallskip

\noi
\textbf{Case 5.1:} $\star1,\star2,\star3\in \TT^0_2$. In this case, we bound the multiplier by 
 \begin{align}
\jap{\xi}^s  |\mul_5(\TT)| 
\prod_{\bul \in \TT^\infty} \frac{1}{\jap{\xi_\bul}^s}
&\le
C^{j}
\frac{|\xi_\star| \ind_{A^c_{\star1}} \ind_{A^c_{\star2}} \ind_{A^c_{\star3}}}{ 
\jap{\xi_{\star11}}^{2s+2} \jap{\xi_{\star21}}^{2s+2} \jap{\xi_{\star 31}}^{2s+2} } \prod_{\bul\in \TT^\infty_\star} \frac{1}{\jap{\xi_\bul}^{s+2}}\\ &=:
C^j
\mathcal{M}_1(\xi_{\star11}, \xi_{\star12}, \xi_{\star21}, \xi_{\star22}, \xi_{\star31}, \xi_{\star32})
\mathcal{M}_2(\xi_{\bul\in\TT^\infty_\star}).
\end{align}
As in the previous cases, it is only necessary to bound $\mathcal{M}_1$.
\smallskip

\noi
\textbf{Case 5.1.1:} $\big||\xi_{\ell_1 \ell_2}|-|\xi_{k_1 k_2}|\big| \ges |\xi|$, for some $\ell_1,\ell_2,k_1,k_2\in\{1,2,3\}$ with $\ell_1\neq k_1$. We can assume that $\ell_1=\ell_2=k_2=1$ and $k_1=2$ without loss of generality. Just as in Case 4.1.1 of the $\ell=4$ estimates, we integrate with respect to $\xi_{11},\xi_{12}, \xi_{22}, \xi_{31},\xi_{32}$ and perform the change of variables $\xi_{11}\mapsto \Phi$. Since either $\xi_{11}$ and $\xi_{21}$ have the same sign or opposite signs, it holds that  
\begin{align}
	|\partial_{\xi_{11}}\Phi| \ges |\xi||\xi_{11}|^3, 
\end{align}
thus 
\begin{align}
\int \mathcal{M}_1\ind_{|\Phi-\alpha|<M}d\vec \xi &\les  
\int
\frac{|\xi| \jap{\xi_{11}}^{0+}  }{\jap{\xi_{11}}^{2s+2} \jap{\xi_{22}}^{2s+2} \jap{\xi_{31}}^{2s+2} } \ind_{| \Phi - \alpha | < M } d\xi_{11} d\xi_{12} d\xi_{22}d\xi_{31}d\xi_{32}
\\
&
\les \int \frac{1}{\jap{\xi_{12}}^{2s+5-} \jap{\xi_{22}}^{2s+2} \jap{\xi_{31}}^{2s+2}} \ind_{| \Phi - \alpha  | < M } d\Phi d\xi_{12} d\xi_{22} d\xi_{31} d\xi_{32}
\les M, 
\end{align}
for $s>-\frac{5}{6}$.
\smallskip 

\noi
\textbf{Case 5.1.2:} $ \big| |\xi_{\ell_1\ell_2}| - |\xi_{k_1k_2}| \big|\ll |\xi| $ for all $\ell_1,k_1=1,2,3$ and $\ell_2,k_2=1,2$. First, we note that, in this case, 
\begin{align}
	|\xi_{11}|\simeq|\xi_{12}|\simeq |\xi_{21}|\simeq |\xi_{22}|\simeq |\xi_{31}|\simeq |\xi_{32}|,
\end{align}
hence, we are near the stationary points of $\Phi$. Note also that we cannot have three pairs of frequencies with opposite signs. For example, if $\xi_{11},\xi_{21},\xi_{31}>0> \xi_{12},\xi_{22},\xi_{32}$, then, by the restriction of this subcase, we have 
\begin{align}
	|\xi|= |\xi_{11}+\xi_{12}+\xi_{21}+\xi_{22}+\xi_{31}+\xi_{32}|\leq  |\xi_{11}+\xi_{22}|+|\xi_{12}+\xi_{21}|+|\xi_{31}+\xi_{32}|\ll |\xi|,
\end{align}
which is a contradiction. That gives us 
\begin{align}
	|\xi|\sim |\xi_{11}| \sim |\xi_{12}| \sim |\xi_{21}| \sim |\xi_{22}|\sim |\xi_{31}|\sim|\xi_{32}|.
\end{align}
As before, we want to use Morse's lemma, so we renormalize the frequencies to get 
\begin{align}
	\Phi(\xi,\xi_{11},\xi_{12})& = -\xi^5(1-p^5_{11}-p^5_{12}- p^5_{21}-p^5_{22} -p^5_{31}-p^5_{32})= \xi^5\Phi(1,p_{11},p_{12}).
\end{align}
We have that the stationary points of $\Phi$ are \begin{align}
	(k_0, k_0), 
\quad
(k_0, -k_0), 
\quad 
(-k_0,k_0), 
\quad 
\text{and}
\quad 
(\frac{k_0}{3}, \frac{k_0}{3}),
\end{align} 
for $k_0= 1-p_{21}-p_{31}-p_{32}$, and the determinant of the Hessian is nonzero at those points, hence, by Morse's lemma, there exists a local change of variables $(p_{11},p_{12})\mapsto (q_{11},q_{12})$ such that 
\begin{align}
	\Phi(1, p_{11},p_{12}) = \Phi(1, c) + \lambda_1q_{11}^2 + \lambda_2q_{12}^2, \quad \lambda_1,\lambda_2\in\{\pm1\},
\end{align} 
which gives us 
\begin{align}
	\int \mathcal{M}_1\ind_{|\Phi-\alpha|<M}d\vec \xi&\les  
\int
\frac{\jap{\xi}  }{\jap{\xi_{11}}^{2s+2} \jap{\xi_{21}}^{2s+2} \jap{\xi_{31}}^{2s+2}} \ind_{| \Phi - \alpha | < M } d\xi_{11} d\xi_{12} d\xi_{21} d\xi_{31} d\xi_{32}
\\
& \les \int \frac{1}{\jap{\xi_{21}}^{4s +3} \jap{\xi_{31}}^{2s+2}}\int \ind_{|\Phi-\alpha|<M}\xi^2 dp_{11}dp_{12}   d\xi_{21}d\xi_{31}d\xi_{32}\\
& \les \int \frac{1}{\jap{\xi_{21}}^{4s +1} \jap{\xi_{31}}^{2s+2}}\int \ind_{|\xi^5(\Phi(1, c) + \lambda_1q_{11}^2 + \lambda_2q_{12}^2)-\alpha|<M} dq_{11}dq_{12}  d\xi_{21}d\xi_{31}d\xi_{32}\\
&\les \int \frac{1}{\jap{\xi_{21}}^{4s+6} \jap{\xi_{31}}^{2s+2}}d\xi_{21} d\xi_{31}d\xi_{32}M^{1-}\les M^{1-},
\end{align}
for $s>-\frac{5}{6}$. The case where any nonempty subset of $\{\star1,\star2,\star3\}$ is contained in $\TT^0_3$ can be treated in an analogous way and will not give worse regularity restrictions than the case above, so we omit the calculations. That concludes the estimates for $\ell=5$ and, combined with Lemma \ref{frequency5}, the proof of Proposition \ref{propInftyEst}.
\end{proof}

We proceed to prove the frequency-restricted estimates for the case $4<p<\infty$ in the following proposition.

\begin{proposition}[$L^p$-estimates]\label{propLpEst}
Let $4<p<\infty$, $j \in\N$, $\TT \in \Tr_j$, with $|\TT^\infty|=m\in [j+1,2j+1]$ and $N_\ell(\TT;\cdot)$, $\ell=1,\dots,5$.
	Then there exists $b=\frac{1}{p'}+$ such that
	\begin{align}\label{LpEst}
		\left\|\int_0^t e^{(t-t')\dx^5} N_\ell(\TT; z_1,\dots, z_{m})(t') dt'  \right\|_{X^{s,b}_{p}(0,T)}  \les T^{0+} C^j\prod_{k=1}^{m}\|z_k\|_{X^{s,b}_{p} (0,T)},
	\end{align}
    for 
	\begin{align}
		s>\max\left\{-\frac{2}{3}+\frac{1}{p},-1+ \frac{4}{p}\right\},
	\end{align}
	and for some constant $C>0$ independent of $j$ and $\TT$.
\end{proposition}
\begin{proof}
	We recall that it is sufficient to prove that the nonlinearities $N_{\ell}$ satisfy the assumptions of Lemmas \ref{frequency2} and \ref{frequency4} to get the result of the proposition. We divide the cases in a manner similar to Proposition \ref{propInftyEst}, and the calculations will closely follow the ones in Proposition \ref{propInftyEst}. For this reason, we present only the cases that will cause the worst restrictions on regularity. The other cases follow more easily. Again, for simplicity, we assume $s<0$.\\
\smallskip
\textbf{Case 1:} $\ell=1$. From Lemma \ref{Nell}, the only trees we must consider are $\TT=\<12>$ and $\TT=\<13>$. Then, for $\TT=\<12>$, we have 
\begin{align}
\jap{\xi}^{p's}
| {\mul}_1(\<12>) |^{p'} 
\prod_{\bul\in \TT^\infty} \jap{\xi_\bul}^{-p's}
\les 
\left(\frac{\jap{\xi}^s |\xi||\xi_1|(|\xi_1|+|\xi_2|)}{\jap{\xi_1}^s \jap{\xi_2}^s} \ind_{A}\right)^{p'}.
\end{align}
By symmetry, we assume that $|\xi_1| \ge |\xi_2|$. The restriction to the set $A$ gives us that either $|\xi_1| \leq 1$ or $\xi_1\geq 1$ and $|\xi| \sim |\xi_1| \sim | \xi_1 - \xi_2 | \ges |\xi_2|$. 
In the first case, the multiplier is bounded and we are integrating over a bounded domain, hence, 
\begin{align}
\int_{\xi=\xi_1+\xi_2}\frac{ \jap{\xi}^{p's } }{\jap{\xi_1}^{p's} \jap{\xi_2}^{p's} } |\mul_{1} (\TT)|^{p'} \ind_{|\phi(\TT) - \alpha| < M }d\xi_1 \les 1.
\end{align}
In the second case, we perform the change of variables $\xi_1\mapsto \phi$. By the restriction to the set $A$, we know that 
\begin{align}
	|\partial_{\xi_1}\phi|\sim |\xi_1|^4,
\end{align}
hence, we get 
\begin{align}
\int_{\xi=\xi_1+\xi_2}\frac{ \jap{\xi}^{p's}|\xi_1|^{0+} }{\jap{\xi_1}^{p's} \jap{\xi_2}^{p's} } |\mul_{1} (\TT)|^{p'} \ind_{|\phi(\TT) - \alpha| < M }d\xi_1 & \les \int \frac{\jap{\xi}^{p'(s+1)}|\xi_1|^{2p'+}}{\jap{\xi_1}^{p's}\jap{\xi_2}^{p's}}\ind_{|\phi-\alpha|<M}d\xi_1\\
 & \les \int \frac{\ind_{|\phi-\alpha|<M}}{\jap{\xi_1}^{p'(s-3)+4-}}d\phi\\
	& \les M,
\end{align}
for $s>-1+\frac{4}{p}$. Now, for $\TT=\<13>$, we have 
\begin{align}
\jap{\xi}^{p's}
| {\mul}_1(\<13>) |^{p'} 
\prod_{\bul\in \TT^\infty} \jap{\xi_\bul}^{-p's}
\les 
\left(\frac{\jap{\xi}^s |\xi|}{\jap{\xi_1}^s \jap{\xi_2}^s\jap{\xi_3}^s} \ind_{B}\right)^{p'}.
\end{align}
Again, we can assume $|\xi_1|\geq|\xi_2|\geq|\xi_3|$ and must only consider the case $|\xi_1|\geq 1$. When $|\xi_1|\not \simeq |\xi_3|$, we perform the change of variables $\xi_1\mapsto \phi$ and obtain
\begin{align}
	|\partial_{\xi_1}\phi|\sim |\xi_1|^4,
\end{align} 
hence, we get
\begin{align}
\int_{\xi=\xi_1+\xi_2+\xi_3}\frac{|\xi|^{0+} \jap{\xi}^{p's } }{\jap{\xi_1}^{p's} \jap{\xi_2}^{p's}\jap{\xi_3}^{p's} } |\mul_{1} (\TT)|^{p'} \ind_{|\phi(\TT) - \alpha| < M }d\xi_1d\xi_2 & \les \int \frac{\jap{\xi}^{p'(s+1)+}}{\jap{\xi_1}^{p's} \jap{\xi_2}^{p's}\jap{\xi_3}^{p's}}\ind_{|\phi-\alpha|<M}d\xi_1d\xi_2\\
 & \les \int \frac{\ind_{|\phi-\alpha|<M}}{\jap{\xi_2}^{p'(2s-1)+4-}}d\phi d\xi_2 \\
	& \les M,
\end{align}
for $s>-1+\frac{3}{2p}$. When $|\xi_1|\simeq |\xi_3|$, all the frequencies are comparable, so we are near a stationary point of $\phi$. Renormalizing the frequencies, we have
\begin{align}
	\phi(\xi,\xi_1,\xi_2)=-\xi^5(1-p_1^5-p_2^5-p_3^5)=\xi^5\phi(1,p_1,p_2).
\end{align} 
Morse's lemma allows us to perform a local change of variables $(p_1,p_2)\mapsto (q_1,q_2)$ with $|q_1|,|q_2|\les 1$ and 
\begin{align}
	\phi(1,p_1,p_2)= \phi(1,c) + \lambda_1q_1^2 + \lambda_2q_2^2.
\end{align}
This yields
\begin{align}
\int_{\xi=\xi_1+\xi_2+\xi_3}\frac{ \jap{\xi}^{p's } }{\jap{\xi_1}^{p's} \jap{\xi_2}^{p's}\jap{\xi_3}^{p's} } |\mul_{1} (\TT)|^{p'} \ind_{|\phi(\TT) - \alpha| < M }d\xi_1d\xi_2 & \les \jap{\xi}^{-p'(2s-1)+2}\int \ind_{|\phi -\alpha|<M}dp_1dp_2\\
& \les \jap{\xi}^{-p'(2s-1)-3}M^{1-}\\
& \les M^{1-},
\end{align}
for $s>-1+\frac{3}{2p}$, where, in the last inequality, we used Lemma \ref{sublevel}. These estimates, together with Lemma \ref{frequency5}, allow us to use Lemmas \ref{frequency2} and \ref{frequency4} with $\beta=1-$, which gives us \eqref{LpEst} for the $\ell=1$ nonlinearities.

\smallskip
\noi
\textbf{Case 2:} $\ell=2$. From Lemma \ref{Nell}, we consider only the trees with $\TT^{0,f}=\{\star\}$.

\smallskip
\noi
\textbf{Case 2.1:} $\star, \mathbf{p}(\star)\in \TT^0_2$. We control the multiplier by 
\begin{align}
\jap{\xi}^{p's} |\mul_2(\TT)|^{p'} \prod_{\bul \in \TT^\infty} \frac{1}{\jap{\xi_\bul}^{p's}}
&
\leq
C^j
\bigg(\frac{ \ind_{A_\star} \ind_{A^c_{\mathbf{p}(\star)}} |\xi_{\star 1}|^2}{ \jap{\xi_{\star1}}^s \jap{\xi_{\star2}}^s  \jap{\xi_{s(\star)}}^{s+1} }\bigg)^{p'} \bigg(\prod_{\bul \in \TT^{\infty}_\star } \frac{1}{\jap{\xi_{\bul}}^{s+2}}\bigg)^{p'}
\\
&
=: 
C^j
\mathcal{M}_1(\xi_{\star1}, \xi_{\star2}, \xi_{s(\star)})\mathcal{M}_2(\xi_{\bul\in \TT^\infty_\star}) .
\end{align}
Since $p>4$, we have 
\begin{align}
    \int \mathcal{M}_2(\xi_{\bul\in \TT^\infty_\star})  d\xi_{\bul\in\TT^\infty_\star} \les C^j,
\end{align}
for $s>-1$. For the $\mathcal{M}_1$ term, we assume $|\xi_{\star1}|\geq |\xi_{\star2}|$ and, from the restriction to the set $A_\star\cap A_{\mathbf{p}(\star)}^c$, we only consider the case $|\xi_{\star1}|\geq 1$, and we have $|\xi_{\star1}|\sim|\xi_\star|\sim |\xi_{s(\star)}|\ges |\xi_{\star2}|$. We perform a change of variables $\xi_{\star1}\mapsto \phi = \phi(\TT)$ and, since $|\partial_{\xi_{\star1}}\phi|\ges |\xi_{\star1}|^4$, it holds that 
\begin{align}
\int|\xi_{\star 1}|^{0+} \mathcal{M}_1(\xi_{\star1}, \xi_{\star2}, \xi_{s(\star)})\ind_{|\phi(\TT) - \alpha| < M} d\xi_{\star1} d\xi_{s(\star)}
&
\les
\int \frac{\ind_{A_\star} \ind_{A^c_{\mathbf{p}(\star)}} |\xi_{\star 1}|^{2p'+} }{ \jap{\xi_{s(\star)}}^{p'(3s+1)}  } \ind_{|\phi - \alpha| < M } d\xi_{\star1} d\xi_{s(\star)}\\
& \les 
\int \frac{\ind_{|\phi - \alpha| < M } }{ \jap{\xi_{s(\star)}}^{p'(3s-1)+ 4-}  } d\phi d\xi_{s(\star)} \les M,
\end{align}
for $s>-\frac{2}{3}+\frac{1}{p}$. The cases where one or both of the nodes $\star$ and $\mathbf{p}(\star)$ are in $\TT^0_3$ are analogous to Case 2 in Proposition \ref{propInftyEst}. Combining these estimates with Lemma \ref{frequency5}, we have that the nonlinearities $N_\ell$, with $\ell=2$, satisfy the assumptions of Lemma \ref{frequency4} with $\beta=1-$.

\smallskip
\noi
\textbf{Case 3:} $\ell=3$. From Lemma \ref{Nell}, we consider only the trees with one element in $\TT^{0,f}$, which we denote, without loss of generality, $\star1$. 

\smallskip
\noi
\textbf{Case 3.1:} $\star, \star1\in \TT^0_2$. In this case, we can bound the multiplier by
\begin{align}
    \jap{\xi}^{p's} | \mul_3 (\TT)|^{p'} 
    \prod_{\bul \in \TT^\infty} \frac{1}{\jap{\xi_\bul}^{p's}}
    &
    \leq 
    C^j
    \bigg(\frac{|\xi_{\star}||\xi_{\star 1}|^2  \ind_{A_{\star 1}^c} }{ \jap{\xi_{\star11}}^{s+1} \jap{\xi_{\star12}}^{s+1} \jap{\xi_{\star 2}}^s}\bigg)^{p'} \bigg(\prod_{\bul \in \TT^\infty_\star} \frac{1}{\jap{\xi_\bul}^{s+2}}\bigg)^{p'}
    \\
    &=: C^j 
    \mathcal{M}_1(\xi_{\star11}, \xi_{\star12}, \xi_{\star 2})\mathcal{M}_2(\xi_{\bul\in \TT^\infty_\star}).
\end{align}
As before, we only need to estimate the $\mathcal{M}_1$ term, which is equivalent to bounding
\begin{align}
\sup_{\xi, \alpha}
\int_{\xi=\xi_{11}+\xi_{12}+\xi_2} \mathcal{M}_1(\xi_{11}, \xi_{12}, \xi_{2})\ind_{|\Phi - \alpha| < M} d\xi_{11} d\xi_{2},
\end{align}
where $\Phi=-\xi^5+\xi_{11}^5+\xi_{12}^5+\xi_2^5$.

\smallskip
\noi
\textbf{Case 3.1.1:} $|\xi_{11}|\ll |\xi_2|$. In this region, we have $|\xi| \sim |\xi_2| \gg  |\xi_{11}| \sim |\xi_{12}| \ges |\xi_1|$. Performing the change of variables $\xi_2 \mapsto \Phi$, we get $|\partial_{\xi_{2}} \Phi|
\sim |\xi|^4$, so
\begin{align}
\int_{\xi=\xi_{11} + \xi_{12} + \xi_2} \frac{ \ind_{A_1^c} \jap{\xi}^{p' + } |\xi_1|^{2p'} }{ \jap{\xi_{11}}^{p'(s+1)  } \jap{\xi_{12}}^{p'(s+1)} \jap{\xi_{2}}^{p's} }
\ind_{|\Phi - \alpha| < M}
 d\xi_2 d\xi_{11}
&
\les \int \frac{ \jap{\xi}^{ p'( - s +  1) + } }{ \jap{\xi_{11}}^{2p's+2} |\xi|^2  } \ind_{|\Phi - \alpha| < M } d\Phi d\xi_{11} 
\\
&
\les \int \frac{\ind_{|\Phi - \alpha|< M }}{ \jap{\xi_{11}}^{p'(3s-1)+4 - } } d\Phi d\xi_{11} \les M, 
\end{align}
given that $s>-\frac{2}{3}+\frac{1}{p}$.

\smallskip
\noi
\textbf{Case 3.1.2:} $|\xi_{11}| \ges |\xi_2|$ and $\big| |\xi_{11}| - |\xi_2| \big| \sim |\xi_{11}|.$ Now, we integrate with respect to $\xi_{12}$ and perform the change of variables $\xi_{11} \mapsto \Phi$, and we have 
\begin{align}
| \partial_{\xi_{11}} \Phi|
&
\sim |\xi_{11}^4 - \xi_2^4| \ges |\xi_{11}|^4,
\end{align}
which yields
\begin{align}
\int_{\xi=\xi_{11} + \xi_{12} + \xi_2} \frac{\ind_{A_1^c} 
\jap{\xi}^{ p'+} |\xi_1|^{2p'} }{ \jap{\xi_{11}}^{p'(s+1)} \jap{\xi_{12}}^{p'(s+1)} \jap{\xi_2}^{p' s}}
\ind_{|\Phi - \alpha| < M}
d\xi_{11}  d\xi_{12}
&
\les \int \frac{\ind_{|\Phi - \alpha|< M }}{ \jap{\xi_{12}}^{p'(3s - 1)+4-} } d\Phi d\xi_{12} 
\les M, 
\end{align}
for $s>-\frac{2}{3}+\frac{1}{p}$. 

\smallskip
\noi
\textbf{Case 3.1.3:} $\big||\xi_{11}|-|\xi_2|\big|\ll |\xi_{11}|\sim|\xi_2|$. In this regime, all the frequencies are comparable, so we are near a stationary region of $\Phi$, and we need to use Morse's lemma. We renormalize the variables 
\begin{align}
\Phi(\xi, \xi_{11}, \xi_2) = - \xi^5 + \xi_{11}^5 +  \xi_2^5 + (\xi - \xi_{11} - \xi_2)^5  = \xi^5 \Phi(1, \tfrac{\xi_{11}}{\xi}, \tfrac{\xi_2}{\xi}) =: \xi^5 \Phi(1, p_{11}, p_2).
\end{align}
Since 
\begin{align}
	\nabla\Phi =(5(p_{11}^4-p_{12}^4), 5(p_{2}^4-p_{12}^4) ),
\end{align}
the stationary points of $\Phi$ are
\begin{align}
(1, 1), 
\quad
(1, -1), 
\quad 
(-1,1), 
\quad 
\text{and}
\quad 
(\tfrac13, \tfrac13). 
\end{align}
We then calculate the determinant of the Hessian $\det(D^2\Phi)=400(p_{11}^3p_{12}^3+ p_{11}^3p_{2}^3 + p_{2}^3p_{12}^3)$, which is nonzero at the stationary points. Then, by Morse's lemma, there exists a local change of variables $(p_{11},p_2) \mapsto (q_{11}, q_2)$ such that $|q_{11}|, |q_2| \les 1$ and 
\begin{align}
\Phi(1, p_{11},p_2) = \Phi(1, c) + \lambda_1q_{11}^2 + \lambda_2q_2^2, \quad \lambda_1,\lambda_2\in\{\pm1\}.
\end{align}
That gives us
\begin{align}
\int_{\xi = \xi_{11} + \xi_{12} + \xi_2} \frac{\ind_{A_1^c}  \jap{\xi}^{p'} |\xi_1|^{2p'} \ind_{|\Phi - \alpha| < M}}{ \jap{\xi_{11}}^{2p'(s+1)} \jap{\xi_2}^{p's}}
d\xi_{11} d\xi_2
&\les 
\jap{\xi}^{ p'(- 3 s + 1)   } \int \ind_{|\xi^5 \Phi(1, p_{11}, p_2) - \alpha| < M} \xi^2 dp_{11} dp_2\\
&\les 
\jap{\xi}^{p'(- 3s + 1) + 2  } \int_{|q_{11}|, |q_2| \les 1} \ind_{| \xi^5( \Phi(1,c) + \lambda_1q_{11}^2 +  \lambda_2q_2^2 )- \alpha | < M  } dq_{11} d q_2\\
&\les 
\jap{\xi}^{p'(- 3s +1) -3   } M^{1-} \les M^{1-}
\end{align}
for $s>-\frac{2}{3}+\frac{1}{p}$, where, in the last inequality, we used Lemma \ref{sublevel}. Again, we do not need to consider the cases where $\star$ and $\star1$ may be in $\TT^0_3$, since the estimates are analogous to Case 3 in Proposition \ref{propInftyEst}, and Case 3.1 above is the term that causes the worst restriction on the regularity. Combining all the estimates in Case 3 with Lemma \ref{frequency5}, we get that $N_\ell$, with $\ell=3$, satisfy the hypotheses of Lemma \ref{frequency4} with $\beta=1-$.

\smallskip
\noi
\textbf{Case 4:} $\ell=4$. By Lemma \ref{Nell}, we only consider trees such that $\TT^{0,f}=\{\star1,\star2\}$. For this case, specifically, we write the proof of the cases $\star \in \TT^0_2$ and $\star \in \TT^0_3$, since their analyses are very distinct.

\smallskip
\noi
\textbf{Case 4.1:} $\star,\star1,\star2 \in \TT^0_2$. We bound the multiplier by 
\begin{align}
\jap{\xi}^{p's}  |\mul_4(\TT)|^{p'} 
\prod_{\bul \in \TT^\infty} \frac{1}{\jap{\xi_\bul}^{p's}}
&\leq
C^j
\bigg(\frac{|\xi_{\star1}|^2|\xi_\star| \ind_{A^c_{\star1}} \ind_{A^c_{\star2}} }{ 
\jap{\xi_{\star11}}^{2s+2} \jap{\xi_{\star21}}^{2s+2}  }\bigg)^{p'} \bigg(\prod_{\bul\in \TT^\infty_\star} \frac{1}{\jap{\xi_\bul}^{s+2}}\bigg)^{p'} \\ &=:
C^j
\mathcal{M}_1(\xi_{\star11}, \xi_{\star12}, \xi_{\star21}, \xi_{\star22})
\mathcal{M}_2(\xi_{\bul\in\TT^\infty_\star}).
\end{align}
As always, we restrict the analysis to the $\mathcal{M}_1$ term.

\smallskip 
\noi
\textbf{Case 4.1.1:} $\big||\xi_{1 \ell_1}|-|\xi_{2\ell_2}|\big| \ges |\xi|$, for some $\ell_1,\ell_2\in\{1,2\}$. We assume $\ell_1 = \ell_2=1$. We perform the change of variables $\xi_{11}\mapsto \Phi$, and we have that $|\partial_{\xi_{11}}\Phi| \ges |\xi||\xi_{11}|^3$, thus 
\begin{align}
\int
\frac{|\xi|^{p'}|\xi_{ 1}|^{2p'} |\xi_{11}|^{0+}  }{\jap{\xi_{11}}^{p'(2s+2)} \jap{\xi_{21}}^{p'(2s+2)} } \ind_{| \Phi - \alpha | < M } d\xi_{11} d\xi_{12} d\xi_{21}
& \les \int \frac{|\xi|^{p'-1}\ind_{| \Phi - \alpha  | < M }}{\jap{\xi_{12}}^{2p's+3-} \jap{\xi_{21}}^{p'(2s+2)}}  d\Phi d\xi_{12} d\xi_{21} \\
& \les \int \frac{\ind_{| \Phi - \alpha  | < M }}{\jap{\xi_{12}}^{p'(2s-1) +4-} \jap{\xi_{21}}^{p'(2s+2)}}  d\Phi d\xi_{12} d\xi_{21} 
\les M, 
\end{align}
for $s>-\frac{3}{4}+\frac{1}{2p}$.

\smallskip
\noi
\textbf{Case 4.1.2:} $ \big| |\xi_{1\ell_1}| - |\xi_{2\ell_2}| \big|\ll |\xi| $ for all $\ell_1,\ell_2=1,2$. In this case, all the frequencies are comparable and, as usual, we must use Morse's lemma. Consider the renormalization $p_\bul = \frac{\xi_\bul}{\xi}$. The critical points of $\Phi$ are 
\begin{align}
	(k_0, k_0), 
\quad
(k_0, -k_0), 
\quad 
(-k_0,k_0), 
\quad 
\text{and}
\quad 
(\frac{k_0}{3}, \frac{k_0}{3}),
\end{align} 
for $k_0=1-p_{21}$, and the determinant of the Hessian does not vanish at those points. We perform the change of variables $(p_{11},p_{12})\mapsto (q_{11},q_{12})$ given by Morse's lemma, which gives us 
\begin{align}
	\int
\frac{\jap{\xi}^{p'}\jap{\xi_{ 1}}^{2p'}\ind_{| \Phi - \alpha | < M }  }{\jap{\xi_{11}}^{p'(2s+2)} \jap{\xi_{21}}^{p'(2s+2)} }  d\xi_{11} d\xi_{12} d\xi_{21}
& \les \int \frac{1}{\jap{\xi_{21}}^{p'(4s +1)}}\left(\int \ind_{|\Phi-\alpha|<M}\xi^2 dp_{11}dp_{12}  \right) d\xi_{21}\\
& \les \int \frac{1}{\jap{\xi_{21}}^{p'(4s +1)-2}}\left(\int \ind_{|\xi^5(\Phi(1, c) + \lambda_1q_{11}^2 + \lambda_2q_{12}^2)-\alpha|<M} dq_{11}dq_{12}  \right) d\xi_{21}\\
&\les \int \frac{1}{\jap{\xi_{21}}^{p'(4s+1)+ 3}}d\xi_{21}M^{1-}\les M^{1-},
\end{align}
for $s> -\frac{3}{4} + \frac{1}{2p}$, where, in the last inequality, we used Lemma \ref{sublevel}.

\smallskip
\noi
\textbf{Case 4.2:} $\star 1, \star 2 \in \TT^0_2$ and $\star  \in \TT^0_3$. In this case, we bound the multiplier by
\begin{align}
\jap{\xi}^{p's}  |\mul_4(\TT)|^{p'} 
\prod_{\bul \in \TT^\infty} \frac{1}{\jap{\xi_\bul}^{p's}}
&\le
C^{j}
\bigg(\frac{|\xi_\star| \ind_{A^c_{\star1}}  \jap{\xi_{\star 21}}^2 }{ 
\jap{\xi_{\star11}}^{2s+2} \jap{\xi_{\star 3}}^s }\bigg)^{p'}\bigg(\frac{\ind_{A^c_{\star2}}}{\jap{\xi_{\star21}}^{2s+4} } \prod_{\bul\in \TT^\infty_\star} \frac{1}{\jap{\xi_\bul}^{s+2}}\bigg)^{p'}\\
& := \mathcal{M}_1(\xi_{\star 11},\xi_{\star 12},\xi_{\star 3})\cdot\mathcal{M}_2(\xi_{\star 21},\xi_{\star 22}, \xi_{\bul \in \TT^\infty_\star}).
\end{align}
The $\mathcal{M}_2$ term is clearly bounded, and $\mathcal{M}_1$ is of the same form as the term in Case 3.1 in the $\ell=3$ estimates, so we know we can bound $\mathcal{M}_1$ for $s>-\frac{2}{3}+ \frac{1}{p}$. Combined with Lemma \ref{frequency5}, this gives us the desired result for the nonlinearities $N_\ell$, with $\ell=4$.

\smallskip
\noi
\textbf{Case 5:} $\ell=5$. In the last case, the only trees for which $\mul_5(\TT)$ is nonzero are the ones with $\TT^{0,f}=\{\star1,\star2,\star3\}$, for some node $\star \in \TT^0_3$. The only case we analyze is the worst-case scenario where $\TT^{0,f}\subseteq \TT^0_2$. In that case, we can bound the multiplier by  
\begin{align}
\jap{\xi}^{p's}  |\mul_5(\TT)|^{p'} 
\prod_{\bul \in \TT^\infty} \frac{1}{\jap{\xi_\bul}^{p's}}
&\leq
C^j
\bigg(\frac{|\xi_\star| \ind_{A^c_{\star1}} \ind_{A^c_{\star2}} \ind_{A^c_{\star3}}}{ 
\jap{\xi_{\star11}}^{2s+2} \jap{\xi_{\star21}}^{2s+2} \jap{\xi_{\star 31}}^{2s+2} }\bigg)^{p'}\bigg( \prod_{\bul\in \TT^\infty_\star} \frac{1}{\jap{\xi_\bul}^{s+2}}\bigg)^{p'}\\ &=:
C^j
\mathcal{M}_1(\xi_{\star11}, \xi_{\star12}, \xi_{\star21}, \xi_{\star22}, \xi_{\star31}, \xi_{\star32})
\mathcal{M}_2(\xi_{\bul\in\TT^\infty_\star}),
\end{align}
and, as usual, we are only concerned with the analysis of the $\mathcal{M}_1$ term, since the $\mathcal{M}_2$ term is trivially bounded.

\smallskip
\noi
\textbf{Case 5.1.1:} $\big||\xi_{\ell_1 \ell_2}|-|\xi_{k_1 k_2}|\big| \ges |\xi|$, for some $\ell_1,\ell_2,k_1,k_2\in\{1,2,3\}$ with $\ell_1\neq k_1$. We can assume that $\ell_1=\ell_2=k_2=1$ and $k_1=2$ without loss of generality. We perform the change of variables $\xi_{11}\mapsto \Phi$ and, since $|\partial_{\xi_{11}}\Phi|\ges |\xi||\xi_{11}|^3$, we have that 
\begin{align}
\int \mathcal{M}_1\ind_{|\Phi-\alpha|<M}d\vec \xi &\les  
\int
\frac{|\xi|^{p'} \jap{\xi_{11}}^{0+}  }{\jap{\xi_{11}}^{p'(2s+2)} \jap{\xi_{21}}^{p'(2s+2)} \jap{\xi_{31}}^{p'(2s+2)} } \ind_{| \Phi - \alpha | < M } d\xi_{11} d\xi_{12} d\xi_{21}d\xi_{31}d\xi_{32}
\\
&
\les \int \frac{|\xi|^{p'-1}}{\jap{\xi_{12}}^{p'(2s+2)+ 3-} \jap{\xi_{21}}^{p'(2s+2)} \jap{\xi_{31}}^{p'(2s+2)}} \ind_{| \Phi - \alpha  | < M } d\Phi d\xi_{12} d\xi_{21} d\xi_{31} d\xi_{32}
\les M, 
\end{align}
for $s>-\frac{5}{6}$.

\smallskip 
\noi
\textbf{Case 5.1.2:} $ \big| |\xi_{\ell_1\ell_2}| - |\xi_{k_1k_2}| \big|\ll |\xi| $ for all $\ell_1,k_1=1,2,3$ and $\ell_2,k_2=1,2$. In this case, all the frequencies are close, so Morse's lemma is necessary. Again, we perform the renormalization $p_\bul=\frac{\xi_\bul}{\xi}$, and we know that the critical points of $\Phi$ are 
\begin{align}
	(k_0, k_0), 
\quad
(k_0, -k_0), 
\quad 
(-k_0,k_0), 
\quad 
\text{and}
\quad 
(\frac{k_0}{3}, \frac{k_0}{3}),
\end{align} 
for $k_0= 1-p_{21}-p_{31}-p_{32}$, and the determinant of the Hessian is nonzero at those points. We then perform the change of variables $(p_{11},p_{12})\mapsto (q_{11},q_{12})$ given by Morse's lemma, and we have 
\begin{align}
	\int \mathcal{M}_1\ind_{|\Phi-\alpha|<M}d\vec \xi&\les  
\int
\frac{\jap{\xi}^{p'}  }{\jap{\xi_{11}}^{p'(2s+2)} \jap{\xi_{21}}^{p'(2s+2)} \jap{\xi_{31}}^{p'(2s+2)}} \ind_{| \Phi - \alpha | < M } d\xi_{11} d\xi_{12} d\xi_{21} d\xi_{31} d\xi_{32}
\\
& \les \int \frac{1}{\jap{\xi_{21}}^{p'(4s +3)} \jap{\xi_{31}}^{p'(2s+2)}}\int \ind_{|\Phi-\alpha|<M}\xi^2 dp_{11}dp_{12}   d\xi_{21}d\xi_{31}d\xi_{32}\\
& \les \int \frac{1}{\jap{\xi_{21}}^{p'(4s +3)-2} \jap{\xi_{31}}^{p'(2s+2)}}\int \ind_{|\xi^5(\Phi(1, c) + \lambda_1q_{11}^2 + \lambda_2q_{12}^2)-\alpha|<M} dq_{11}dq_{12}  d\xi_{21}d\xi_{31}d\xi_{32}\\
&\les \int \frac{1}{\jap{\xi_{21}}^{p'(4s+3)+3} \jap{\xi_{31}}^{p'(2s+2)}}d\xi_{21} d\xi_{31}d\xi_{32}M^{1-}\les M^{1-},
\end{align}
for $s>-\frac{5}{6}$, where, in the last step, we use Lemma \ref{sublevel}. Combining the estimates with Lemma \ref{frequency5}, we conclude that $N_\ell$ satisfy the assumptions of Lemma \ref{frequency4}, and that completes the proof of the proposition.

\end{proof}
\begin{remark}
In the analysis of the $\ell=5$ nonlinearities, one can note that we actually gain regularity as $p$ decreases. For example, for the case when $\star1 \in \TT^0_3$ and $\star2,\star3 \in \TT^0_2$, we can prove \eqref{LpEst} for $s> -\frac{6}{7}-\frac{1}{p}$. 
\end{remark}

\section{Proof of Theorem \ref{LWP}}\label{mainResult}

In this section, we are finally able to conclude the proof of the main theorem, namely Theorem \ref{LWP}. The basic steps are to prove Theorem \ref{LWPgauge}, and then to prove that equations \eqref{5kdv} and \eqref{formalGauge} are equivalent for sufficiently small and sufficiently smooth solutions. Once we have that, we can define a map that takes smooth initial data in $\Ft L^{s,p}(\R)$ to the solution of equation \eqref{formalGauge} in $X^{s,b}_{p}$, and compose it with the inverse of the gauge transformation, $\mathcal{G}^{-1}$, in order to obtain a smooth solution to equation \eqref{5kdv}. Using the estimates obtained in Section \ref{analysis}, we then extend this map continuously to any initial data in $\Ft L^{s,p}(\R)$.

\begin{proof}[Proof of Theorem \ref{LWPgauge}]
	With the results of Lemmas \ref{frequency1}--\ref{frequency4}, the proof follows from a standard fixed point argument. For finite $p$, we consider $b>\frac{1}{p'}$ as given by Proposition \ref{propLpEst}. Given $T>0$, let $\delta>0$ be a small positive number to be chosen. For $z_0\in \Ft L^{s,p}(\R)$ with $\|z_0\|_{\Ft L^{s,p}}\leq \delta$, we define the set

\begin{align}
	\mathcal{B}_{2\delta}(T)=\left\{z\in X^{s,b}_{p}(0,T): z(0)=z_0 \quad \text{and} \quad \|z\|_{X^{s,b}_{p}(0,T)}\leq 2\delta \right\}.
\end{align}
	It is clear that $\mathcal{B}_{2\delta}$ is complete, and we can define the map
\begin{align}
	\Psi[z](t)= e^{t\dx^5}z_0 + \sum_{j=1}^\infty \sum_{\TT\in \Tr_j} \sum_{\ell=1}^5 \int_0^te^{(t-t')\dx^5}N_\ell(\TT;z)(t')dt'.
\end{align}
By Proposition \ref{propLpEst}, we have that 
\begin{align}
	\|\Psi[z]\|_{X^{s,b}_{p}(0,T)}& \les \|z_0\|_{\Ft L^{s,p}} + T^{0+}\sum_{j=1}^\infty \sum_{\TT\in \Tr_j} \|z\|_{X^{s,b}_{p}(0,T)}^{j+1}\\
	& \les  \|z_0\|_{\Ft L^{s,p}} + T^{0+}\sum_{j=1}^\infty |\Tr_j| \|z\|_{X^{s,b}_{p}(0,T)}^{j+1}\\
	& \les \delta + \delta \sum_{j=1}^\infty C^j,
\end{align}
where $0<C<1$ by choosing $\delta$ small enough (recall that $|\Tr_j|$ grows at most exponentially with $j$, and that $|\TT^{\infty}|\geq j+1$). This guarantees that $\Psi$ is well defined from $\mathcal{B}_{2\delta}(T)$ into itself. A similar calculation proves that $\Psi$ is a contraction and that the map $z_0\mapsto z=\Psi[z]$ is Lipschitz, which gives us the result. The case $p=\infty$ is analogous.
\end{proof}
\begin{remark}
	Persistence of regularity also guarantees that, if $z_0\in \Ft L^{s',p}$ for $s'>s$, then the solution exists in the same interval $[0,T]$ and satisfies
	\begin{align}
		\|z\|_{X^{s',b}_{p}(0,T)}\leq 2\|z_0\|_{\Ft L^{s',p}}.
	\end{align}
\end{remark}
Next, we prove the equivalence of equations \eqref{5kdv} and \eqref{formalGauge} for sufficiently smooth solutions. In fact, our argument is analogous to the proof of Proposition 6.3 for the KdV equation in \cite{CCR}. For this reason, we just state the lemmas and present the necessary changes in order to prove our result for the fifth-order KdV equation. Again, we just present the case of finite $p$, as the case $p=\infty$ is analogous.
\begin{remark}
	In \cite{CCR}, the authors prove the equivalence of smooth solutions in $X^{s,b}_p$ spaces, and so they rely on the results of \cite{Grunrock2} for the existence of smooth solutions for the KdV equation. Although that paper also proves the existence of smooth solutions for the fifth-order KdV equation, we give a simple proof of the existence of smooth solutions for equation \eqref{5kdv} in $X^{s,b}_{p}$ spaces.
\end{remark}
\begin{lemma}\label{smooothSol}
Let $4< p < \infty$ and $s>4-\frac{1}{p}$. Then there exists $b>\frac{1}{p'}$ such that, given $u_0\in \Ft L^{s,p}$, there exist $T>0$ and a unique solution $u(x,t)$ to equation \eqref{5kdv} with 
\begin{align}
	u\in X^{s,b}_{p}(0,T)\hookrightarrow C([0,T];\Ft L^{s,p}(\R)).
\end{align}
Moreover, the data-to-solution map is Lipschitz continuous.
\end{lemma}
\begin{proof}
By Lemma \ref{frequency2}, we know that it is enough to prove the estimates
\begin{align}
\sup_{\xi,\alpha}\int_{\xi=\xi_1+ \xi_2}
\frac{|\xi|^{p'}|\xi_1|^{2p'}\jap{\xi}^{p's}}{\jap{\xi_1}^{p's}\jap{\xi_2}^{p's}}\ind_{|\Phi_2-\alpha|<M} d\xi_1 \les M^\beta,
\end{align}
and 
\begin{align}
	\sup_{\xi,\alpha}\int_{\xi=\xi_1+ \xi_2+ \xi_3}
\frac{|\xi|^{p'}\jap{\xi}^{p's}}{\jap{\xi_1}^{p's}\jap{\xi_2}^{p's}\jap{\xi_3}^{p's}}\ind_{|\Phi_3-\alpha|<M} d\xi_1 d\xi_2 \les M^\beta
\end{align}
for $\Phi_2= -\xi^5+\xi_1^5+\xi_2^5$, $\Phi_3= -\xi^5+\xi_1^5+\xi_2^5+ \xi_3^5$, and $0<\beta< 1$. Also, we already know that both estimates hold for $s>4-\frac{1}{p}$ by Case 1 of Proposition \ref{propLpEst}, so we just have to consider the integrals in $A^c$ and $B^c$, respectively. For the first one, we have 
\begin{align}
	\int_{\xi=\xi_1+ \xi_2}
\frac{|\xi|^{p'}|\xi_1|^{2p'+}\jap{\xi}^{p's}}{\jap{\xi_1}^{p's}\jap{\xi_2}^{p's}}\ind_{|\Phi_2-\alpha|<M} d\xi_1& \les \int_{\xi=\xi_1+ \xi_2} \frac{\ind_{|\Phi_2-\alpha|<M}}{\jap{\xi_1}^{p'(s-3)}}d\xi_1\\
&\les M,
\end{align}
for $s> 4- \frac{1}{p}$. For the cubic nonlinearity, we have 
\begin{align}
	\int_{\xi=\xi_1+ \xi_2+ \xi_3}
\frac{|\xi|^{p'}\jap{\xi}^{p's}}{\jap{\xi_1}^{p's}\jap{\xi_2}^{p's}\jap{\xi_3}^{p's}}\ind_{|\Phi_3-\alpha|<M} d\xi_1 d\xi_2& \les \int_{\xi=\xi_1+ \xi_2+ \xi_3} \frac{\ind_{|\Phi_3-\alpha|<M}}{\jap{\xi_1}^{p'(2s-1)}} d\xi_1 d\xi_2\\
& \les M,
\end{align}
for $s> 1 -\frac{1}{2p}$. Combined with Lemma \ref{frequency5}, this yields 
\begin{align}\label{auxiliarBilinear}
	\|\dx(\dx u_1\cdot\dx u_2)\|_{X^{s,b-1}_{p}}&\les \|u_1\|_{X^{s,b}_{p}}\|u_2\|_{X^{s,b}_{p}}\\
	\|\dx( u_1\cdot\dx^2u_2)\|_{X^{s,b-1}_{p}}&\les \|u_1\|_{X^{s,b}_{p}}\|u_2\|_{X^{s,b}_{p}}\\
	\|\dx(u_1\cdot u_2\cdot u_3)\|_{X^{s,b-1}_{p}}&\les \|u_1\|_{X^{s,b}_{p}}\|u_2\|_{X^{s,b}_{p}}\|u_3\|_{X^{s,b}_{p}},
\end{align}
and, therefore, the result follows.
\end{proof}

\begin{proposition}\label{equivalence}
	Let $4<p<\infty$, $s'\geq s > -\frac{1}{2}-\frac{1}{p}$ with $s'\gg 1 $ sufficiently large, and let $0<\delta$ be small enough such that, for every $u_0\in \Ft L^{s',p}(\R)$ with $\|u_0\|_{\Ft L^{s,p}}<\delta$, we have $\|\mathcal{G}[u_0]\|_{\Ft L^{s,p}}<\delta(1)$, where $\delta(T)$ is given in Theorem \ref{LWPgauge} for every $T>0$. For $u_0$ in these conditions, let $u\in X^{s',b}_{p}(0,T)$ be the maximal solution to equation \eqref{5kdv} constructed in Lemma \ref{smooothSol}, and let $z\in X^{s',b}_{p}(0,1)$ be the solution to equation \eqref{formalGauge}, with initial data $z_0=\mathcal{G}[u_0]$, constructed in Theorem \ref{LWPgauge}. Then, we must have $T\geq 1$ and the following identity holds:
	\begin{align}
		z(t)=\mathcal{G}[u(t)]\qquad \text{in}\quad C([0,1];\Ft L^{s',p}(\R)).
	\end{align}
\end{proposition}
The main difficulty in proving this equivalence is controlling the multipliers $\mul(\TT)$ and $\mulsq(\TT)$. For this reason, we introduce the truncated dynamics for equations \eqref{5kdv} and \eqref{formalGauge}. Given $n\in \N$, consider the equation
\begin{align}\label{trunc5Kdv}
	\dt u_n -\dx^5 u_n =P_n\left[ \dx(u_n\dx^2 u_n) + \dx( (\dx u_n)^2)+ \dx(u_n^3)\right].
\end{align}
For $j\in \N$, $\TT\in \Tr_j$, $i=2,3$, and $\bul\in \TT$, we define the truncated multiplier
\begin{align}
	K^i_{\bul,n}= \ind_{[-n,n]}(\xi_\bul)K^i_\bul,
\end{align}
the truncated gauge $\mathcal{G}_n$ defined by 
\begin{align}\label{truncGauge}
	\mathcal{G}_n^{-1}[f]:= f + \Ft^{-1}_x \left(\int_{\xi=\xi_1+\xi_2} \ind_{A^c}K^2_{n}\ft f(\xi_1) \ft f(\xi_2)d\xi_1 + \int_{\xi=\xi_1+\xi_2+\xi_3}\ind_{B^c} K^3_{n}\ft f(\xi_1) \ft f(\xi_2) \ft f(\xi_3) d\xi_1d\xi_2 \right),
\end{align}
and the truncated gauged equation
\begin{align}\label{truncGaugeEq}
	\dt z_n 
- \dx^5 z_n
= \sum_{j=1}^\infty \sum_{\TT \in \Tr_j} \sum_{\ell=1}^5  N_{\ell,n}(\TT;z_n),
\end{align}
where the multipliers $\mul_{\ell,n}(\TT)$ are given by 
\begin{align}
	\mul_{\ell,n}(\TT)= \mul_\ell(\TT) \prod_{\bul\in \TT^0}\ind_{[-n,n]}(\xi_\bul).
\end{align}
It is clear from the definition that we can prove all the results of this paper so far with all the estimates independent of $n$. We will prove the equivalence of equations \eqref{trunc5Kdv} and \eqref{truncGaugeEq}, and Proposition \ref{equivalence} will essentially follow by letting $n\to \infty$. The key ingredients we need are the bilinear estimate \eqref{auxiliarBilinear} and the following multilinear estimate
\begin{lemma}\label{multilinearN}
Let $s' \gg s > -\frac{1}{2} - \frac{1}{p}$. Then, for $j,n \in \N$, $\TT \in \Tr_j$, $1 \leq \ell \leq 5$, and $1 \leq k \leq m$, we have
\begin{align}
\|N_{\ell,n}(\TT)[f_1,\dots,f_{m}]\|_{\Ft L^{s,p}}
\leq n^{10} C^j \|f_k\|_{\Ft L^{s,p}}
\max_{\substack{1 \leq k' \leq m \\ k' \neq k}}
\left( \|f_{k'}\|_{\Ft L^{s',p}}
\prod_{\substack{k''=1 \\ k'' \neq k,k'}}^{m} \|f_{k''}\|_{\Ft L^{s,p}} \right),
\end{align}
for some $C>0$ depending only on $s$, where $|\TT^\infty|=m$ and $N_{\ell,n}$ are the truncated nonlinear terms in \eqref{truncGaugeEq}.
\end{lemma}
\begin{proof}
The proof follows the same lines as the proof of Lemma 6.4 in \cite{CCR}, once we prove the following estimate on the multiplier
\begin{align}\label{mulBound}
	\left|\mul_\ell(\TT) \prod_{\bul\in \TT^0}\ind_{[-n,n]}(\xi_\bul)\right|\les C^j n^5 \max_{\bul\in \TT^\infty}|\xi_\bul|^4 \ind_{[-n,n]}(\xi)\left(\prod_{\star\in \TT^0_2}\frac{1}{\jap{\xi_{\star1}}^2}\right)\left(\prod_{\star\in \TT^0_3}\frac{1}{\jap{\xi_{\star1}}^4}\right).
\end{align}
Recalling the definition of $\mul_\ell$ in Lemma \ref{Nell}, if $\star\in \TT^0_2$ and $\bul \in \TT^0_3$, then, in the sets $A^c_\star$ and $B^c_\bul$, $\phi$ satisfies 
\begin{align}
	|\phi(\star)|\sim |\xi|\max_{i=1,2}|\xi_{\star i}|^4 \qquad\text{and}\qquad |\phi(\bul)|\sim |\xi|\max_{i=1,2,3}|\xi_{\bul i}|^4,
\end{align}
which gives us 
\begin{align}
	|K^2_\star|\les \frac{1}{\jap{\xi_{\star1}}^2}\qquad\text{and}\qquad|K^3_\bul|\les \frac{1}{\jap{\xi_{\bul1}}^4}.
\end{align}
Estimate \eqref{mulBound} follows, and this ends the proof.
\end{proof}
Now, we prove the well-posedness of \eqref{truncGaugeEq} in high regularity and the equivalence of equations \eqref{trunc5Kdv} and \eqref{truncGaugeEq} for smooth solutions. 
\begin{lemma}\label{truncLWPgauge}
Let $4 < p < \infty$, $s' \gg s > -\frac{1}{2} - \frac{1}{p}$, $0 < \delta' \leq 1$ sufficiently small, and $n \in \N$. Given initial data $z_{0,n} \in \Ft L^{s',p}(\R)$ with
\begin{align}
\|z_{0,n}\|_{\Ft L^{s,p}} \leq \delta',
\end{align}
there exists a corresponding solution to \eqref{truncGaugeEq}, $z_n \in X^{s',b}_{p}(0,1)$. Given $0 \leq T \leq 1$, this solution is unique in
\begin{align}
	\big\{ z \in C([0,T]; \Ft L^{s',p}(\R)) : \|z\|_{L_T^\infty \Ft L_x^{s,p}} \leq \widetilde{C} \delta' \big\}
\end{align}
for some constant $\widetilde{C}=\widetilde{C}(s',s)>0$. Moreover, for $t \in [0,1]$,
\begin{align}
\|z_n(t)\|_{\Ft L^{s,p}} \leq 2\delta'
\qquad \text{and} \qquad
\|z_n(t)\|_{\Ft L^{s',p}} \leq 2\|z_{0,n}\|_{\Ft L^{s',p}}.
\end{align}
\end{lemma}

\begin{lemma}\label{truncEquivalence}
Let $n \in \N$, $4 < p < \infty$, $s' \ge s > -\frac{1}{2} - \frac{1}{p}$ with $s' \gg 1$ sufficiently large, $0 < \delta \leq 1$ sufficiently small, and $u_0 \in \Ft L^{s',p}(\R)$ with
\begin{align}
	\|u_0\|_{\Ft L^{s,p}} \leq \delta.
\end{align}
Then the following hold:

\noi
(i) There exists a unique solution $u_n \in X^{s',b}_{p}(0,1)$ to \eqref{trunc5Kdv} with
\begin{align}
\|u_n\|_{L^\infty([0,1];\Ft L^{s,p})} < \widetilde{C}\delta,
\qquad
\|u_n\|_{L^\infty([0,1];\Ft L^{s',p})} < \widetilde{C}\|u_0\|_{\Ft L^{s',p}},
\end{align}
for some constant $\widetilde{C}>0$. Moreover,
\begin{align}
\|u_n\|_{X^{s',b}_{p}(0,1)} \leq C,
\end{align}
for some $C = C(\|u_0\|_{\Ft L^{s',p}}) > 0$ independent of $n$.

\noi
(ii) If $z_n \in C([0,1]; \Ft L^{s',p}(\R))$ is the solution to \eqref{truncGaugeEq} with initial data $z_{0,n} := \mathcal{G}_n[u_0]$ obtained in Lemma \ref{truncLWPgauge}, then it holds that
\begin{align}
z_n = \mathcal{G}_n[u_n]
\quad \text{in} \quad
C([0,1]; \Ft L^{s',p}(\R)).
\end{align}
\end{lemma}

Using Lemma \ref{multilinearN} and changing the function spaces accordingly, the proofs of these lemmas are analogous to the proofs of Lemmas 6.5 and 6.6 in \cite{CCR}. Combining Lemmas \ref{truncLWPgauge} and \ref{truncEquivalence}, together with estimate \eqref{auxiliarBilinear}, we obtain the proof of Proposition \ref{equivalence}. Lastly, we present the proof of Theorem \ref{LWP}.
\begin{proof}[Proof of Theorem \ref{LWP}]
Fix $s'\gg1$ sufficiently large. Given $u_0\in \Ft L^{s',p}(\R)$, consider the map $S_\lambda[u_0](x)=\lambda^2u_0(\lambda x)$. That gives us 
\begin{align}
	\|S_\lambda [u_0]\|_{\Ft L^{s,p}}\les \lambda^{1+\frac{1}{p}+s}\|u_0\|_{\Ft L^{s,p}}< \delta,
\end{align}
for $\lambda$ small, where $\delta$ is as in the hypotheses of Proposition \ref{equivalence}. Consider the data-to-solution map 
\begin{align}
	\widetilde{\Psi}: \mathcal{B}_{\delta(1)}\subseteq \Ft L^{s,p}(\R)\longrightarrow X^{s,b}_{p}(0,1) \hookrightarrow C([0,1];\Ft L^{s,p}(\R)), 
\end{align}
constructed in Theorem \ref{LWPgauge}. By Theorem \ref{LWPgauge} and Proposition \ref{equivalence}, we have that 
\begin{align}
	\mathcal{G}^{-1}\circ \widetilde{\Psi}\circ \mathcal{G}\circ  S_\lambda [u_0],
\end{align}
is the smooth solution to equation \eqref{5kdv} constructed in Lemma \ref{smooothSol} with initial data $S_\lambda[u_0]$. By the scaling properties of equation \eqref{5kdv}, we know that 
\begin{align}
u=	S_{\frac{1}{\lambda}}\circ \mathcal{G}^{-1}\circ \widetilde{\Psi}\circ \mathcal{G}\circ  S_\lambda [u_0],
\end{align}
is the solution in $C([0,\lambda^5];\Ft L^{s',p}(\R))$. Finally, by Lemma \ref{InvGaugeLemma} and Theorem \ref{LWPgauge} and the fact that $\lambda$ depends only on the $\|u_0\|_{\Ft L^{s,p}}$, we can continuously extend the data-to-solution map.

\end{proof}

\begin{center}
	{\scshape Danilo Carneiro}\\
	{\footnotesize
		Instituto de Matemática Pura e Aplicada\\
		Estrada Dona Castorina, 110, Jd. Botânico, Rio de Janeiro, Brasil\\
		danilo.soares@impa.br
	}

\end{center}

\begin{thebibliography}{10}

\bibitem{Awad}
Y. Awad.
\newblock Complex Burgers equation with rotation - a paradigm for rotation prevents singularity.
\newblock {\em Masters Thesis, Department of Mathematics, Alquds University, Palestinian Territories}, 2007.

\bibitem{BIT}
A. V. Babin, A. A. Ilyin, and E. S. Titi.
\newblock On the regularization mechanism for the periodic Korteweg-de Vries equation.
\newblock {\em Comm. Pure Appl. Math.}, 64 no. 5, 591–648, 2011.

\bibitem{BH}
A. Banyaga and D. Hurtubise.
\newblock {\em Lectures on Morse Homology}.
\newblock Texts in the Mathematical Sciences, vol. 29, Kluwer Academic Publishers, Dordrecht, 2004.

\bibitem{Bourgain1}
J. Bourgain.
\newblock Fourier transform restriction phenomena for certain lattice subsets and applications to nonlinear evolution equations. I. Schr\"odinger equations.
\newblock {\em Geom. Funct. Anal.}, 3 no. 2, 107–156, 1993.

\bibitem{Bourgain2}
J. Bourgain.
\newblock Fourier transform restriction phenomena for certain lattice subsets and applications to nonlinear evolution equations. II. The KdV-equation.
\newblock {\em Geom. Funct. Anal.}, 3 no. 3, 209–262, 1993.

\bibitem{BKV}
B. Bringmann, R. Killip, and M. Visan.
\newblock Global well-posedness for the fifth-order KdV equation in $H^{-1}(\mathbb{R})$.
\newblock {\em Annals of PDE}, 7.2, p. 21, 2021.

\bibitem{CVV}
T. Cazenave, L. Vega, and M. Vilela.
\newblock A note on the nonlinear Schrödinger equation in weak $L^p$ spaces.
\newblock {\em Communications in Contemporary Mathematics}, Vol.3, No. 1, 153-162, 2001.

\bibitem{Chapouto}
A. Chapouto.
\newblock A remark on the well-posedness of the modified KDV equation in the Fourier-Lebesgue spaces.
\newblock {\em Discrete Contin. Dyn. Syst.}, 41(8):3915–3950, 2021.

\bibitem{CCR}
A. Chapouto, S. Correia, and J. Ramos.
\newblock Gauge transform for the Korteweg-de Vries equation and well-posedness below the $H^{-1}$-scale.
\newblock {\em Preprint, arxiv:2601.15060}, 2026.

\bibitem{CKV}
A. Chapouto, R. Killip, and M. Vi\c{s}an.
\newblock Bounded solutions of KdV: uniqueness and the loss of almost periodicity.
\newblock {\em Duke Math. J.}, 173 no. 7, 1227–1267, 2024.

\bibitem{CGK}
W. Craig, P. Guyenne and H. Kalisch.
\newblock Hamiltonian long wave expansions for free surfaces and interfaces.
\newblock {\em Comm. Pure Appl. Math.}, 58, 1587–1641, 2005.

\bibitem{CLS}
S. Correia, F. Linares, and J. Silva.
\newblock Sharp local well-posedness for the Schr\"odinger-Korteweg-de Vries system.
\newblock {\em Math. Res. Lett.}, 32, 1791–1844, 2025.

\bibitem{COS}
S. Correia, F. Oliveira, and J. Drumond Silva.
\newblock Sharp local well-posedness and nonlinear smoothing for dispersive equations through frequency-restricted estimates.
\newblock {\em SIAM J. Math. Anal.}, 56 no. 4, 5604–5633, 2024.

\bibitem{CS}
S. Correia and J. D. Silva.
\newblock Nonlinear smoothing for dispersive PDE: a unified approach.
\newblock {\em J. Differential Equations}, 269 no. 5, 4253–4285, 2020.

\bibitem{GGKM}
C. S. Gardner, J. M. Greene, M. D. Kruskal, and R. M. Miura.
\newblock Method for solving the Korteweg-de Vries equation.
\newblock {\em Phys. Rev. Lett.}, 19 no. 19, 1095–1097, 1967.

\bibitem{Grunrock1}
A. Grunrock.
\newblock An improved local well-posedness result for the modified KdV equation.
\newblock {\em Int. Math. Res. Not.},  (61):3287–3308, 2004.

\bibitem{Grunrock2}
A. Grunrock.
\newblock On the hierarchies of higher order mKdV and KdV equations.
\newblock {\em Cent. Eur. J. Math.}, 8(3):500–536, 2010.

\bibitem{GKK}
Z. Guo, C. Kwak, and S. Kwon.
\newblock Rough solutions of the fifth-order KdV equations.
\newblock {\em J. Funct. Analysis}, 265, 2791–2829, 2013.

\bibitem{GKO}
Z. Guo, S. Kwon, and T. Oh.
\newblock Poincar\'e-Dulac normal form reduction for unconditional well-posedness of the periodic cubic NLS.
\newblock {\em Comm. Math. Phys.}, 322 no. 1, 19–48, 2013.

\bibitem{Hormander}
L. Hormander.
\newblock The analysis of linear partial differential operators. II. Differential operators with constant coefficients.
\newblock {\em Grundlehren der Mathematischen Wissenschaften [Fundamental Principles of Mathematical Sciences]}, 257. Springer-Verlag, Berlin. viii+391 pp, 1983.

\bibitem{IT}
M. Ifrim and D. Tataru.
\newblock Well-posedness and dispersive decay of small data solutions for the Benjamin-Ono equation.
\newblock {\em Ann. Sci. \'Ec. Norm. Sup\'er. (4)}, 52 no. 2, 297–335, 2019.

\bibitem{IKT}
A. D. Ionescu, C. E. Kenig and D. Tataru.
\newblock Global well-posedness of the KP-I initial value problem in the energy space.
\newblock {\em Inventiones Mathematicae}, 173, 265–304, 2008.

\bibitem{Kato}
T. Kato.
\newblock Well-posedness for the fifth order KdV equation.
\newblock {\em Funkcial. Ekvac.}, 55, pp. 17–53, 2012.

\bibitem{KP}
C. Kenig and D. Pilod.
\newblock Well-posedness for the fifth-order KdV equation in the energy space.
\newblock {\em Trans. Amer. Math. Soc.}, 367, no. 4, 2551–2612, 2015.

\bibitem{KPV1}
C. Kenig, G. Ponce, and L. Vega.
\newblock On the hierarchy of the generalized KdV equations, Singular limits of dispersive waves.
\newblock {\em NATO Adv. Sci. Inst. Ser. B Phys.}, vol. 320, Plenum, New York, pp. 347–356, 1994.

\bibitem{KPV2}
C. Kenig, G. Ponce, L. Vega.
\newblock Higher-order nonlinear dispersive equations.
\newblock {\em Proc. Amer. Math. Soc.}, 122, no. 1, 157–166, 1994.

\bibitem{KV}
R. Killip and M. Visan.
\newblock KdV is well-posed in $H^{-1}$.
\newblock {\em Annals of Mathematics}, (2), 190(1):249–305, 2019.

\bibitem{KwonKdv}
S. Kwon.
\newblock On the fifth order KdV equation: local well-posedness and lack of uniform continuity of the solution map.
\newblock {\em J. Differential Equations}, 245, 2627–2659, 2008.

\bibitem{LW}
P. J. Larcombe and P. D. C. Wilson.
\newblock On the trail of the Catalan sequence.
\newblock {\em Mathematics Today--Bulletin of the Institute of Mathematics and its Applications}, 34 no. 4, 114–117, 1998.

\bibitem{LP}
F. Linares and G. Ponce.
\newblock {\em Introduction to Nonlinear Dispersive Equations}.
\newblock Universitext, Springer, New York, Second edition, 2015.

\bibitem{MGK}
R. M. Miura, C. S. Gardner, and M. D. Kruskal.
\newblock Korteweg-de Vries equation and generalizations. II. Existence of conservation laws and constants of motion.
\newblock {\em J. Mathematical Phys.}, 9, 1204–1209, 1968.

\bibitem{MP}
L. Molinet and D. Pilod.
\newblock The Cauchy problem for the Benjamin-Ono equation in $L^2$ revisited.
\newblock {\em Anal. PDE}, 5 no. 2, 365–395, 2012.

\bibitem{MST}
L. Molinet, J. C. Saut, and N. Tzvetkov.
\newblock Ill-posedness issues for the Benjamin-Ono and related equations.
\newblock {\em SIAM J. Math. Anal.}, 33, no. 4, 982–988, 2001.

\bibitem{Olver}
P. J. Olver.
\newblock Hamiltonian and non-Hamiltonian models for water-waves.
\newblock {\em Lecture Notes in Physics, Springer}, Berlin, 195, 273–290, 1995.

\bibitem{Pilod}
D. Pilod.
\newblock On the Cauchy problem for higher-order nonlinear dispersive equations.
\newblock {\em J. Differential Equations}, 245, no. 8, 2055–2077, 2008.

\bibitem{PonceWW}
G. Ponce.
\newblock Lax Pairs and higher order models for water waves.
\newblock {\em J. Differential Equations}, 102 (2) 360–381, 1993.

\bibitem{Takaoka}
H. Takaoka.
\newblock Well-posedness for the one-dimensional nonlinear Schr\"odinger equation with the derivative nonlinearity.
\newblock {\em Adv. Differential Equations}, 4 no. 4, 561–580, 1999.

\bibitem{Tao}
T. Tao.
\newblock Global well-posedness of the Benjamin-Ono equation in $H^1(\mathbb{R})$.
\newblock {\em J. Hyperbolic Differ. Equ.}, 1 no. 1, 27–49, 2004.

\bibitem{Tao2}
T. Tao.
\newblock {\em Nonlinear Dispersive Equations: Local and Global Analysis}.
\newblock CBMS Regional Conference Series in Mathematics, vol. 106, Conference Board of the Mathematical Sciences, Washington, DC; published for the Conference Board of the Mathematical Sciences by the American Mathematical Society, Providence, RI, 2006.

\bibitem{ZF}
V. E. Zaharov and L. D. Faddeev.
\newblock The Korteweg-de Vries equation is a fully integrable Hamiltonian system.
\newblock {\em Funkcional. Anal. i Prilozen}, 5 no. 4, 18–27, 1971.




\end{thebibliography}
\end{document}